\documentclass[11pt,letterpaper,twoside,leqno]{article}
\usepackage[margin=1.05in]{geometry}
\usepackage[T1]{fontenc}
\usepackage{lmodern,microtype,etoolbox}
\usepackage{amsmath,amssymb,amsthm}
\usepackage{fancyhdr}
\usepackage[hidelinks,hypertexnames=false,linktoc=all,bookmarksdepth=2]{hyperref}
\hypersetup{pdftitle={Intrinsic Geometry for Gaussian Anti-Concentration, Bootstrap and Approximations},
  pdfsubject={Gaussian anti-concentration, covariance comparison, and multiplier bootstrap}}
\allowdisplaybreaks[2]
\newtheoremstyle{bookplain}{6pt plus 2pt minus 1pt}{6pt plus 2pt minus 1pt}
  {\itshape}{}{\bfseries}{.}{.5em}{\thmname{#1}\thmnumber{ #2}\thmnote{ (#3)}}
\theoremstyle{bookplain}
\newtheorem{theorem}{Theorem}
\newtheorem{proposition}{Proposition}
\newtheorem{lemma}{Lemma}
\newtheorem{corollary}{Corollary}
\theoremstyle{definition}
\newtheorem{remark}{Remark}
\makeatletter
\renewenvironment{proof}[1][\proofname]{\par
  \pushQED{\qed}\normalfont\topsep6pt plus6pt\relax
  \trivlist\item[\hskip\labelsep\bfseries #1\@addpunct{.}]\ignorespaces
}{\popQED\endtrivlist\@endpefalse}
\renewcommand{\@maketitle}{\begin{center}
  {\Large\@title\par}\vskip.85em
  {\normalsize\@author\par}\vskip.65em
  {\normalsize\@date\par}\end{center}}
\makeatother
\newcommand{\E}{\mathbb E}
\newcommand{\Prb}{\mathbb P}
\newcommand{\R}{\mathbb R}
\newcommand{\U}{\mathcal U}
\newcommand{\Wp}{\mathcal W_+}
\newcommand{\cR}{\mathcal R}
\newcommand{\cV}{\mathcal V}
\newcommand{\cU}{\mathcal U}
\newcommand{\cT}{\mathcal T}
\newcommand{\cF}{\mathcal F}
\newcommand{\dd}{\mathrm d}
\newcommand{\Id}{I}
\newcommand{\diag}{\operatorname{diag}}
\newcommand{\Corr}{\operatorname{Corr}}
\newcommand{\rank}{\operatorname{rank}}
\newcommand{\distR}{\rho_{\cR}}
\newcommand{\norm}[1]{\lVert #1\rVert}
\newcommand{\abs}[1]{\lvert #1\rvert}
\newcommand{\ip}[2]{\langle #1,#2\rangle}
\newcommand{\op}{\mathrm{op}}
\newcommand{\tr}{\operatorname{tr}}
\newcommand{\ind}{\mathbf 1}
\newcommand{\dist}{d_{\mathcal P}}
\newcommand{\HS}{\mathrm F}

\DeclareMathOperator{\eucldist}{dist}
\DeclareMathOperator{\Var}{Var}
\DeclareMathOperator{\Cov}{Cov}
\DeclareMathOperator{\diver}{div}
\DeclareMathOperator{\Ent}{Ent}
\numberwithin{equation}{section}
\title{Intrinsic Geometry for Gaussian Anti-Concentration,\\[.15em]
Bootstrap and Approximations}
\author{Victor Chernozhukov and Yuta Koike\thanks{In collaboration with Astra and Neon, with the authors taking full responsibility for the contents of this paper. All formal results of this paper have been Lean formalized.}}
\begin{document}
\maketitle

\begin{abstract}
We investigate Gaussian anti-concentration, Gaussian comparison, central limit theorems, and the Gaussian multiplier bootstrap in high dimensions, focusing on the intrinsic geometry of the problem. This approach yields bounds in which dimension enters only through intrinsic geometric quantities rather than explicitly through the coordinate count, so the rates adapt automatically to the strength of dependence among coordinates. For rectangles, two Gaussian widths govern our bounds: the first controls Gaussian anti-concentration and covariance comparison, while the second controls the estimation of standardized contrast variances from data. For polyhedra and rectangles, anti-concentration is controlled by the positive Gaussian width of the unit face normals, which can remain bounded even with arbitrarily many faces. For curved convex sets such as spheres, ellipses, and intersections of projected balls, retaining boundary curvature through the distributional Laplacian yields rank-uniform control: on a Euclidean ball, the curvature term cancels the apparent $\sqrt p$ loss from the width of the supporting normals. We also establish an intrinsic relative Gaussian comparison theorem and validity of the high-dimensional Gaussian multiplier bootstrap using the estimated covariance matrix. As applications, we derive an intrinsic rectangle central limit theorem and multiplier bootstrap bound for elliptical observations requiring only four radial moments. For two overlapping projected balls, we also exhibit a skewed sampling law under which the Gaussian approximation error is $O(n^{-1/2})$ uniformly in the projection rank $r$, yet the ordinary Gaussian multiplier bootstrap fails when $r/n\to c>0$.
\end{abstract}
\setcounter{tocdepth}{1}
\begingroup
\footnotesize
\renewcommand{\baselinestretch}{0.92}\selectfont
\makeatletter
\patchcmd{\l@section}{1.0em \@plus\p@}{0.15em \@plus\p@}{}{}
\makeatother
\vspace{-0.5em}
\tableofcontents
\endgroup
\clearpage
\section{Introduction}\label{sec:intro}
We consider the question of how we should think of the intrinsic difficulty of constructing a simultaneous confidence band over a very high-dimensional index, in a way that reflects the dependence of stochastic coordinates. Most existing high-dimensional bounds simply count the number of coordinates and pay a logarithmic penalty in the dimension $p$, which can be non-negligible when $p$ is large. Yet two basic questions actually control the accuracy of Gaussian approximations and the multiplier bootstrap for determining the width of the confidence band: how much Gaussian probability lies near the boundary of the set, and how sensitive that probability is to replacing the true covariance matrix by an estimate. As we show, both questions depend on the geometry of the Gaussian vector itself rather than directly on the number of coordinates, with dimension entering only through the resulting geometric widths.

To explain the main ideas, let us consider a centered Gaussian vector $G=(G_1,\ldots,G_p)$ with covariance $\Sigma$ and unit marginal variances. Given an axis-aligned rectangular region $R$, we write $R^h$ for the rectangle obtained by pushing every finite endpoint outward by an amount $h\ge0$. Classical anti-concentration via Nazarov's inequality bounds the increase in probability of $G$ hitting the difference between $R^h$ and $R$ by a constant times $h\sqrt{\log(2p)}$ \cite{Nazarov,CCKAOP}. Our first set of results (Theorem~\ref{thm:main} and Corollary~\ref{cor:rect}) instead replaces the coordinate count with the expected maximum, or Gaussian width, giving
\[
  \Prb(G\in R^h)-\Prb(G\in R)\le h\,g_\Sigma,
  \qquad g_\Sigma:=\E\max_{j\le p}|G_j|,
\]
uniformly over all choices of endpoints. When the coordinates are independent, $g_\Sigma$ is of order $\sqrt{\log(2p)}$, which matches Nazarov's inequality. By contrast, take $G_j=Z_1\cos t_j+Z_2\sin t_j$ along any grid of angles, with independent standard normals $Z_1,Z_2$. No matter how large $p$ (the number of points in the grid) is, $g_\Sigma\le\E\sqrt{Z_1^2+Z_2^2}=\sqrt{\pi/2}$. Theorem~\ref{thm:main} extends this bound to general polyhedra in terms of the positive Gaussian width of their unit facet normals.

What happens when the set is curved instead of polyhedral? Consider a Euclidean ball $\{z\in\R^r : |z|\le R\}$ and ask for the probability $\Prb(R < |Z| \le R+h)$ that a standard Gaussian $Z\sim N(0,I_r)$ lands in a thin shell of thickness $h$. If we view the ball as an intersection of tangent half-spaces and apply the polyhedral bound of Theorem~\ref{thm:main}, the unit normals fill the entire sphere and have Gaussian width $\E|Z|\approx\sqrt r$, giving a bound of order $h\sqrt r$ that degrades with dimension. Yet the length $|Z|$ has a chi distribution whose density is bounded uniformly in $r$ (in fact, by $\sqrt{2/\pi}$). The polyhedral bound loses this factor of $\sqrt r$ because it discards the Laplacian of the defining function. When we keep the Laplacian in Gaussian integration by parts, the anti-concentration bound for a convex function $F$ (with unit gradient almost everywhere) takes the form
\[
  \Prb\bigl(t < F(Z) \le t+h\bigr)
  \le h\,\E\bigl[(\ip{Z}{\nabla F(Z)} - \Delta F(Z))_+\bigr],
\]
where $\Delta F$ denotes the absolutely continuous part of the distributional Laplacian. For the ball, $F(z)=|z|-R$ gives $\ip{Z}{\nabla F(Z)}=|Z|$ and $\Delta F(Z)=(r-1)/|Z|$. Because $|Z|$ concentrates around $\sqrt r$, the two terms nearly cancel, and the factor $\E[(|Z|-(r-1)/|Z|)_+]$ equals the exact peak of the chi density. Theorem~\ref{thm:curvature} extends this bound to every closed convex set through its signed distance function, and Section~\ref{sec:convex} develops the full distributional density formula and applies it to smooth bodies (such as ellipses) and simultaneous projected norms.

A second question arises as soon as we calibrate the confidence band using the Gaussian multiplier bootstrap. Even after a central limit theorem supplies $N(0,\Sigma)$ as a reference law, the bootstrap replaces the unknown covariance $\Sigma$ by an estimate $\widehat\Sigma$, and we need to know how much that substitution can shift rectangle probabilities. Let $\rho_{\mathcal R}(S,\Sigma)$ denote the supremum of this probability difference over all axis-aligned rectangles for a candidate covariance $S\succeq0$. Following Lopes and Masini \cite{LM}, define $d(S,\Sigma)$ to be the smallest $d\ge0$ satisfying
\[
 |v^\top(S-\Sigma)v|\le d\, v^\top\Sigma v
 \quad\text{for }v\in\mathcal V:=\{e_j: j\le p\}\cup
 \{e_j-e_k,e_j+e_k:1\le j<k\le p\},
\]
with $d(S,\Sigma)=+\infty$ when no finite $d$ exists. The directions in $\mathcal V$ track the marginal variances together with the variances of all pairwise sums and differences. Proposition~\ref{prop:compare} gives the deterministic comparison
\[
        \rho_{\mathcal R}(S,\Sigma)\le 1\wedge C g_\Sigma^2\,d(S,\Sigma).
\]
This bound holds for any $S\succeq0$, permits singular covariance matrices, and makes no assumptions on how $S$ was generated.

Even when the coordinates themselves are easy to approximate, estimating the variance of a tiny pairwise difference can be difficult. Writing $\sigma_v^2:=v^\top\Sigma v$ for $v\in\mathcal V$, the leading estimation error is controlled by the Gaussian width of the standardized contrasts,
\[
 s_\Sigma:=\E\max_{v\in\mathcal V:\,\sigma_v>0}
                \frac{|v^\top G|}{\sigma_v}.
\]
Theorem~\ref{thm:sample} applies generic chaining to this standardized family. For iid bounded, centered, standardized observations whose nonzero standardized pair contrasts satisfy an envelope bound of size $K\log^a(e+1/\sigma_v)$ with $a\ge0$, keeping both widths and the envelope constants bounded yields a conditional comparison error of order $O_{\Prb}(\log^a(en)/\sqrt n)$ for either the raw or the centered sample covariance. Section~\ref{sec:boot} gives a full-rank example with arbitrarily many coordinates where both widths remain bounded, and an example where $g_\Sigma$ stays bounded while $s_\Sigma$ diverges. In the latter example the raw multiplier approximates the sampling law over rectangles even though its distance from the population Gaussian law stays bounded away from zero.

Combining a rectangle CLT of error $r_n$ with the conditional comparison error yields both a bootstrap bound and coverage guarantees for data-driven critical values. Section~\ref{sec:sc} develops such a CLT from a weak score on a convolution block and applies it to two models: normal variance--mean mixtures, where a single scalar CLT absorbs skewness while the base Gaussian width controls scale fluctuations, and elliptical observations with covariance $\Sigma$, where four radial moments yield a rectangle CLT error of at most $Cg_\Sigma^2\sqrt{\kappa_4/n}$ (with $\kappa_4$ the normalized fourth radial moment) together with a multiplier bootstrap bound involving $s_\Sigma$. Section~\ref{sec:balls} then extends both the covariance comparison and the weak-score CLT to intersections of projected balls with arbitrary centers. In a skewed overlapping-ball example, the sampling error achieves the $O(n^{-1/2})$ rate uniformly in the projection ranks, whereas the ordinary multiplier stays consistent when the rank is $o(n)$ and breaks down once the rank is proportional to $n$.

\paragraph{Organization of the paper.} Section~\ref{sec:boundary} treats polyhedral and rectangular anti-concentration via positive Gaussian width, and Section~\ref{sec:convex} incorporates boundary curvature for general convex sets, smooth bodies, and simultaneous projected norms. Section~\ref{sec:boot} proves the relative Gaussian comparison, the generic-chaining contrast estimation bound, and the transfer to coverage. Section~\ref{sec:sc} develops the two-block weak-score CLT and its mixture and elliptical applications, and Section~\ref{sec:balls} treats intersections of projected balls and concludes with an open problem on local relative comparisons. Supporting proofs are collected in Appendices~\ref{app:weak}--\ref{app:ellip}.

\paragraph{Notation.} Throughout the paper, $|x|$ denotes the Euclidean norm of a vector, $\norm{\cdot}_{\op}$ and $\norm{\cdot}_{\HS}$ denote the operator and Frobenius norms of a matrix, and $C$ denotes a positive universal constant that may change from line to line (with subscripts indicating parameter dependence). For matrices $A$ and $B$ of the same size, $\ip{A}{B}:=\operatorname{tr}(A^\top B)$ denotes their Frobenius inner product. For a linear map $A$, $\operatorname{ran}A$ denotes its range. For a linear subspace $V$ of a Euclidean space $E$, we write $V^\perp:=\{x\in E:\langle x,v\rangle=0\text{ for all }v\in V\}$ for its orthogonal complement. For a vector $v\in E$, we write $v^\perp:=(\operatorname{span}\{v\})^\perp$. The Hessian of a function $f$ is denoted by $\nabla^2 f$. We write $a\wedge b:=\min(a,b)$ and $z_+:=\max(z,0)$. The symbol $\ind_A$ denotes the indicator of a set or event $A$. We denote the standard Gaussian law $N(0,I_p)$ on $\R^p$ by $\gamma_p$. To keep formulas light, a few standard letters take local roles within their sections, such as $R$ (a rectangle in Section~\ref{sec:boundary}, a correlation matrix in Section~\ref{sec:boot}, and a radius in Sections~\ref{sec:convex}, \ref{sec:sc}, and \ref{sec:balls}) and $Q$ (a chi length in Section~\ref{sec:convex}, a block score in Sections~\ref{sec:sc}--\ref{sec:balls}, and an auxiliary correlation matrix in Appendix~\ref{app:rectangle}). We write $\Prb^*$ for probability conditional on the sample. In Appendix~\ref{app:ellip}, $\E_R$ denotes expectation conditional on the radii. The symbols $\E_Q$ and $\E_J$ denote integration over the block score $Q$ and the Gaussian matrix $J$, respectively, with the other arguments held fixed.

\subsection*{Related Literature}
\addtocontents{toc}{\protect\setcounter{tocdepth}{2}}
\addcontentsline{toc}{subsection}{Related Literature}
\addtocontents{toc}{\protect\setcounter{tocdepth}{1}}
The polyhedral version of Nazarov's Gaussian perimeter inequality \cite{Nazarov} underlies the rectangle anti-concentration bound in Chernozhukov, Chetverikov, and Kato \cite[Lemma~A.1]{CCKAOP}. Earlier, the same authors bounded anti-concentration for the maximum of centered, equal-variance Gaussian coordinates through the expected maximum \cite[Theorem~3]{CCK}, and Chernozhukov, Chetverikov, Kato, and Koike \cite[Lemma~1 and Appendix~C]{CCKKRect} incorporate an intrinsic rectangle bound into a CLT without covariance restrictions. From a different angle, Giessing \cite{Giessing} establishes two-sided bounds for Gaussian suprema via the variance of the supremum. Belloni, Fang, and Shen \cite{BFS} derive anti-concentration bounds for differences of Gaussian maxima in terms of expected maxima under conditions permitting singular covariance matrices. Cattaneo, Masini, and Underwood \cite{CMU} develop a copula approach to sharp pointwise anti-concentration bounds for maxima of random variables with a common marginal distribution. Our curvature formula provides a complementary geometric approach to anti-concentration for Gaussian functionals with curved level sets. Related anti-concentration bounds for Gaussian balls and squared norms appear in G\"otze, Naumov, Spokoiny, and Ulyanov \cite{GNSU} and Zhilova \cite{Zhilova2020}. More recently, Zhilova \cite[Theorems~7.1 and~7.3]{Zhilova2026} sharpens density bounds for squared Gaussian norms and derives dimension-free Gaussian boundary estimates for ellipsoids. Choudhary and Kuchibhotla \cite{CK2026} derive anti-concentration bounds for Gaussian quadratic forms with linear terms, allowing coefficients of either sign.

On Gaussian comparison, Chernozhukov, Chetverikov, and Kato \cite[Theorem~2]{CCK} bound maxima with a cube-root dependence on the largest absolute entrywise covariance error, up to logarithmic factors. When the reference correlation matrix is positive definite, Lopes \cite[Theorem~2.3]{Lopes2022} achieves near-linear dependence on a standardized entrywise error. Lopes and Masini \cite[Theorem~2.2]{LM} drop positive definiteness and measure covariance error through the relative discrepancy $d$ above, obtaining a bound of order $C d\log p\,\log(1+1/d)$ for $p\ge2$. Proposition~\ref{prop:compare} removes the $\log(1+1/d)$ factor and replaces $\log p$ by $g_\Sigma^2\le 2\log(2p)$. The improvement in $d$ helps even under independence, while replacing $\log p$ by $g_\Sigma^2$ can be substantial under strong dependence. The proof adapts their integration over exterior face neighborhoods while retaining the Gaussian width throughout.

For the multiplier bootstrap, Lopes and Masini \cite[Theorem~2.3]{LM} allow unbounded observations provided every standardized contrast has sub-Gaussian norm at most $B$. Our comparison sharpens the covariance term on that exact class. Let $\widehat\Sigma$ be the raw sample covariance of $n$ iid centered observations with unit marginal variances and fix $0<\alpha<1$. Whenever $n\ge C\log(2p/\alpha)$, combining their covariance estimate \cite[Lemma~10.1]{LM} with Proposition~\ref{prop:compare} yields, with probability at least $1-\alpha$,
\[
 \rho_{\mathcal R}(\widehat\Sigma,\Sigma)
 \le C B^2 g_\Sigma^2\sqrt{\frac{\log(2p/\alpha)}{n}}.
\]
Their lemma bounds $d(\widehat\Sigma,\Sigma)$ by $C B^2$ times the square-root factor, which in their equation~(10.1) is multiplied by $\log(p)\log(n)$. Proposition~\ref{prop:compare} therefore tightens the bootstrap covariance error under their original assumptions and estimator, and can be paired with their sampling CLT or any other applicable rectangle CLT.

When the coordinates are bounded, Theorem~\ref{thm:sample} goes a step further by replacing the coordinate count in the leading estimation term with the contrast width $s_\Sigma$. At $a=0$, the leading term at fixed confidence becomes $C g_\Sigma^2 s_\Sigma/\sqrt n$ for fixed envelope constants. The short-arc example in Section~\ref{sec:boot} satisfies the envelope with $a>0$ even though its standardized sub-Gaussian norms diverge while both widths stay bounded. In the smooth full-rank example of Section~\ref{sec:sc}, $a=0$ and the full bootstrap achieves error $O_{\Prb}(n^{-1/2})$ uniformly in $p$.

Section~\ref{sec:sc} develops a weak-score construction and applies it to elliptical laws by exploiting the common radial factor and uniform angular distribution. Kock and Preinerstorfer \cite{KockP} show that finite marginal moments alone can fail to ensure Gaussian approximation for maxima when dimension grows polynomially in $n$. For curved sets, Chernozhukov, Chetverikov, and Kato \cite[Example~3.1]{CCKAOP} treat intersections of low-dimensional coordinate balls inside their class of sparsely convex sets. Section~\ref{sec:balls} isolates how growing projection ranks affect both the sampling CLT and the multiplier bootstrap.

\section{Anti-concentration for polyhedra and rectangles}\label{sec:boundary}
We begin with the first basic question from the introduction: how much Gaussian probability lies in a thin layer around the boundary of a polyhedron or rectangle? Classical bounds pay a logarithmic penalty in the number of faces, even when many of those faces point in nearly the same direction. It turns out that the true complexity is the positive Gaussian width of the unit face normals, and we spell out this calculation carefully because the Laplacian term that drops out by convexity here is the exact term we will retain for curved boundaries in Section~\ref{sec:convex}.

We write $G\sim N(0,I_p)$. Given a finite nonempty family $\mathcal U:=\{u_1,\ldots,u_m\}$ of unit vectors in $\R^p$, we measure the spread of these normal directions by their \emph{positive Gaussian width},
\begin{equation}\label{eq:complexity}
 \Wp(\mathcal U):=\E\left(\max_{1\le j\le m}\ip{u_j}{G}\right)_+.
\end{equation}
Geometrically, $\Wp(\mathcal U)$ is the expected support function of the convex hull of $\mathcal U\cup\{0\}$ evaluated at $G$. Including the origin guarantees that even a single normal has positive width, even though its centered Gaussian projection has mean zero.

For any vector of offsets $a=(a_1,\ldots,a_m)\in\R^m$, set
\[
 f_a(x):=\max_{1\le j\le m}\{\ip{u_j}{x}-a_j\},\qquad
 P_a:=\{x:\ip{u_j}{x}\le a_j\text{ for every }j\}.
\]
Since $f_a(x)$ records the largest violation among the defining inequalities, we have $P_a=\{f_a\le0\}$. We place no restriction on $P_a$ or on the normals: $P_a$ may be unbounded, empty, or have empty interior, and the normals need not be linearly independent. As a simple check before the general statement, take $m=1$ (a single half-space $\ip{u_1}{x}\le a_1$). Then $f_a(G)$ is a shifted standard normal and $\Wp(\{u_1\})=\E(G_1)_+=(2\pi)^{-1/2}$, which is the exact peak of the standard normal density.

\begin{theorem}[Polyhedral anti-concentration]\label{thm:main}
For every $a\in\R^m$, $t\in\R$, and $h\ge0$,
\begin{equation}\label{eq:polyac}
 \Prb\{t<f_a(G)\le t+h\}\le \min\{1,h\Wp(\mathcal U)\}.
\end{equation}
In particular, with $\mathbf1:=(1,\ldots,1)\in\R^m$,
\begin{equation}\label{eq:poly}
 \gamma_p(P_{a+h\mathbf1})-\gamma_p(P_a)\le h\Wp(\mathcal U).
\end{equation}
The law of $f_a(G)$ has a Lebesgue density bounded almost everywhere by $\Wp(\mathcal U)$, and the multiplicative constant $1$ in front of $h\Wp(\mathcal U)$ cannot be decreased uniformly over all normal families.
\end{theorem}

Here \emph{dimension-free} means only that neither $p$ nor $m$ enters the bound explicitly, not that the coefficient is universal across geometries. For independent coordinate normals, $\Wp(\mathcal U)$ grows like $\sqrt{\log m}$, whereas for nearly coincident normals it can remain bounded even as both $p$ and $m$ grow without bound.

Notice the geometric distinction between the two expansions of $P_a$. The set $P_{a+h\mathbf1}$ moves every defining hyperplane outward by distance $h$, whereas the Euclidean parallel body $P_a+hB_2^p$ (with $B_2^p:=\{x:|x|\le1\}$) consists of all points within Euclidean distance $h$ of $P_a$. At sharp corners, pushing each face outward by $h$ reaches farther than a ball of radius $h$ around the corner, so the two bodies differ in general. Because $\ip{u_j}{x+w}\le a_j+h$ whenever $x\in P_a$ and $|w|\le h$, we have the inclusion
\[
 P_a+hB_2^p\subseteq P_{a+h\mathbf1},
\]
which immediately implies the same upper bound for $\gamma_p(P_a+hB_2^p)-\gamma_p(P_a)$.

\subsection{Proof of the polyhedral inequality}\label{sec:proof}

The proof rests on a single Gaussian integration by parts in which convexity makes the Laplacian nonnegative, so discarding it yields an upper bound without losing the polyhedral geometry. We smooth the maximum by a log-sum-exp approximation $f_\beta$ to justify that step, and then pass to the limits in a fixed order: with a smooth test function $\psi$ held fixed, we first let $\beta\to\infty$ to recover $f_a$, and only afterward replace $\psi$ by mollified ramps $r_\eta$ and let $\eta\downarrow 0$ with $t$ and $h$ fixed.

\begin{proof}[Proof of Theorem~\ref{thm:main}]
We proceed in three steps.

\emph{Step 1 (Smooth approximation).} Whenever two normals coincide, we may drop the larger offset without changing $f_a$ or $\Wp(\mathcal U)$, so we assume all normals are distinct. For $\beta>0$, introduce the smooth maximum and its softmax weights:
\[
 f_\beta(x):=\frac1\beta\log\sum_{j=1}^m
       \exp\{\beta(\ip{u_j}{x}-a_j)\},\qquad
 p_{\beta j}(x):=\frac{\exp\{\beta(\ip{u_j}{x}-a_j)\}}
 {\sum_{k=1}^m\exp\{\beta(\ip{u_k}{x}-a_k)\}}.
\]
Because the weights $p_{\beta j}(x)$ are nonnegative and sum to $1$, direct differentiation gives
\begin{align}
 v_\beta(x):=\nabla f_\beta(x)&=\sum_jp_{\beta j}(x)u_j,
       \qquad |v_\beta(x)|\le1,\notag\\
 \Delta f_\beta(x)&=\beta\left(\sum_jp_{\beta j}(x)|u_j|^2
                      -|v_\beta(x)|^2\right)
                    =\beta(1-|v_\beta(x)|^2)\ge0,\label{eq:lap}
\end{align}
where $\nabla$ and $\Delta$ denote the gradient and Laplacian.

\emph{Step 2 (Gaussian integration by parts).} Take any continuously differentiable, nondecreasing function $\psi:\R\to[0,1]$ with bounded derivative. We apply the Gaussian integration-by-parts identity $\E[G_kH(G)]=\E[\partial_kH(G)]$ (obtained by integrating $\partial_k\{H(x)e^{-|x|^2/2}\}$ in $x_k$) to $H(x)=\psi(f_\beta(x))(v_\beta(x))_k$ and sum over $k$. For fixed $\beta$, both $H$ and its first derivatives are bounded, so all integrals are finite and the boundary terms vanish. This yields
\begin{align}
 \E\{\psi'(f_\beta(G))|v_\beta(G)|^2\}
 &=\E\{\psi(f_\beta(G))\ip{G}{v_\beta(G)}\}
   -\E\{\psi(f_\beta(G))\Delta f_\beta(G)\}\notag\\
 &\le \E\left(\max_j\ip{u_j}{G}\right)_+
 =\Wp(\mathcal U).\label{eq:ibp}
\end{align}
The inequality in \eqref{eq:ibp} uses $\Delta f_\beta\ge0$ from \eqref{eq:lap} together with $\psi\ge0$ and the pointwise bounds
\[
 \ip{x}{v_\beta(x)}\le\max_j\ip{x}{u_j},\qquad
 \psi(f_\beta(x))\ip{x}{v_\beta(x)}
       \le\left(\max_j\ip{x}{u_j}\right)_+,
\]
noting that the second bound remains valid when the inner product on the left is negative.

\emph{Step 3 (Passage to the limit and sharpness).} With the test function $\psi$ fixed, we first let $\beta\to\infty$ to remove the smooth-maximum approximation. For every $x\in\R^p$,
\[
 f_a(x)\le f_\beta(x)\le f_a(x)+\frac{\log m}{\beta}.
\]
Because the normals are distinct, any tie between two affine functionals occurs on a proper hyperplane, and the finite union of these hyperplanes has Gaussian measure zero. Outside that union, the maximizing index is unique and $v_\beta(x)$ converges to the corresponding unit normal as $\beta\to\infty$, so $|v_\beta(G)|^2\to1$ almost surely as $\beta\to\infty$. Since $0\le\psi'(f_\beta)|v_\beta|^2\le\|\psi'\|_\infty$, dominated convergence in \eqref{eq:ibp} as $\beta\to\infty$ yields
\begin{equation}\label{eq:test}
 \E\psi'(f_a(G))\le\Wp(\mathcal U).
\end{equation}

Fix $t\in\R$ and $h>0$, and let $r$ be the piecewise linear ramp that equals $0$ on $(-\infty,t]$, increases with slope $1/h$ on $[t,t+h]$, and equals $1$ on $[t+h,\infty)$. For each $\eta>0$, convolving $r$ with a nonnegative smooth probability density supported on $[-\eta,\eta]$ produces $r_\eta$ satisfying $0\le r_\eta\le1$ and $0\le r_\eta'\le1/h$, with
\[
 r_\eta'(s)\to h^{-1}\mathbf1_{(t,t+h)}(s)
 \quad\text{as }\eta\downarrow0
 \quad\text{for }s\notin\{t,t+h\}.
\]
For any real $c$, the event $\{f_a(G)=c\}$ lies inside $\bigcup_j\{\ip{u_j}{G}=a_j+c\}$, which has probability zero. For each fixed $\eta>0$, apply \eqref{eq:test} with $\psi=r_\eta$; the limit $\beta\to\infty$ used to obtain that inequality is taken with $\eta$, $t$, and $h$ fixed. We then let $\eta\downarrow0$, keeping $t$ and $h$ fixed. Dominated convergence, using the envelope $0\le r_\eta'\le1/h$, gives
\[
 \lim_{\eta\downarrow0}\E r_\eta'(f_a(G))
 =\frac1h\Prb\{t<f_a(G)\le t+h\}
 \le\Wp(\mathcal U),
\]
which establishes \eqref{eq:polyac} after also using the trivial probability bound $1$. The case $h=0$ is trivial, and setting $t=0$ gives \eqref{eq:poly}.

Finally, \eqref{eq:polyac} shows that the distribution function of $f_a(G)$ is Lipschitz with constant $\Wp(\mathcal U)$, so it is absolutely continuous with a density bounded by $\Wp(\mathcal U)$ almost everywhere. When $m=1$, the variable $f_a(G)$ is a shifted standard normal and $\Wp(\{u_1\})=\E(G_1)_+=(2\pi)^{-1/2}$, which matches the peak of its density. To verify sharpness, now let $h\downarrow0$ with $a_1$ and $u_1$ fixed and center the interval at the mode $-a_1$:
\[
 \lim_{h\downarrow0}\frac1h
 \Prb\left\{-a_1-\frac h2<f_a(G)\le-a_1+\frac h2\right\}
 =(2\pi)^{-1/2}=\Wp(\{u_1\}).
\]
Thus no smaller universal constant can work.
\end{proof}

\subsection{Rectangles under general covariance}
For a general Gaussian vector, the marginal variances determine how shifting coordinate endpoints moves the faces of a rectangle. Standardizing each coordinate reduces the problem to Theorem~\ref{thm:main}, even when the covariance matrix is singular.

\begin{corollary}[Rectangular boundary layers]\label{cor:rect}
Let $X=(X_1,\ldots,X_p)$ be Gaussian with means $\mu_j$ and variances $\sigma_j^2>0$. Put $Z_j:=(X_j-\mu_j)/\sigma_j$ and $\sigma_{\min}:=\min_j\sigma_j$. For a rectangle
$R=\prod_{j=1}^p[\ell_j,r_j]$, with $\ell_j\le r_j$ and possibly infinite endpoints, define
\[
 R^{h,\sigma}:=\prod_{j=1}^p[\ell_j-h\sigma_j,r_j+h\sigma_j],
 \qquad R^\varepsilon:=\prod_{j=1}^p[\ell_j-\varepsilon,r_j+\varepsilon].
\]
For $h,\varepsilon\ge0$,
\begin{align}
 \Prb\{X\in R^{h,\sigma}\}-\Prb\{X\in R\}
       &\le h\E\max_{j\le p}|Z_j|,\label{eq:rectstd}\\
 \Prb\{X\in R^\varepsilon\}-\Prb\{X\in R\}
       &\le \frac{\varepsilon}{\sigma_{\min}}\E\max_{j\le p}|Z_j|.
       \label{eq:rectraw}
\end{align}
For arbitrary $b\in\R^p$, one also has
\begin{equation}\label{eq:orthant}
 \Prb\{X\le b+\varepsilon\mathbf1\}-\Prb\{X\le b\}
 \le \frac{\varepsilon}{\sigma_{\min}}\E\Bigl(\max_{j\le p}Z_j\Bigr)_+.
\end{equation}
Vector inequalities are interpreted coordinatewise, and all three statements allow singular covariance matrices.
\end{corollary}
\begin{proof}
Using a positive semidefinite square root of the covariance matrix, write $X_j=\mu_j+\sigma_j\ip{u_j}{G}$ with unit vectors $|u_j|=1$. Each finite upper endpoint of $R$ contributes the normal $u_j$, each finite lower endpoint contributes $-u_j$, and the standardized expansion $R^{h,\sigma}$ increases every corresponding offset by $h$. Applying \eqref{eq:poly} and enlarging the normal family to $\{u_j,-u_j:j\le p\}$ gives \eqref{eq:rectstd}, while the case with no finite endpoints is trivial. The inclusion $R^\varepsilon\subseteq R^{\varepsilon/\sigma_{\min},\sigma}$ then gives \eqref{eq:rectraw}. For \eqref{eq:orthant}, we retain only the positive normals $u_j$ and note that each standardized offset increases by at most $\varepsilon/\sigma_{\min}$.
\end{proof}

Setting $b_j=a_j+t$ in \eqref{eq:orthant} also bounds the probability that $\max_j(X_j-a_j)$ falls in any interval of length $\varepsilon$. Requiring $\sigma_j>0$ is necessary for uniformity across thresholds, since a degenerate coordinate produces a jump whenever an expanding face crosses its value.

When different faces move by different amounts, we can tighten the bound by restricting the Gaussian width at each stage to the faces still in motion.

\begin{remark}[Face-specific dilations]\label{rem:face-specific}
Let $Z\sim N(0,\Sigma)$ in $\R^p$, and let
$P(c):=\{x:\langle v_j,x\rangle\le c_j,\ 1\le j\le m\}$, with $\sigma_j^2:=v_j^\top\Sigma v_j>0$ for every $j$.
Increasing threshold $c_j$ by $\delta_j\ge0$ moves the standardized face by
$d_j:=\delta_j/\sigma_j$, along the unit normal $u_j:=\Sigma^{1/2}v_j/\sigma_j$ in Gaussian coordinates. For $t\ge0$ define
$\U_t:=\{u_j:d_j\ge t\}$, with $\Wp(\varnothing):=0$. Then
\[
 \Prb\{Z\in P(c+\delta)\setminus P(c)\}
 \le \int_0^\infty \Wp(\U_t)\,\dd t
 \le \bigl(\max_j d_j\bigr)\Wp(\U_0).
\]
When only face $j$ moves, the integral reduces to $d_j/\sqrt{2\pi}$, since a single unit normal has positive Gaussian width $1/\sqrt{2\pi}$.

To verify the first inequality, write $Z\stackrel{d}{=}\Sigma^{1/2}G$ and move the $j$th standardized threshold along $c_j/\sigma_j+\min(t,d_j)$. Partition $[0,\max_j d_j]$ at the distinct values of $d_j$. On any subinterval $[a,b]$ of positive length, every newly captured point already satisfies the stationary constraints at both endpoints, so it lies in the boundary layer obtained by keeping only the moving constraints, all of which advance by $b-a$. By \eqref{eq:poly}, this subinterval contributes at most $(b-a)\Wp(\U_b)$. Summing over subintervals gives the integral because $\U_t=\U_b$ for $a<t\le b$, and the second inequality follows from $\U_t\subseteq\U_0$ together with $\U_t=\varnothing$ for $t>\max_j d_j$.
\end{remark}

\addtocontents{toc}{\protect\setcounter{tocdepth}{2}}
\section{Curvature and anti-concentration for general convex sets}\label{sec:convex}
As in Section~\ref{sec:boundary}, let $G\sim N(0,I_p)$. For polyhedra and rectangles, dropping the Laplacian yields a sharp bound in terms of the facet normals alone. Once a convex set has a curved boundary, however, approximating it by tangent half-spaces can lose a factor of $\sqrt p$: on a $p$-dimensional ball, the supporting normals have Gaussian width of order $\sqrt p$ even though the radial density stays bounded uniformly in $p$. To capture that cancellation for an arbitrary closed convex set, we pass to all supporting directions through the signed distance function and retain the boundary curvature inside the integration-by-parts identity.

\subsection{Signed distance and Gaussian boundary layers}
Let $K\subsetneq\R^p$ be nonempty, closed, and convex. Its \emph{support function} is
\[
 h_K(u):=\sup_{y\in K}\ip{u}{y},
\]
allowing the value $+\infty$ when $K$ is unbounded. Using the supporting inequalities, we define the \emph{support-distance function}
\begin{equation}\label{eq:support-distance}
 F_K(x):=\sup_{\substack{|u|=1\\h_K(u)<\infty}}
          \{\ip{u}{x}-h_K(u)\}.
\end{equation}
Thus $F_K(x)$ records the largest violation of a supporting inequality, taking negative values in the interior of $K$, and the unit-length normalization places all inequalities on the Euclidean distance scale.

\begin{proposition}[Supporting inequalities and boundary layers]\label{prop:support}
The function $F_K$ is finite, convex, and $1$-Lipschitz, and $|\nabla F_K|=1$ Lebesgue-almost everywhere. Moreover,
\begin{equation}\label{eq:parallel}
 K=\{F_K\le0\},\qquad
 K+hB_2^p=\{F_K\le h\}\quad(h\ge0).
\end{equation}
For $x\notin K$, we have $F_K(x)=\eucldist(x,K)$, and for $x\in K$, we have $F_K(x)=-\eucldist(x,K^c)$.
\end{proposition}
\begin{proof}
Pick any $y_0\in K$. Each term in the supremum \eqref{eq:support-distance} is bounded above by $|x-y_0|$, while the separating hyperplane theorem \cite[Proposition~1.5.3]{Bertsekas} supplies at least one unit direction with $h_K(u)<\infty$, so $F_K$ is finite. As a pointwise supremum of affine functions with unit gradients, $F_K$ is convex, $1$-Lipschitz, and hence Borel measurable. On the unit sphere, $u\mapsto\ip{u}{x}-h_K(u)$ is upper semicontinuous (taking the value $-\infty$ where $h_K(u)=\infty$), so the supremum is attained \cite[Proposition~3.2.1]{Bertsekas}. At any point where $F_K$ is differentiable, every attaining unit vector $u$ satisfies $F_K(y)\ge F_K(x)+\ip{u}{y-x}$ for all $y$, so $u$ is a subgradient and must equal $\nabla F_K(x)$. By Rademacher's theorem (every Lipschitz function on $\R^p$ is differentiable Lebesgue-almost everywhere), we obtain $|\nabla F_K|=1$ almost everywhere.

If $x\notin K$, let $y$ be its metric projection onto $K$ and put $u:=(x-y)/|x-y|$. The projection inequality \cite[Proposition~1.1.9]{Bertsekas} gives $h_K(u)=\ip{u}{y}$, whence $F_K(x)\ge|x-y|$, while evaluating each supporting inequality at $y$ yields the reverse bound. If $x\in K$, a ball of radius $r$ centered at $x$ lies inside $K$ if and only if $\ip{u}{x}+r\le h_K(u)$ for all unit vectors with finite support value. The largest such radius is simultaneously $-F_K(x)$ and $\eucldist(x,K^c)$. Together these identities establish \eqref{eq:parallel}.
\end{proof}

\subsection{Anti-concentration with retained curvature}
We now work with any convex, $1$-Lipschitz function $F:\R^p\to\R$ satisfying $|\nabla F|=1$ almost everywhere, a class that includes $F_K$ as well as maxima of projected norms. Requiring unit gradient almost everywhere puts displacements across level sets on a common scale and rules out flat regions of positive volume that would create atoms in the law of $F(G)$.

When $F$ is twice continuously differentiable and convex, its Hessian is positive semidefinite and its ordinary Laplacian $\Delta F=\sum_{i=1}^p\partial_{ii}F$ is nonnegative. For a general nonsmooth convex function (such as $F(x)=|x|$ on $\R$, whose second derivative is $2\delta_0$), integrating by parts twice against any smooth compactly supported test function $\zeta\in C_c^\infty(\R^p)$ still defines a nonnegative, locally finite Borel measure $\Delta F$ (see \cite[Theorem~6.8]{EvansGariepy}) via
\[
 \int \zeta\,\dd(\Delta F)=\int F(x)\Delta\zeta(x)\,\dd x.
\]
By the Lebesgue decomposition theorem \cite[Theorem~1.31]{EvansGariepy}, we can split this measure into its absolutely continuous part (with respect to Lebesgue measure) and its singular part,
\begin{equation}\label{eq:lap-decomp}
 \Delta F=q_F(x)\,\dd x+\mu_F^s,
 \qquad q_F\ge0,\quad \mu_F^s\ge0,
\end{equation}
where $\mu_F^s$ is supported on a set of Lebesgue measure zero. Geometrically, $q_F$ measures the smooth bending of $F$, whereas $\mu_F^s$ measures sharp creases or kinks where the gradient jumps. When $F$ is smooth, $q_F$ is simply the ordinary Laplacian and $\mu_F^s=0$. For a finite maximum of affine functions, by contrast, $F$ is locally linear away from its ridges, so $q_F=0$ almost everywhere and all of $\Delta F$ sits in $\mu_F^s$ along the interfaces where the active affine function switches.

For the polyhedral violation function $f_a$ of Section~\ref{sec:boundary}, $q_{f_a}$ vanishes almost everywhere and the entire Laplacian sits in the nonnegative singular measure $\mu_{f_a}^s$, so dropping $\Delta f_a$ discards no absolutely continuous curvature. Notice that this can fail for the signed distance $F_K$ of a polyhedron: for the negative quadrant $K:=(-\infty,0]^2$, the two defining faces give $f_a(x)=\max(x_1,x_2)$ with $q_{f_a}=0$ almost everywhere, whereas on the open positive quadrant $x_1,x_2>0$ the nearest point of $K$ is the origin, so $F_K(x)=|x|$ has $q_{F_K}(x)=1/|x|>0$ (reflecting the difference between pushing faces outward and taking a Euclidean parallel body at a corner). For a Euclidean ball in $\R^p$, $F(x)=|x|-R$ has $\ip{G}{\nabla F(G)}=|G|$ and $q_F(G)=(p-1)/|G|$. Discarding $\Delta F$ leaves $\E|G|\asymp\sqrt p$, whereas retaining $q_F$ reveals the cancellation between $|G|$ and $(p-1)/|G|$ that keeps the density bounded uniformly in $p$. In general, we therefore retain the absolutely continuous curvature $q_F$ and discard only the nonnegative singular part $\mu_F^s$. Define
\begin{equation}\label{eq:C-definition}
 H_F(x):=\ip{x}{\nabla F(x)}-q_F(x),\qquad
 \mathcal C(F):=\E\big[(H_F(G))_+\big],
\end{equation}
where values of $\nabla F$ and $q_F$ on null sets may be chosen arbitrarily.

\begin{theorem}[Anti-concentration with retained curvature]\label{thm:curvature}
Let $F:\R^p\to\R$ be convex and $1$-Lipschitz, with $|\nabla F|=1$ almost everywhere. Then $q_F$ is integrable under $\gamma_p$, and $F(G)$ has a Lebesgue density $p_F$ satisfying
\begin{equation}\label{eq:curvature-bound}
 \|p_F\|_\infty\le\mathcal C(F),\qquad
 \Prb\{t<F(G)\le t+h\}\le\min\{1,h\mathcal C(F)\}
 \quad(t\in\R,\ h\ge0),
\end{equation}
where $\|p_F\|_\infty$ is the essential supremum. In particular, for any nonempty, closed convex subset $K\subsetneq\R^p$,
\begin{equation}\label{eq:convex-layer}
 \gamma_p(K+hB_2^p)-\gamma_p(K)\le h\mathcal C(F_K).
\end{equation}
The multiplicative constant $1$ in \eqref{eq:curvature-bound} is sharp.
\end{theorem}

\begin{proof}
We proceed in two steps.

\emph{Step 1 (Mollification and Gaussian integration by parts).} Convolve $F$ with a nonnegative smooth probability density supported in the ball of radius $\eta>0$, obtaining $F_\eta$. Convexity and $1$-Lipschitz continuity pass to $F_\eta$, so $\Delta F_\eta\ge0$ and $|\nabla F_\eta|\le1$. As $\eta\downarrow0$, we have $F_\eta\to F$ uniformly, $\nabla F_\eta\to\nabla F$ almost everywhere, and $\Delta F_\eta\to q_F$ almost everywhere by differentiation of the measure $\Delta F$ (verified in Appendix~\ref{app:weak}).

Gaussian integration by parts gives
\[
 \E\Delta F_\eta(G)=\E\ip{G}{\nabla F_\eta(G)}\le\E|G|,
\]
so Fatou's lemma ensures $\E q_F(G)<\infty$. Now let $\psi:\R\to[0,1]$ be smooth and nondecreasing with bounded derivative. Repeating the integration by parts in \eqref{eq:ibp} yields
\[
 \E\{\psi'(F_\eta)|\nabla F_\eta|^2\}
 =\E\{\psi(F_\eta)\ip{G}{\nabla F_\eta}\}
   -\E\{\psi(F_\eta)\Delta F_\eta\},
\]
suppressing the argument $G$. Because $0\le\psi'(F_\eta)|\nabla F_\eta|^2\le\|\psi'\|_\infty$ and $|\psi(F_\eta)\ip{G}{\nabla F_\eta}|\le|G|\in L^1(\gamma_p)$, dominated convergence applies to the first two expectations, while Fatou's lemma applies to the nonnegative third term, giving
\[
 \E\psi'(F(G))\le\E\{\psi(F(G))H_F(G)\}\le\mathcal C(F).
\]
\emph{Step 2 (Density bound and sharpness).} Given any nonnegative $g\in C_c^\infty(\R)$ with $\int g>0$, take $\psi(s)=(\int g)^{-1}\int_{-\infty}^s g(t)\,\dd t$ to obtain $\E g(F(G))\le\mathcal C(F)\int g$. Uniform approximation extends this inequality to all nonnegative $g\in C_c(\R)$. Using continuous cutoff functions between compact sets and open neighborhoods, together with inner and outer regularity of Radon measures \cite[Theorem~1.8]{EvansGariepy}, we conclude that the law of $F(G)$ is dominated by $\mathcal C(F)$ times Lebesgue measure. That establishes \eqref{eq:curvature-bound}, and Proposition~\ref{prop:support} immediately gives \eqref{eq:convex-layer}. For an affine function $F(x)=\ip{u}{x}-a$ with $|u|=1$, the coefficient $\mathcal C(F)=(2\pi)^{-1/2}$ equals the peak density of $F(G)$, proving sharpness.
\end{proof}

As in Theorem~\ref{thm:main}, the bound has no explicit dimension factor, though $\mathcal C(F)$ itself depends on the geometry and on the specific function $F$ rather than solely on one of its sublevel sets. For the polyhedral function $F=f_a$, \eqref{eq:C-definition} gives
\begin{equation}\label{eq:active-affine}
 \mathcal C(f_a)=\E[\ip{G}{u_{I(G)}}]_+\le\Wp(\mathcal U),
\end{equation}
where $I(G)$ is the active index. Bounding the active projection by the largest positive projection recovers Theorem~\ref{thm:main} uniformly over offsets. When the boundary is curved, however, retaining $q_F$ can yield a substantial gain over using the normal directions alone. Notice also why one cannot simply approximate a curved convex function by piecewise affine maxima and discard their singular Laplacians: curvature that is absolutely continuous in the limit can sit entirely in the singular part along every piecewise affine approximation.

\subsection{The Gaussian density and its curvature correction}\label{sec:malliavin}
Theorem~\ref{thm:curvature} relies only on Gaussian integration by parts, convexity, and mollification. Comparing it with the classical Malliavin density formula clarifies why derivatives control a density without an explicit change of variables, and shows what changes when the Laplacian acquires a singular part.

No background in Malliavin calculus is needed here: in $\R^p$, the Gaussian integration-by-parts operator is simply the $L^2(\gamma_p)$-adjoint of the ordinary gradient $\nabla$. Specifically, for a differentiable vector field $v:\R^p\to\R^p$, define its \emph{Gaussian divergence} by
\begin{equation}\label{eq:gauss-div}
 \delta_\gamma v(x):=\ip{x}{v(x)}-\diver v(x),
\end{equation}
where $\diver v=\sum_{k=1}^p\partial_k v_k$. Integrating by parts coordinatewise against the Gaussian density $(2\pi)^{-p/2}e^{-|x|^2/2}$ gives $\E\ip{\nabla g(G)}{v(G)}=\E\{g(G)\delta_\gamma v(G)\}$. Given a function $f$ with $\nabla f\ne0$ almost everywhere, the normalized gradient
\begin{equation}\label{eq:normalized-grad}
 v_f:=\frac{\nabla f}{|\nabla f|^2}
\end{equation}
satisfies $\ip{\nabla f}{v_f}=1$, so the chain rule and Gaussian integration by parts convert $\E[\psi'(f(G))]$ directly into an expectation involving $\psi(f(G))$.

More precisely, let $W^{1,2}(\gamma_p)$ be the Sobolev space of functions in $L^2(\gamma_p)$ whose first weak derivatives also belong to $L^2(\gamma_p)$. A vector field $v\in L^2(\gamma_p;\R^p)$ lies in the domain of $\delta_\gamma$ if there exists $H\in L^2(\gamma_p)$ such that
\[
 \E\ip{\nabla g(G)}{v(G)}=\E\{g(G)H(G)\}
 \quad\text{for every }g\in W^{1,2}(\gamma_p),
\]
in which case we write $H=\delta_\gamma v$ and note that $\E H(G)=0$.

\begin{proposition}[Classical density representation]\label{prop:malliavin}
Suppose $f\in W^{1,2}(\gamma_p)$ satisfies $|\nabla f|>0$ almost everywhere, and $v_f$ in \eqref{eq:normalized-grad} belongs to the domain of $\delta_\gamma$. Put $H:=\delta_\gamma v_f$. Then $f(G)$ has a bounded continuous density with version
\begin{equation}\label{eq:malliavin-density}
 p_f(t)=\E\{\ind_{\{f(G)>t\}}H(G)\}.
\end{equation}
In particular,
\begin{equation}\label{eq:malliavin-bound}
 \|p_f\|_\infty\le\E[H(G)]_+=\tfrac12\E|H(G)|.
\end{equation}
\end{proposition}
\begin{proof}
For any nonnegative $g\in C_c^\infty(\R)$, set $\psi(s):=\int_{-\infty}^s g(t)\,\dd t$. The Sobolev chain rule and the divergence identity yield
\[
 \E g(f(G))=\E\ip{\nabla(\psi\circ f)(G)}{v_f(G)}
             =\E\{\psi(f(G))H(G)\}.
\]
Because $g\in C_c^\infty(\R)$ and $H\in L^2(\gamma_p)\subset L^1(\gamma_p)$, the product $g(t)\ind_{\{f(G)>t\}}H(G)$ is jointly integrable, so Fubini's theorem gives \eqref{eq:malliavin-density} for almost every $t$ and proves absolute continuity. From $\E H(G)=0$, \eqref{eq:malliavin-bound} follows immediately. Since the law of $f(G)$ is absolutely continuous, $\Prb\{f(G)=t\}=0$ for every $t\in\R$. Thus dominated convergence, with the integrable envelope $|H(G)|$, shows that the right-hand side of \eqref{eq:malliavin-density} is continuous in $t$.
\end{proof}

In Malliavin calculus notation for $T:=f(G)$, the field $v_f$ is $DT/\|DT\|_{\mathcal H}^2$ and $\delta_\gamma$ is the divergence operator $\delta$ on the Gaussian Hilbert space $\mathcal H$. Here $\mathcal H=\R^p$ and $DT=\nabla f(G)$, so Proposition~\ref{prop:malliavin} is the finite-dimensional specialization of Nualart and Nualart \cite[Proposition~7.1.3]{Nualart}.

When $f$ is twice differentiable, expanding $\delta_\gamma v_f$ yields
\begin{equation}\label{eq:general-H}
 H(x)=\frac{\ip{x}{\nabla f(x)}-\Delta f(x)}{|\nabla f(x)|^2}
 +\frac{2\ip{\nabla f(x)}{\nabla^2 f(x)\nabla f(x)}}{|\nabla f(x)|^4}.
\end{equation}
Controlling this expression in general requires bounding both higher derivatives and inverse moments of $|\nabla f|$. When $|\nabla f|=1$ everywhere, however, $v_f$ is simply $\nabla f$, the second term vanishes, and $H(x)$ reduces to the Gaussian radial drift minus the Laplacian.

\subsubsection*{The singular part of the curvature measure}
For a maximum of functions, $v_f$ typically leaves the $L^2$ domain of $\delta_\gamma$ because the gradient jumps across interfaces and generates a singular measure in the divergence. Under convexity, we can still write an exact identity without requiring a square-integrable divergence, and the singular piece enters with a helpful sign.

Specifically, under the hypotheses of Theorem~\ref{thm:curvature}, Appendix~\ref{app:weak} establishes the exact identity
\begin{equation}\label{eq:weak-density}
 p_F(t)=\E\{\ind_{\{F(G)>t\}}H_F(G)\}
       -\int_{\{F>t\}}\varphi_p(x)\,\mu_F^s(\dd x)
 \quad\text{for almost every }t,
\end{equation}
where $\varphi_p(x)=(2\pi)^{-p/2}e^{-|x|^2/2}$. In \eqref{eq:weak-density}, the singular curvature measure $\mu_F^s$ enters with a minus sign. Because both $\varphi_p$ and $\mu_F^s$ are nonnegative, the subtracted integral $\int_{\{F>t\}}\varphi_p(x)\,\mu_F^s(\dd x)$ is nonnegative for every $t$. Discarding it therefore produces a valid upper bound,
\begin{equation}\label{eq:localized-density}
 p_F(t)\le\E\big\{\ind_{\{F(G)>t\}}[H_F(G)]_+\big\}\le\mathcal C(F)
 \quad\text{almost everywhere}.
\end{equation}
Unlike $\delta_\gamma v_f$ in Proposition~\ref{prop:malliavin}, $H_F(G)$ need not have mean zero: its mean equals $\int\varphi_p\,\dd\mu_F^s$, so keeping the singular term in \eqref{eq:weak-density} is needed for the equality even though we may drop it for the upper bound \eqref{eq:localized-density}. For $F(x)=|x|$ on $\R$, for instance, $\Delta F=2\delta_0$ and $H_F(x)=|x|$, where $\delta_0$ is the point mass at zero. The singular subtraction cancels the expectation for $t<0$ and leaves the half-normal density for $t>0$.

Even when $\mu_F^s=0$, the $L^2$ domain condition can fail: for $F(x)=|x|$ in $\R^2$, the Laplacian $1/|x|$ is integrable against $\gamma_2$ but not square integrable. Theorem~\ref{thm:curvature} and \eqref{eq:weak-density} still apply, giving an exact formula in the regular case and the upper bound \eqref{eq:localized-density} whenever singular curvature is present.

\subsection{Curvature along the boundary of a smooth convex body}\label{sec:smoothbody}
When $K$ is a compact convex body with a twice continuously differentiable ($C^2$) boundary, the Laplacian $q_{F_K}$ has an elementary multivariable-calculus interpretation in terms of how fast the outward unit normal $\nu(y)$ turns as $y$ moves along $\partial K$. For background on outward unit normals, tangent spaces, and principal curvatures of convex bodies, see \cite[Sections~1.3 and~2.5]{Schneider}.

For a tangent vector $w$ to $\partial K$ at $y$, we write $D\nu(y)w$ for the derivative of $\nu$ at $y$ in the direction $w$. Since $|\nu(y)|^2\equiv 1$, we have $\ip{\nu(y)}{D\nu(y)w}=0$, so $D\nu(y)w$ is also tangent to $\partial K$ at $y$. Representing $\partial K$ locally as the graph of a convex $C^2$ function over its tangent hyperplane shows that the tangential linear map $w\mapsto D\nu(y)w$ is symmetric and positive semidefinite. Its $p-1$ nonnegative eigenvalues $\kappa_1(y),\ldots,\kappa_{p-1}(y)$ are the \emph{principal curvatures} of $\partial K$ at $y$, and its orthogonal eigenvectors are the \emph{principal directions}. On a sphere of radius $R$, for example, $\nu(y)=y/R$, so moving a distance $\delta$ along any tangent direction rotates $\nu$ by $\delta/R$ in that same direction, giving $\kappa_1=\cdots=\kappa_{p-1}=1/R$.

Now parametrize the exterior of $K$ by the map $\Phi(y,t):=y+t\nu(y)$ for $y\in\partial K$ and $t>0$, where $y$ is the unique nearest boundary point to $x=\Phi(y,t)$, $F_K(x)=t$, and $\nabla F_K(x)=\nu(y)$. 
At a fixed $y\in\partial K$, choose an orthonormal basis $e_1,\ldots,e_{p-1}$ of principal directions. 
Moving $y$ by an infinitesimal step $\delta$ along the $i$th principal direction $e_i$ shifts $x=y+t\nu(y)$ by $\delta e_i + t(\kappa_i(y)\delta e_i)=(1+t\kappa_i(y))\delta e_i$, while shifting $t$ by $\delta$ moves $x$ by $\delta\nu(y)$ perpendicular to all $e_i$. We use these scaling factors to compute the Laplacian of $F_K$ and to express the density of $F_K(G)$ as a boundary integral.

First, we use the tangential scaling factor $1+t\kappa_i(y)$ to compute the Laplacian $q_{F_K}(x)=\diver(\nabla F_K)(x)$. Combining this scaling with the identity $\nabla F_K(\Phi(y,t))=\nu(y)$, the chain rule gives
\[
 (1+t\kappa_i(y))\nabla^2F_K(x)e_i
 =D\nu(y)e_i
 =\kappa_i(y)e_i,
\]
where the differentiation is with respect to $y$ in the tangent direction $e_i$, keeping $t$ fixed.
Thus $\nabla^2F_K(x)e_i=\{\kappa_i(y)/(1+t\kappa_i(y))\}e_i$. Along the normal ray obtained by fixing $y$ and varying $t$, the gradient remains equal to $\nu(y)$, so $\nabla^2F_K(x)\nu(y)=0$. Taking the trace of the Hessian in the orthonormal basis $\{e_1,\ldots,e_{p-1},\nu(y)\}$ gives
\begin{equation}\label{eq:principalcurv}
 q_{F_K}(x)=\sum_{i=1}^{p-1}\frac{\kappa_i(y)}{1+t\kappa_i(y)},\qquad
 H_{F_K}(x)=\langle y,\nu(y)\rangle+t-
          \sum_{i=1}^{p-1}\frac{\kappa_i(y)}{1+t\kappa_i(y)} .
\end{equation}
Inside $K$, the signed distance $F_K$ can fail to be differentiable at points with more than one nearest boundary point, and the singular measure $\mu_{F_K}^s$ in the almost-everywhere density identity \eqref{eq:weak-density} can charge that interior medial set. In dimension $p\ge2$, however, $\mu_{F_K}^s$ gives zero mass to every singleton. To see this, choose a nonnegative smooth cutoff $\zeta$ equal to $1$ on $B(x,\varepsilon)$, supported in $B(x,2\varepsilon)$, with $|\nabla\zeta|\le C/\varepsilon$.
Since $|\nabla F_K|\le1$ almost everywhere, positivity and integration by parts give
\[
 (\Delta F_K)(B(x,\varepsilon))
 \le \int \zeta\,\dd(\Delta F_K)
 =-\int \ip{\nabla\zeta}{\nabla F_K}\,\dd y
 \le C_p\varepsilon^{p-1}.
\]
Letting $\varepsilon\downarrow0$ proves the claim.
In dimension $1$, the interval $K=[-1,1]$ gives $F_K(x)=|x|-1$ and $\Delta F_K=2\delta_0$.

Outside $K$, where $t>0$ and the nearest boundary point is unique, the smooth parametrization $(y,t)\mapsto y+t\nu(y)$ has Jacobian determinant equal to the product of the $p-1$ tangential stretch factors $\prod_{i=1}^{p-1}(1+t\kappa_i(y))$. In contrast to the global almost-everywhere representation \eqref{eq:weak-density}, this change of variables gives a pointwise formula at every positive level $t>0$: writing $\dd S$ for surface area on $\partial K$,
\begin{equation}\label{eq:tube}
 p_{F_K}(t)=\int_{\partial K}\varphi_p(y+t\nu(y))
       \prod_{i=1}^{p-1}(1+t\kappa_i(y))\,\dd S(y).
\end{equation}

A planar ellipse illustrates how the curvature term varies along a single level set using only one-variable calculus. Take $K=\{x:x_1^2/a^2+x_2^2/b^2\le1\}$ with $a>b>0$ and parametrize the boundary by $y(\theta)=(a\cos\theta,b\sin\theta)$. The tangent vector $y'(\theta)=(-a\sin\theta,b\cos\theta)$ has length $s(\theta):=(a^2\sin^2\theta+b^2\cos^2\theta)^{1/2}$, so the arc-length element is $s(\theta)\,\dd\theta$. Rotating $y'(\theta)$ clockwise by $90^\circ$ and normalizing yields the outward unit normal $\nu(\theta)=(b\cos\theta,a\sin\theta)/s(\theta)$. Differentiating $\nu(\theta)$ and dividing its rate of turning $|\nu'(\theta)|$ by the boundary speed $s(\theta)$ gives the curvature $\kappa(\theta)=ab/s(\theta)^3$. Abbreviating $s=s(\theta)$, \eqref{eq:principalcurv} becomes
\[
 H_{F_K}\big(y(\theta)+t\nu(\theta)\big)
   =\frac{ab}{s}+t-\frac{ab}{s^3+t\,ab}.
\]
The boundary curvature reaches $a/b^2$ at the major-axis vertices and drops to $b/a^2$ at the minor-axis vertices, and the boundary integral \eqref{eq:tube} weights each arc by its local curvature and Gaussian density. When $a=b=R$, the formula simplifies to $(R+t)-1/(R+t)$, matching the planar ball.

The ellipse also illustrates where the interior distance loses differentiability. For a point $(x_1,0)$ on the major axis, its squared distance to $y(\theta)$ is, up to an additive constant, $(a^2-b^2)\cos^2\theta-2ax_1\cos\theta$. The minimizing cosine lies strictly between $-1$ and $1$ precisely when $|x_1|<(a^2-b^2)/a$. Each such point has two nearest boundary points, one above and one below the axis.

\subsection{Euclidean balls and simultaneous norm constraints}\label{sec:applications}
Theorem~\ref{thm:curvature} is most effective when the Gaussian radial drift and the Laplacian can be combined explicitly. We start with a single Euclidean ball, where the bound is exact, and then treat maxima of many possibly overlapping projected norms.

\subsubsection*{The exact coefficient for a Euclidean ball}
For $K=RB_2^p$ with $R\ge0$, the support-distance function is $F_K(x)=|x|-R$. Away from the origin,
\[
 \nabla F_K(x)=\frac{x}{|x|},\qquad
 q_{F_K}(x)=\frac{p-1}{|x|}.
\]
Letting $Q:=|G|$ follow the chi distribution with $p$ degrees of freedom, we obtain
\begin{equation}\label{eq:ball-C}
 \mathcal C(F_K)=\E\left[Q-\frac{p-1}{Q}\right]_+
 =g_p(\sqrt{p-1})=\sup_{r\ge0}g_p(r),
\end{equation}
where
\[
 g_p(r)=\frac{2^{1-p/2}}{\Gamma(p/2)}r^{p-1}e^{-r^2/2},\qquad r>0,
\]
with $g_1(0)=\sqrt{2/\pi}$ by continuity and $\Gamma(a)=\int_0^\infty s^{a-1}e^{-s}\,\dd s$. For $p>1$, \eqref{eq:ball-C} follows immediately from $g_p'(r)=-\{r-(p-1)/r\}g_p(r)$ by integrating from the mode $\sqrt{p-1}$ to $\infty$, while for $p=1$ it reduces to $\E|G_1|=\sqrt{2/\pi}$.

As $p$ varies, $\mathcal C(F_K)$ stays bounded uniformly and converges to $1/\sqrt\pi$ by Stirling's formula. For a quick nonasymptotic bound, $p=1$ and $p=2$ give $\sqrt{2/\pi}$ and $e^{-1/2}$, while for $p\ge3$, direct integration against $g_p$ shows that $H:=Q-(p-1)/Q$ satisfies
\[
 \E H=0,\qquad \E H^2=2+\frac1{p-2},
\]
so $\E H_+=\tfrac12\E|H|\le\tfrac12\sqrt{2+1/(p-2)}\le\sqrt3/2$. Dropping the Laplacian would have left $\E Q\asymp\sqrt p$, so retaining curvature removes the entire $\sqrt p$ loss.

While this chi-density calculation is classical (see G\"otze, Naumov, Spokoiny, and Ulyanov \cite[Theorem~2.7]{GNSU} for much more general bounds on noncentered, anisotropic squared Gaussian norms), it isolates the cancellation inside \eqref{eq:C-definition}.

\subsubsection*{Maxima of projected norms}
Now let $P_1,\ldots,P_m$ be orthogonal projections on $\R^p$ of ranks $r_j\ge1$, with arbitrary offsets $a_1,\ldots,a_m\in\R$. The projections need not commute or have orthogonal ranges. Define
\begin{equation}\label{eq:projection-F}
 F(x):=\max_{j\le m}\{|P_jx|-a_j\},\qquad Q_j:=|P_jG|.
\end{equation}
The sublevel set $\{F(G)\le t\}$ enforces the simultaneous norm constraints $|P_jG|\le a_j+t$. Although relaxing every radius by the same amount $h$ does not generally coincide with forming the Euclidean parallel body of the intersection, we can apply Theorem~\ref{thm:curvature} directly to $F$, recalling that its curvature coefficient is $\mathcal C(F)=\E[(\ip{G}{\nabla F(G)}-q_F(G))_+]$.

\begin{proposition}[Geometric bound for simultaneous norms]\label{prop:norms}
Let $I(x)$ be an active index in \eqref{eq:projection-F}. Then
\begin{align}
 \mathcal C(F)
 &=\E\left[Q_{I(G)}-\frac{r_{I(G)}-1}{Q_{I(G)}}\right]_+
 \label{eq:norm-active}\\
 &\le\E\max_{j\le m}\left[Q_j-\frac{r_j-1}{Q_j}\right]_+
 \le 2+2\sqrt{2\log(m+1)}.\label{eq:norm-envelope}
\end{align}
For every $t\in\R$ and $h\ge0$,
\begin{equation}\label{eq:norm-anti}
 \Prb\{t<F(G)\le t+h\}\le\min\{1,h\mathcal C(F)\}.
\end{equation}
These bounds are uniform in $p$, in all ranks $r_j$, and in the offsets $a_j$.
\end{proposition}
\begin{proof}
\emph{Step 1 (Curvature of the active function).} First discard duplicate pairs $(P_j,a_j)$. For any two distinct pairs, the tie set $\{|P_jx|-a_j=|P_kx|-a_k\}$ has Lebesgue measure zero: when $a_j=a_k$ it is the zero set of the nonzero quadratic polynomial $x^\top(P_j-P_k)x$, and when $c:=a_j-a_k\ne0$, squaring $|P_jx|-|P_kx|=c$ twice places it inside the zero set of
\[
 \{x^\top(P_j+P_k)x-c^2\}^2
       -4(x^\top P_jx)(x^\top P_kx),
\]
which is nonzero because its constant term is $c^4$. The kernels of the projections are also null sets. Elsewhere, the active function is smooth with
\[
 \nabla F(x)=\frac{P_{I(x)}x}{|P_{I(x)}x|},\qquad
 q_F(x)=\frac{r_{I(x)}-1}{|P_{I(x)}x|}.
\]
Theorem~\ref{thm:curvature} therefore applies and yields \eqref{eq:norm-active}.

\emph{Step 2 (Gaussian concentration envelope).} To bound the maximum in \eqref{eq:norm-envelope}, note that for every $q>0$ and integer $r\ge1$,
\begin{equation}\label{eq:radial-bound}
 \left[q-\frac{r-1}{q}\right]_+
 \le2(q-\sqrt{r-1})_+
 \le2+2(q-\sqrt r)_+.
\end{equation}
Here the first inequality follows by factoring $q^2-(r-1)$ when $q\ge\sqrt{r-1}$ (both sides vanish otherwise), and the second uses $\sqrt r-\sqrt{r-1}\le1$. Each $Q_j$ is a $1$-Lipschitz function of $G$ with $\E Q_j\le\sqrt{r_j}$, so the Gaussian exponential-moment bound in Appendix~\ref{app:concentration} gives
\[
 \E\exp\{\lambda(Q_j-\E Q_j)\}\le e^{\lambda^2/2},\qquad\lambda>0.
\]
Setting $V:=\max(0,Q_1-\E Q_1,\ldots,Q_m-\E Q_m)$, Jensen's inequality gives $\lambda\E V\le\log(m+1)+\lambda^2/2$. Minimizing over $\lambda>0$ and substituting into \eqref{eq:radial-bound} proves \eqref{eq:norm-envelope}.
\end{proof}

Keeping the expectation in \eqref{eq:norm-envelope} preserves dependence among the projections. Repeating a projection leaves the bound unchanged, and when all projections coincide, \eqref{eq:norm-active} collapses to the single-ball constant \eqref{eq:ball-C} regardless of $m$. At the opposite extreme, the $\sqrt{\log m}$ rate cannot be improved uniformly over projection families: for independent rank-one coordinate projections with $a_j=0$, the maximum $M_m:=\max_{j\le m}|G_j|$ has density
\[
 2m\phi(t)\{2\Phi(t)-1\}^{m-1},\qquad t>0.
\]
Choosing $b_m$ so that $2\{1-\Phi(b_m)\}=1/m$, standard Mills-ratio estimates give $b_m\sim\sqrt{2\log m}$ and a density at $b_m$ asymptotic to $e^{-1}\sqrt{2\log m}$ (though this does not determine the optimal numerical constants in \eqref{eq:norm-envelope}).

\subsubsection*{Standardized Gaussian blocks and chi-square statistics}
Suppose $Y_j\in\R^{r_j}$ are jointly centered Gaussian blocks with $\Cov(Y_j)=I_{r_j}$ and arbitrary dependence across blocks. Writing $Y_j=B_jG$ with $B_jB_j^\top=I_{r_j}$ makes $P_j:=B_j^\top B_j$ an orthogonal projection satisfying $|Y_j|=|P_jG|$, so Proposition~\ref{prop:norms} applies directly to $\max_j|Y_j|$. If instead $Z_j$ has positive definite covariance $V_j$, taking $Y_j:=V_j^{-1/2}Z_j$ covers the standardized norm $(Z_j^\top V_j^{-1}Z_j)^{1/2}$, even when the joint covariance across blocks is singular.

Scale still matters when squaring the norms. Put $M:=\max_j|Y_j|$ and $T:=M^2=\max_j|Y_j|^2$, and abbreviate $\mathcal C(M)$ for the curvature coefficient of $x\mapsto\max_j|P_jx|$. For $s>0$ and $\varepsilon\ge0$,
\begin{equation}\label{eq:squared-norm}
 \Prb\{s<T\le s+\varepsilon\}
 \le\mathcal C(M)\frac{\varepsilon}{\sqrt{s+\varepsilon}+\sqrt s},
\end{equation}
so $p_T(s)\le\mathcal C(M)/(2\sqrt s)$ almost everywhere on $(0,\infty)$, while at $s=0$ the bound is $\mathcal C(M)\sqrt\varepsilon$. In particular, a bounded density for $M$ does not imply a globally bounded density for squared rank-one norms.

Simultaneous bounds on low-dimensional squared norms appear in Chernozhukov, Chetverikov, and Kato \cite[Example~3.1 and Proposition~3.2]{CCKAOP} as part of their theory for sparsely convex sets, where Remark~3.1 explicitly raises the question of growing block dimension. Zhilova \cite[Lemma~A.8]{Zhilova} studies anti-concentration for simultaneous Gaussian norms in likelihood-based bootstrap inference via sphere discretizations and Gaussian-maximum bounds. Proposition~\ref{prop:norms} retains the geometric expectation while controlling it uniformly in the projection ranks, and Section~\ref{sec:radial-score} will extend this curvature bound to translated balls to establish a sampling CLT. Giessing \cite{Giessing} offers another dimension-free approach through the variance of a Gaussian supremum, which applies to the process representation of many norm statistics. Turning that description into a rank-uniform bound requires separate control of that variance, whereas the calculation above bounds the curvature term directly.

\subsection{Transfer for a general convex boundary}
Once a scalar statistic is coupled to $F(G)$, Theorem~\ref{thm:curvature} transfers the coupling error to distribution-function distance without reducing the set to facets.

\begin{proposition}[Transfer through a scalar coupling]\label{prop:coupling}
Suppose $T$ and $F(G)$ are defined on a common probability space with
$\Prb\{|T-F(G)|>h\}\le\eta$, where $h,\eta\ge0$ and $F$ satisfies Theorem~\ref{thm:curvature}. Then
\begin{equation}\label{eq:coupling-transfer}
 \sup_t|\Prb\{T\le t\}-\Prb\{F(G)\le t\}|
 \le\eta+h\mathcal C(F).
\end{equation}
\end{proposition}
\begin{proof}
On the event $\{|T-F(G)|\le h\}$, the condition $F(G)\le t-h$ implies $T\le t$, which in turn implies $F(G)\le t+h$. Hence
\[
 \Prb\{F(G)\le t-h\}-\eta
 \le\Prb\{T\le t\}
 \le\Prb\{F(G)\le t+h\}+\eta.
\]
Applying \eqref{eq:curvature-bound} to both intervals of length $h$ gives \eqref{eq:coupling-transfer}.
\end{proof}

In particular, given any coupling of a random vector $X$ with $G$, setting $T=F_K(X)$ and using $K=\{F_K\le0\}$ together with $1$-Lipschitz continuity of $F_K$ gives, for every $h\ge0$,
\[
 \big|\Prb(X\in K)-\gamma_p(K)\big|
 \le h\mathcal C(F_K)+\Prb\big(|F_K(X)-F_K(G)|>h\big)
 \le h\mathcal C(F_K)+\Prb\big(|X-G|>h\big).
\]
The middle bound uses the exact change in signed distance.
At a differentiability point $x$, the first-order change under a displacement $v$ is its normal component $\ip{\nabla F_K(x)}{v}$.
For the unit disk, a tangential step from $(1,0)$ to $(1,t)$ increases the signed distance by $\sqrt{1+t^2}-1$.
The coupling argument also works conditionally on the data when the Gaussian reference law is fixed.
Section~\ref{sec:balls} applies it to simultaneous norms.

\addtocontents{toc}{\protect\setcounter{tocdepth}{1}}
\section{Gaussian comparison and the rectangle bootstrap}\label{sec:boot}
To calibrate a simultaneous confidence band with the Gaussian multiplier bootstrap, we replace the unknown population covariance $\Sigma$ by a sample estimate $\widehat\Sigma$. How accurately must $\widehat\Sigma$ approximate $\Sigma$ for the bootstrap rectangle probabilities to match the Gaussian limit? Standard bounds compare the two matrices entry by entry and pay a penalty in the coordinate count $p$. Here we show that the probability error is governed instead by the relative variance discrepancy on pairwise sums and differences, scaled by $g_\Sigma^2$, and that estimating those contrasts from data brings in a second geometric width, $s_\Sigma$.

To set up the notation, for a centered observation $X$ with covariance $\Sigma$, we first standardize each positive-variance coordinate to unit population variance, which leaves rectangle distances unchanged. Any coordinate of variance zero is deterministic and can be removed once its threshold is checked. Write $\distR(S,\Sigma)$ for the supremum, over all axis-aligned rectangles, of the absolute difference between their probabilities under $N(0,S)$ and $N(0,\Sigma)$.

Two distinct Gaussian widths enter the rectangle bootstrap in sequence. First, given a bound on the relative variance discrepancy between a candidate covariance $S$ and the population correlation matrix $R$, the coordinate width $g_R$ (with $g_R^2$ entering Proposition~\ref{prop:compare}) controls how much rectangle probabilities can move. Second, when we estimate that relative variance discrepancy from the sample in the next subsection, we must control all marginal variances together with the variances of pairwise sums and differences, which brings in the standardized contrast width $s_\Sigma$ (written $s_R$ when $\Sigma=R$ has unit diagonal). As the two examples there illustrate, two coordinates with correlation close to $1$ can share nearly identical marginals while still requiring accurate estimation of their difference variance to decide which face of a rectangle is active.

To define both widths under the unit-variance normalization ($\Sigma_{jj}=1$), let $e_j$ be the $j$th standard basis vector, define the family of signed contrasts
\[
 \cV:=\{e_j:1\le j\le p\}\ \cup\
 \{e_j-e_k,e_j+e_k:1\le j<k\le p\},
\]
and put $\sigma_v^2:=v^\top\Sigma v$. For $G\sim N(0,\Sigma)$, set
\begin{equation}
 g_\Sigma:=\E\max_j |G_j|,
 \qquad
 s_\Sigma:=\E\max_{\substack{v\in\cV\\\sigma_v>0}}
                  \frac{|v^\top G|}{\sigma_v}.
 \label{eq:widths}
\end{equation}
Both widths depend only on the correlation matrix $\Sigma$ and are invariant to duplicating coordinates. If $r=\rank(\Sigma)$, both maxima are suprema of unit projections of a standard Gaussian vector in $\R^r$, so $\sqrt{2/\pi}\le g_\Sigma\le s_\Sigma\le\sqrt r$.

Lopes and Masini \cite[Theorem~2.2]{LM} quantify covariance error through the relative variance discrepancy on $\cV$. For a population correlation matrix $R$ and a candidate covariance matrix $S$, let $d(S,R)$ be the smallest $d\ge0$ satisfying
\[
   |v^\top(S-R)v|\le d\,v^\top Rv\qquad(v\in\cV),
\]
taking $d(S,R)=+\infty$ when no finite $d$ works. Notice what this relative metric enforces in the extreme case where two coordinates are nearly identical ($R_{jk}\approx1$): the difference $v=e_j-e_k$ has tiny variance $2(1-R_{jk})$, so $d(S,R)$ requires $S$ to match that difference variance proportionally rather than merely in absolute error. Lopes and Masini's comparison bound has order $d\log(2p)\log(1+1/d)$. The next proposition removes the $\log(1+1/d)$ factor and replaces $\log(2p)$ by $g_R^2$.

\begin{proposition}[Relative Gaussian comparison]\label{prop:compare}
For $G\sim N(0,R)$, we have
$\distR(S,R)\le 1\wedge Cg_R^2 d(S,R)$.
\end{proposition}

Any perturbation along a nearly degenerate contrast must be small relative to that contrast's own variance, which is why the factors $1\pm R_{jk}$ enter the Gaussian interpolation proof in Appendix~\ref{app:rectangle}. The resulting estimate depends linearly on the relative discrepancy while preserving the intrinsic width of the signed normals.

\subsection{Estimating the contrasts}
Suppose $X_1,\ldots,X_n$ are independent copies of the centered vector $X$, with $\norm X_\infty\le B$ almost surely. A naive sub-Gaussian bound requires every standardized contrast to stay uniformly controlled regardless of how small its variance is. That condition breaks down as soon as a rare shock acts on a tiny pairwise difference, even when the coordinates themselves are bounded. We therefore allow the standardized envelope to grow logarithmically as $\sigma_v$ shrinks. Write $\ell(t):=\log(e+1/t)$ for $t>0$. For constants $K\ge1$ and $a\ge0$, we assume that all nonzero pair contrasts satisfy
\begin{equation}
 \norm{v^\top X}_{L^\infty}\le K\sigma_v\ell(\sigma_v)^a,
 \qquad v=e_j\pm e_k,\quad \sigma_v>0 .
 \label{eq:slack}
\end{equation}
Throughout, ratios omit zero-variance contrasts, which vanish almost surely in the sample as well. Writing $\bar X:=n^{-1}\sum_iX_i$, generic chaining on the standardized contrasts combined with Proposition~\ref{prop:compare} yields the following conditional bound.

\begin{theorem}[Bootstrap covariance under logarithmic contrast envelopes]\label{thm:sample}
Let $n\ge2$ and suppose \eqref{eq:slack} holds. Put $L_n:=\log(en)$. With probability at least $1-2e^{-u}$, for $u\ge1$, both
$\widehat\Sigma^{\,\mathrm{raw}}:=n^{-1}\sum_iX_iX_i^\top$ and
$\widehat\Sigma^{\,\mathrm{cen}}:=n^{-1}\sum_iX_iX_i^\top-\bar X\bar X^\top$
satisfy
\begin{equation}
 \distR(\widehat\Sigma,\Sigma)
 \le 1\wedge C_{B,K,a}\,g_\Sigma^2
 \left\{
 L_n^a\,\frac{s_\Sigma+\sqrt u}{\sqrt n}
 +L_n^{2a}\,\frac{s_\Sigma^2 L_n+u}{n}
 \right\}.
 \label{eq:main}
\end{equation}
\end{theorem}

When $g_\Sigma$ and $s_\Sigma$ remain bounded for fixed $B,K,a$, \eqref{eq:main} gives a rate of $O_{\Prb}(\log^a(en)/\sqrt n)$ even as the rank of $\Sigma$ grows. Appendix~\ref{app:est} states the underlying mixed-tail chaining bound before simplifying the fine-scale term, using the $L^2$ and $L^\infty$ distances between the centered linear and quadratic contrast functions. The extra factor $L_n$ in the second term of \eqref{eq:main} arises from bounding a packing number in the population contrast metric.

To see how Theorem~\ref{thm:sample} improves on a raw coordinate count, place $p$ directions along a short circular arc, perturb all coordinates together by a rare random slope, and add a tiny independent component at each grid point so that $\Sigma$ has full rank. Specifically, for $p\ge2$ and $0<\eta\le1/4$, set $t_j:=j\eta/p$, $b_j:=(\cos t_j,\sin t_j)$, and $\epsilon:=\eta/p^2$. Let $U,U',W_1,\ldots,W_p$ be independent Rademacher signs, let $I$ be an independent Bernoulli variable with mean $q:=\ell(\eta)^{-2a}$, put $V:=IU'/\sqrt q$, and define
\[
 X_j:=\frac{U\cos t_j+V\sin t_j+\epsilon W_j}{\sqrt{1+\epsilon^2}} .
\]
Each coordinate has unit variance and is bounded by $1+\eta\ell(\eta)^a+\epsilon\le C_a$.

We now verify the contrast envelope \eqref{eq:slack} and check that the sub-Gaussian norm diverges. For any distinct pair with angular spacing $h:=|t_j-t_k|>0$, the chord length $|b_j-b_k|$ is of order $h\ge p\epsilon$. Hence the standard deviation of $X_j-X_k$ is comparable to $h$, whereas $|X_j-X_k|\le C h\ell(\eta)^a$, which verifies \eqref{eq:slack} for differences because $h\le\eta$. Pairwise sums have standard deviations bounded away from zero. At the two endpoints of the grid, the coefficient of $V$ in the standardized difference is bounded below by a positive constant. Thus, when $a>0$ and $\eta\downarrow0$, both the $L^\infty$ norm and the $\psi_2$ norm of this standardized difference diverge, the former like $\ell(\eta)^a$ and the latter because it exceeds $c/\sqrt q$ with probability at least $q/2$ for small $\eta$.

To evaluate $s_\Sigma$, replace the common variables $U,V$ and the Rademacher variables $W_1,\ldots,W_p$ by independent standard normals $Z_0,Z_1,Z'_1,\ldots,Z'_p$, respectively. Every standardized contrast has common-component coefficients of Euclidean norm at most $1$, and because $\epsilon/h\le1/p$ for differences while denominators for sums and singletons are bounded below, the contribution from $Z'_1,\ldots,Z'_p$ is bounded in magnitude by $C p^{-1}\max_j|Z'_j|$. Thus
\[
 s_\Sigma\le \E\sqrt{Z_0^2+Z_1^2}+\frac Cp\,\E\max_j|Z'_j|\le C .
\]
Even though $\rank(\Sigma)=p$, Theorem~\ref{thm:sample} yields error $O_{a,u}(L_n^a/\sqrt n)$ over all rectangles uniformly in $p$ and $\eta$. At $a=1/2$, for instance, the coordinates can exhibit increasingly rare slope shocks while the comparison error stays $O_u(\sqrt{\log(en)/n})$.

In contrast to the short-arc construction above, where both $g_\Sigma$ and $s_\Sigma$ remain bounded, the two widths can also differ widely. Take $X_j=(U+n^{-1}V_j)/\sqrt{1+n^{-2}}$, where $U,V_1,\ldots,V_p$ are independent Rademacher signs and $p=\lceil\exp(n^2)\rceil$. Because the common sign $U$ dominates every coordinate while the private noise has scale $n^{-1}$, we still have $g_\Sigma=O(1)$, whereas taking differences cancels $U$ and leaves disjoint standardized contrasts with $s_\Sigma\asymp\sqrt{\log p}$. For independent standard normals $G_0,G'_1,\ldots,G'_p$, the population Gaussian vector has coordinates $(G_0+n^{-1}G'_j)/\sqrt{1+n^{-2}}$. Since $n^{-1}\max_j G'_j\to\sqrt2$ in probability, its nonpositive orthant probability tends to $\Phi(-\sqrt2)$.

In fact, $\distR(\widehat\Sigma^{\,\mathrm{raw}},\Sigma)$ does not converge to zero in probability in this example. To see this, suppress the common factor $(1+n^{-2})^{-1/2}$, which preserves rectangle distance, and index the sample copies by $i$. Given the data, the multiplier coordinates differ from $T_n^*:=n^{-1/2}\sum_i g_i U_i$ by at most $n^{-3/2}\sum_i|g_i|$, where $T_n^*$ is standard normal. This last displacement is at most $2n^{-1/2}$ except on an event of conditional probability $O(n^{-1})$, by Chebyshev's inequality for $n^{-1}\sum_i|g_i|$. Hence the conditional nonpositive orthant probability of the raw multiplier tends to $1/2$, whereas the corresponding probability under $N(0,\Sigma)$ tends to $\Phi(-\sqrt2)$. These different limits imply that $\distR(\widehat\Sigma^{\,\mathrm{raw}},\Sigma)$ does not tend to zero in probability, showing that bounded $g_\Sigma$ alone does not ensure consistency of the covariance comparison.

Despite this failure, the raw Gaussian multiplier bootstrap consistently approximates the sampling law over rectangles. To see this, note that the sampling coordinates differ from $T_n:=n^{-1/2}\sum_i U_i$ by at most $n^{-1/2}$. Let $\ell_*$ be the largest lower endpoint of a rectangle and $r_*$ its smallest upper endpoint. Tighten or relax each finite face by $h:=2n^{-1/2}$ and intersect with the line of equal coordinates. The resulting scalar intervals are $[\ell_*+h,r_*-h]$ and $[\ell_*-h,r_*+h]$, with crossed endpoints giving the empty set. Their standard Gaussian probabilities differ by at most $4h/\sqrt{2\pi}$, even when the inner interval is empty. Bracketing each law by these intervals and applying scalar Berry--Esseen to $T_n$ bounds the distance between the sampling and conditional bootstrap laws by $O(n^{-1/2})$. This establishes consistency of the raw Gaussian multiplier bootstrap over rectangles.

\subsection{From Gaussian comparison to coverage}
Let $S_n$ be the target statistic and $G_\Sigma$ its Gaussian benchmark.
For a class $\mathcal A$ of measurable sets, put $r_n(\mathcal A):=\sup_{A\in\mathcal A}|\Prb(S_n\in A)-\Prb(G_\Sigma\in A)|$.
Write $\Prb^*$ for the conditional probability kernel obtained by holding the sample fixed and integrating over independent standard normal multipliers $g_i$.
Under $\Prb^*$ the sum $G^*:=n^{-1/2}\sum_i g_i X_i$ has law $N(0,\widehat\Sigma^{\,\mathrm{raw}})$.
Replacing $X_i$ by $X_i-\bar X$ gives the centered version. For either choice, the triangle inequality gives
\begin{equation}\label{eq:transfer}
 \sup_{A\in\mathcal A}|\Prb^*(G^*\in A)-\Prb(S_n\in A)|
 \le r_n(\mathcal A)+
 \sup_{A\in\mathcal A}|\Prb^*(G^*\in A)-\Prb(G_\Sigma\in A)|.
\end{equation}
For rectangles, Theorem~\ref{thm:sample} bounds the second term, while any applicable rectangle CLT supplies the first.

To see how these errors affect coverage, consider a scalar statistic $T:=f(S_n)$ such that $\{x:f(x)\le t\}\in\mathcal A$ for every $t\in\R$.
Write $F_0(t):=\Prb\{f(G_\Sigma)\le t\}$ and $\widehat F(t):=\Prb^*\{f(G^*)\le t\}$.
Define the quantiles
\[
 q(u):=\inf\{t\in\R:F_0(t)\ge u\},\qquad
 \widehat q_v:=\inf\{t\in\R:\widehat F(t)\ge v\}
\]
for $u,v\in(0,1)$.
For fixed $v$, the critical value $\widehat q_v$ is measurable in the data, because $\widehat F(t)$ is measurable for each $t$ and monotonicity allows us to restrict the infimum to rational $t$.

For an arbitrary class $\mathcal A$, the supremum on the right of \eqref{eq:transfer} need not be measurable.
We need only a measurable event $\mathcal E$ with $\Prb(\mathcal E)\ge1-\beta$ on which
\[
 \big|\Prb^*(G^*\in A)-\Prb(G_\Sigma\in A)\big|\le\delta
 \qquad\text{for every }A\in\mathcal A.
\]
Here $\delta,\beta\ge0$. Suppose $F_0$ is continuous, so $F_0(q(u))=u$ for $0<u<1$.
Then, for every $v\in(0,1)$,
\[
 \left|\Prb\{T\le\widehat q_v\}-v\right|
 \le r_n(\mathcal A)+\delta+\beta.
\]
The upper bound is immediate if $v+\delta\ge1$.
Otherwise put $t_+:=q(v+\delta)$. On $\mathcal E$, we have $\widehat F(t_+)\ge F_0(t_+)-\delta=v$.
Thus $\widehat q_v\le t_+$ on $\mathcal E$, and
\[
 \Prb\{T\le\widehat q_v\}
 \le\Prb\{T\le t_+\}+\Prb(\mathcal E^c)
 \le F_0(t_+)+r_n(\mathcal A)+\beta
 =v+\delta+r_n(\mathcal A)+\beta.
\]
The lower bound is immediate if $v\le\delta$.
Otherwise put $t_-:=q(v-\delta)$. For every $t<t_-$, we have $F_0(t)<v-\delta$.
Hence on $\mathcal E$ we have $\widehat F(t)\le F_0(t)+\delta<v$ for all such $t$, so $\widehat q_v\ge t_-$.
It follows that
\[
 \Prb\{T\le\widehat q_v\}
 \ge\Prb(\{T\le t_-\}\cap\mathcal E)
 \ge\Prb\{T\le t_-\}-\Prb(\mathcal E^c)
 \ge F_0(t_-)-r_n(\mathcal A)-\beta
 =v-\delta-r_n(\mathcal A)-\beta.
\]
Because the upper and lower bounds sandwich the random critical value $\widehat q_v$ between the deterministic thresholds $t_-$ and $t_+$ on the event $\mathcal E$, we only ever evaluate the sampling error $r_n(\mathcal A)$ on the nonrandom sublevel sets $\{T\le t_-\}$ and $\{T\le t_+\}$. As a result, the same sample may determine both the statistic $T$ and the critical value $\widehat q_v$, and the conditional bootstrap distribution $\widehat F$ may have atoms.

\section{Intrinsic rectangle central limit theorems}\label{sec:sc}
The bootstrap error bound \eqref{eq:transfer} splits into two pieces: the conditional Gaussian comparison from Section~\ref{sec:boot}, and the sampling error $r_n(\mathcal A)$ of approximating the normalized sum $S_n$ by its Gaussian limit. How can we establish a rectangle central limit theorem whose error depends on the intrinsic width $g_\Sigma$ rather than $\sqrt{\log p}$, even without sub-Gaussian tails or nondegenerate covariance? In this section we develop a two-block weak-score approach that uses the geometry of the tested coordinate directions, and we apply it to skewed normal variance--mean mixtures and elliptical observations requiring only four radial moments.

To formulate the directional comparison, let $W\in\R^r$ be a latent random vector and $G\sim N(0,I_r)$. Given a finite family $\U$ of unit normals and the polyhedral violation function $f_a(x)=\max_{u\in\U}\{\ip{u}{x}-a_u\}$ from Section~\ref{sec:boundary}, define $p_\U(z):=\max_{u\in\U}|\langle u,z\rangle|$, $w(\U):=\E p_\U(G)$, and $\rho_\U(W,G):=\sup_a|\Prb(f_a(W)\le0)-\Prb(f_a(G)\le0)|$. Taking $\U$ to be both signs of the normalized rows of a linear observation map recovers the rectangle distance.

An \emph{integrable weak score} of $W$ is a measurable map $\rho_W:\R^r\to\R^r$ such that $\E|\rho_W(W)|<\infty$ and
\[
 \E\nabla h(W)=-\E[\rho_W(W)h(W)],\qquad h\in C_c^\infty(\R^r).
\]
See Nourdin, Peccati, and Swan \cite[Definition~II.1]{NPS} for a discussion of this integration-by-parts definition of the score.

\begin{proposition}[Intrinsic directional comparison]\label{prop:score}
Suppose $W\in\R^r$ has a density and $\E|W|<\infty$. Let $v(W)$ be an integrable \emph{Stein correction} for $W$,
meaning that
\begin{equation}\label{eq:correction}
 \E[\Delta f(W)-W\cdot\nabla f(W)]
 =\E[v(W)\cdot\nabla f(W)],\qquad f\in C_c^\infty(\R^r).
\end{equation}
Then
\begin{equation}\label{eq:scorecomparison}
 \rho_\U(W,G)\le
 \min\left\{1,\frac\pi2 w(\U)\,\E p_\U(v(W))\right\}.
\end{equation}
If $W$ has an integrable weak score $\rho_W$, then $v(W)=-\rho_W(W)-W$ is an admissible
choice.
\end{proposition}
\begin{proof}
Set $h=\mathbf1\{f_a\le0\}$ and let
\[
 Q_s h(x):=\E h(e^{-s}x+\sqrt{1-e^{-2s}}\,G)
\]
be the Gaussian Ornstein--Uhlenbeck semigroup. For $s>0$, put
\[
 a'_u:=\frac{a_u-e^{-s}\langle u,x\rangle}
                 {\sqrt{1-e^{-2s}}},\qquad u\in\U.
\]
Then
\[
 Q_s h(x)=\Prb\{f_{a'}(G)\le0\}
 =\Prb\{\langle u,G\rangle\le a'_u
                  \text{ for every }u\in\U\}.
\]
Shifting $x$ by $\varepsilon z$ changes each offset $a'_u$
by at most
\[
 \frac{e^{-s}|\varepsilon|}{\sqrt{1-e^{-2s}}}\,p_\U(z),
\]
so the shifted event is bracketed between uniformly tightened and uniformly relaxed polyhedra at that radius. Applying \eqref{eq:polyac} and differentiating at $\varepsilon=0$ yields
\[
 |z\cdot\nabla Q_s h(x)|
 \le\frac{e^{-s}}{\sqrt{1-e^{-2s}}}\,w(\U)p_\U(z).
\]
Integrating along the semigroup and invoking \eqref{eq:correction} then gives
\[
 |\E h(W)-\E h(G)|
 \le w(\U)\E p_\U(v(W))
 \int_0^\infty\frac{e^{-s}}{\sqrt{1-e^{-2s}}}\,\dd s
 =\frac\pi2w(\U)\E p_\U(v(W)).
\]
To make the integration rigorous, integrate first over a compact subinterval of $(0,\infty)$ with smooth spatial cutoffs, remove the cutoffs using integrability of $W$ and $v(W)$, and pass to the full time integral using the integrability of $e^{-s}(1-e^{-2s})^{-1/2}$. Because $W$ has a density, the polyhedral boundary is a null set.
\end{proof}

For an iid sum, splitting the sample into two independent blocks separates two distinct regularity requirements: the first block supplies an average of centered weak Stein kernels (requiring only a weak kernel for each individual observation), while the weak score is required only for the second block, whose sum can admit a density and an integrable score even when a single observation does not. Independence between the two blocks then allows us to hold the second block fixed when applying the Stein kernel of the first, and to hold the first block fixed when integrating by parts against the score of the second. Recall that, for a centered random vector $Y\in\R^r$ with $\E|Y|<\infty$, an \emph{integrable symmetric weak Stein kernel} is a Borel measurable map $\tau:\R^r\to\R^{r\times r}$ such that $\tau(Y)=\tau(Y)^\top$ almost surely, $\E\norm{\tau(Y)}_{\HS}<\infty$, and
\begin{equation}\label{eq:stein-kernel}
 \E[Y\cdot\nabla f(Y)]=\E[\ip{\tau(Y)}{\nabla^2 f(Y)}],\qquad f\in C_c^\infty(\R^r).
\end{equation}
See Ledoux, Nourdin, and Peccati \cite[equation~(2.1) and Remark~2.1(c)]{LNP} for this formulation and its relation to the stronger vector formulation of a Stein kernel.

\begin{theorem}[A two-block rectangle CLT]\label{prop:blocks}
Let $Y_1,\ldots,Y_n$ be iid, centered, and isotropic in $\R^r$, with an integrable
symmetric weak Stein kernel $\tau$. For $n\ge2$, put
\[
 \ell:=\lfloor n/2\rfloor,\qquad k:=n-\ell,\qquad
 a:=\sqrt{\ell/n},\qquad b:=\sqrt{k/n},
\]
and define the independent blocks and their sum by
\[
 A:=\ell^{-1/2}\sum_{i=1}^{\ell}Y_i,\qquad
 B:=k^{-1/2}\sum_{i=\ell+1}^nY_i,\qquad S_n:=aA+bB.
\]
Suppose $B$ has a density and an integrable weak score $Q:=\rho_B(B)$. Let
\[
 \overline H_\ell:=\frac1\ell\sum_{i=1}^{\ell}\{\tau(Y_i)-I_r\},
 \qquad
 \mathcal S_{\ell,k}(\U):=\E p_\U(\overline H_\ell Q).
\]
Then
\begin{equation}\label{eq:scorewidth}
 \rho_\U(S_n,G)\le
 \min\left\{1,\frac{\pi}{2b}\,w(\U)\mathcal S_{\ell,k}(\U)\right\}.
\end{equation}
In particular, a bound $\mathcal S_{\ell,k}(\U)\le C_{\U}/\sqrt n$ gives an intrinsic
$n^{-1/2}$ approximation rate without a probability cutoff.
\end{theorem}
\begin{proof}
Testing the weak Stein kernel identity \eqref{eq:stein-kernel} against truncated quadratic functions gives $\E\tau(Y_i)=I_r$, so the first block $A$ has weak kernel
\[
 T_A(A)=I_r+\E[\overline H_\ell\mid A].
\]
By exchangeability, $\E[A\mid S_n]=aS_n$. Because $A$ and $B$ are independent, applying the weak Stein kernel identity \eqref{eq:stein-kernel} for $A$ while holding $B$ fixed (by product-measure disintegration) and cancelling $a$ gives
\[
 \E[S_n\cdot\nabla f(S_n)]=\E[\ip{T_A(A)}{\nabla^2 f(S_n)}].
\]
The main step is a single integration by parts in the independent block $B$, which converts the second derivative into a first derivative against the score $Q$. Using the symmetry of $T_A$ and the chain-rule factor $b^{-1}$ from differentiating $\nabla f(aA+bB)$ with respect to $B$, we see that
\[
 v(S_n):=b^{-1}\E[(T_A(A)-I_r)Q\mid S_n]
\]
satisfies \eqref{eq:correction}. Two applications of conditional Jensen's inequality, exploiting the independence of the blocks, give
\[
 \E p_\U(v(S_n))
 \le b^{-1}\E p_\U((T_A(A)-I_r)Q)
 \le b^{-1}\mathcal S_{\ell,k}(\U).
\]
Because $T_A(A)-I_r$ and $Q$ are independent and integrable, their product lies in $L^1$, ensuring that the conditional expectation $v(S_n)$ is well-defined and integrable. Finally, $S_n$ inherits a density from $B$. Proposition~\ref{prop:score} completes the proof.
\end{proof}

Only the convolution block $B$ needs a score, while individual summands need only admit the weak kernel $\tau$. If $Q$ has sub-Gaussian marginals satisfying $\|\langle z,Q\rangle\|_{L^q}\le K_\rho\sqrt q\,|z|$ for $q\ge2$, then conditioning on $\overline H_\ell=H$ yields
\[
 \E_Q p_\U(HQ)\le C K_\rho\,\E_g p_\U(Hg),\qquad g\sim N(0,I_r),
\]
by Talagrand's comparison inequality \cite[Corollary~8.5.6]{Vershynin}, applied to the processes $u\mapsto\ip{Hu}{Q}$ and $u\mapsto\ip{Hu}{g}$ indexed by $\{0\}\cup\U\cup(-\U)$. The weak-score identity gives $\E Q=0$ by a smooth cutoff approximation, and the assumed moment bound yields the required increment comparison with the Gaussian metric $(u,v)\mapsto|H(u-v)|$. Taking the outer expectation keeps track of how $\overline H_\ell$ acts on the tested directions.

\subsection*{A full-rank example with a uniform bootstrap rate}
A smooth variant of the short-arc construction from Section~\ref{sec:boot} lets us evaluate both terms of \eqref{eq:transfer} explicitly. For $p\ge2$, set $t_j:=j/(4p)$ and $\epsilon:=1/(4p^2)$. In $\R^{p+2}$, take two common unit vectors $e_0,e_1$ and $p$ private unit vectors $e'_j$, all mutually orthogonal, and observe the projections of a latent vector $Y$ onto the unit directions
\[
 u_j:=\frac{e_0\cos t_j+e_1\sin t_j+\epsilon e'_j}{\sqrt{1+\epsilon^2}},
 \qquad 1\le j\le p .
\]
Let all coordinates of $Y$ be independent with density proportional to $(1-y^2/7)^2$ on $[-\sqrt7,\sqrt7]$. Direct integration shows that each coordinate has unit variance, bounded scalar Stein kernel $\tau(y)=(7-y^2)/6$, and square-integrable score $-4y/(7-y^2)$. The product law therefore has a diagonal Stein kernel, and the $p$ observed coordinates have a full-rank covariance matrix because each carries its own private direction.

Set $\mathcal U=\{\pm u_j:j\le p\}$. Since $p_\U(z)\le |z_0|+|z_1|+\epsilon\sum_j|z'_j|$, we have $w(\U)\le C$ uniformly in $p$. Each diagonal entry of $\overline H_\ell$ has second moment $O(1/\ell)$. Because the score of a normalized scalar sum is the conditional expectation of the normalized sum of individual scores given that sum, every coordinate of $Q$ also has bounded second moment. Independence of the two blocks then gives $\E p_\U(\overline H_\ell Q)\le C(2+\epsilon p)/\sqrt{\ell}$, so Theorem~\ref{prop:blocks} gives a rectangle CLT error of $O(n^{-1/2})$.

For the covariance term, any two distinct common loadings are separated by at least $c/p$, while each private loading has length $O(p^{-2})$. Every contrast involves only two common entries and two private entries, all bounded, with a coefficient vector whose $\ell_1$ norm is at most twice its $\ell_2$ norm, so \eqref{eq:slack} holds with $a=0$. Just as in the short-arc calculation, the private part of any normalized Gaussian contrast is bounded by $C p^{-1}\max_j|G'_j|$, giving $s_\Sigma\le C$. Combining Theorem~\ref{thm:sample} with \eqref{eq:transfer} yields a full rectangle bootstrap error of $O_{\Prb}(n^{-1/2})$ uniformly in $p$ for both the raw and centered sample covariances, even though the observation rank equals $p$.

\addtocontents{toc}{\protect\setcounter{tocdepth}{2}}
\subsection{Normal variance--mean mixtures}\label{sec:mixture}
When a common random mixing factor shifts both the mean and the variance of every coordinate, we obtain a family of skewed distributions whose Gaussian component can be compared conditionally. The Gaussian comparisons from Sections~\ref{sec:boot} and~\ref{sec:sc} give sharp rectangle bounds once we identify the scalar mean fluctuation in the mixture model and construct a block score for the elliptical model below. 
For two random vectors $U,V$ in $\R^p$, write $\rho_{\cR}(U,V)$ for the supremum over rectangles of $|\Prb(U\in R)-\Prb(V\in R)|$. For any covariance matrix $K$, let $Z_K\sim N(0,K)$, drop deterministic coordinates ($K_{jj}=0$), and define the marginally standardized coordinate width $g_K:=\E\max_{j:K_{jj}>0}|Z_{K,j}|/\sqrt{K_{jj}}$ (with $g_0:=0$). Similarly, define $s_K$ by applying \eqref{eq:widths} to the correlation matrix of the remaining positive-variance coordinates, forming the pairwise sums and differences after marginal standardization (with $s_0:=0$).

Let $(A_i,Z_i)$ be iid pairs of a scalar random variable and a random vector in $\R^p$, with $A_i\ge0$, $\E A_i=m>0$, $\Var(A_i)=v<\infty$, and $Z_i\sim N(0,\Sigma_0)$ independent of $A_i$. Given $b\in\R^p$, define the centered observations, their normalized sum, and their covariance by
\[
 Y_i:=b(A_i-m)+\sqrt{A_i}\,Z_i,\qquad
 S_n:=n^{-1/2}\sum_{i=1}^nY_i,\qquad M:=m\Sigma_0+vbb^\top .
\]
Because the Gaussian part has conditional mean zero, $\Cov(Y_i)=M$, and all fluctuations of the conditional mean are carried by the single scalar sum $T_n:=n^{-1/2}\sum_i(A_i-m)$. Write $d_K$ for the univariate Kolmogorov distance. Before stating the general bound, keep in mind the pure scale-mixture case $b=0$: then $Y_i=\sqrt{A_i}\,Z_i$ has no mean shift at all, and only the random scale fluctuation $\sqrt v/(m\sqrt n)$ enters the rectangle error.

\begin{theorem}[Normal variance--mean mixtures]\label{thm:mix}
Let $v>0$ and $N\sim N(0,1)$. Then
\[
 \rho_{\cR}(S_n,Z_M)\le
 1\wedge\left\{\pi g_{\Sigma_0}^2\frac{\sqrt v}{m\sqrt n}
                  +2d_K(T_n,\sqrt v\,N)\right\}.
\]
If $\rho_3:=\E|A_i-m|^3<\infty$, let $q_b:=b^\top M^+ b$, where $M^+$ is the Moore--Penrose inverse. Then
\begin{equation}\label{eq:mixsmoothed}
 \rho_{\cR}(S_n,Z_M)
 \le 1\wedge\frac C{\sqrt n}
     \left(g_{\Sigma_0}^2\frac{\sqrt v}{m}+\rho_3 q_b^{3/2}\right).
\end{equation}
When $b=0$, the first bound holds without the scalar distance term $2d_K(T_n,\sqrt v\,N)$. When $v=0$, the sum $S_n$ has exact law $N(0,M)$.
\end{theorem}
\begin{proof}
\emph{Step 1 (Conditional scale comparison).} Set $\bar A:=n^{-1}\sum_i A_i$. Holding the mixing variables $(A_i)$ fixed, $S_n$ has the law of $bT_n+\sqrt{\bar A}\,Z'$, where $Z'\sim N(0,\Sigma_0)$ is independent of $(A_i)$. For any fixed shift, Proposition~\ref{prop:compare} already compares $\sqrt{\bar A}\,Z'$ with $\sqrt m\,Z'$ at cost $C g_{\Sigma_0}^2|\bar A/m-1|$, because rescaling a covariance by $q$ changes every positive contrast variance by the same relative factor $|q-1|$.

To obtain the explicit constant $\pi$, apply Proposition~\ref{prop:score} on the Gaussian support to $W=\sqrt q\,G$ with $G\sim N(0,I_r)$, where $r=\rank(\Sigma_0)$. When $q\ge1/4$, the score of $W$ is $\rho_W(x)=-x/q$, so we may take $v(W)=-\rho_W(W)-W=(q^{-1}-1)W$ in \eqref{eq:correction}. This Stein correction satisfies $\E p_\U(v(W))=g_{\Sigma_0}|q-1|/\sqrt q$. When $q<1/4$ and $\Sigma_0\ne0$, the trivial bound $1$ is at most $\pi g_{\Sigma_0}^2|q-1|$ since $g_{\Sigma_0}^2\ge2/\pi$, while for $\Sigma_0=0$ the scale error vanishes. Taking expectations at $q=\bar A/m$ produces the first term.

Once the scale is replaced by $\sqrt m$, we approximate $T_n$ by $\sqrt v\,N$, taking $N$ independent of $Z'$. The resulting vector $b\sqrt v\,N+\sqrt m\,Z'$ has law $N(0,M)$. Holding $Z'$ fixed, the set of scalars $t$ for which $bt+\sqrt m\,Z'$ lies in a given rectangle is an interval. Its probabilities under $T_n$ and $\sqrt v\,N$ differ by at most $2d_K(T_n,\sqrt v\,N)$, even if $T_n$ has atoms. Averaging over $Z'$ and combining with the scale comparison establishes the first bound.

\emph{Step 2 (Gaussian smoothing refinement).} For \eqref{eq:mixsmoothed}, assume $b\ne0$. For $x\in\ker M$, the inequality $M\succeq vbb^\top$ gives $0=x^\top Mx\ge v(b^\top x)^2$, so $b\in(\ker M)^\perp=\operatorname{ran}M$. On $H:=\operatorname{ran}M$, write $M_H$ for the positive definite restriction of $M$ and set $c:=M_H^{-1/2}b$, so $|c|^2=q_b>0$. Since both $M$ and $bb^\top$ vanish on $H^\perp$, $M-\alpha bb^\top\succeq0$ is equivalent, by congruence with $M_H^{-1/2}$, to $I_H-\alpha cc^\top\succeq0$. The latter matrix acts by $1-\alpha q_b$ on $\operatorname{span}\{c\}$ and by $1$ on $c^\perp\cap H$, proving the equivalence with $\alpha q_b\le1$ for $\alpha\ge0$.

Setting $h^2:=q_b^{-1}-v\ge0$, we can decompose the fixed-scale Gaussian as $Z_{M-q_b^{-1}bb^\top}+bhN$ with independent terms. Conditioning on the first term leaves a scalar comparison between $T_n+hN$ and $N(0,v+h^2)$. Writing $hN$ as the sum of $nk$ independent $N(0,h^2/(nk))$ variables (whose third absolute moments sum to $h^3\E|N|^3/\sqrt{nk}$), applying the classical univariate Berry--Esseen inequality for independent, not necessarily identically distributed summands, and letting $k\to\infty$ bounds the interval error by $C\rho_3/\{\sqrt n(v+h^2)^{3/2}\}$.
\end{proof}

Notice that the width entering Theorem~\ref{thm:mix} is $g_{\Sigma_0}$ from the base Gaussian component. For $b\ne0$, the quantity $h^2:=q_b^{-1}-v\ge0$, introduced in Step~2 of the proof, measures how much of that Gaussian variation smooths the mean shift along $b$. When $b$ has a component outside the range of $\Sigma_0$, no smoothing occurs ($h=0$ and $q_b=1/v$). At the other extreme, a pure scale mixture ($b=0$) requires only a finite second moment of $A_i$. For a covariance-standardized Student distribution with $\nu>4$ degrees of freedom, $A=(\nu-2)/\chi_\nu^2$ has mean $1$ and variance $2/(\nu-4)$, yielding a rectangle CLT error of at most $\pi g_{\Sigma_0}^2\sqrt{2/\{n(\nu-4)\}}$.

\subsection{Elliptical observations}\label{sec:elliptical}
Spherical symmetry offers a second route to verifying the weak-score hypotheses. Let $L\in\R^{p\times r}$ have full column rank $r\ge1$, and set
\[
  X_i:=R_i\Theta_i,\qquad Y_i:=L X_i,\qquad
  S_n:=n^{-1/2}\sum_iY_i,\qquad \Sigma:=LL^\top .
\]
Here $(R_i,\Theta_i)$ are iid pairs in which $\Theta_i$ is uniform on the unit sphere in $\R^r$ and independent of the nonnegative radius $R_i$, normalized so that $\E R_i^2=r$ (hence $\Cov(X_i)=I_r$). The normalized fourth radial moment $\kappa_4:=\E R_i^4/r^2$ controls fluctuations of the conditional variance $R_i^2/r$, which has variance $\kappa_4-1$. Discrete radii and point mass at zero are permitted.

\begin{theorem}[Elliptical rectangle CLT]\label{thm:ellip}
Let $g_\Sigma:=\E\max_{j:\Sigma_{jj}>0}|G_j|/\sqrt{\Sigma_{jj}}$ for $G\sim N(0,\Sigma)$ (with $g_0:=0$). If $\kappa_4<\infty$, then for every rank $r\ge1$,
\begin{equation}\label{eq:ellipall}
  \rho_{\cR}(S_n,Z_\Sigma)\le 1\wedge Cg_\Sigma^2\sqrt{\kappa_4/n}.
\end{equation}
For $r\ge6$ we also have
\begin{equation}\label{eq:ellipsplit}
 \rho_{\cR}(S_n,Z_\Sigma)\le 1\wedge
 \left\{Cg_\Sigma^2\left(\sqrt{\frac{\kappa_4-1}{n}}+
                   \sqrt{\frac{\kappa_4}{n(r-1)}}\right)
                         +\frac{C\kappa_4}{n}\right\}.
\end{equation}
For $R_i=\sqrt r$ almost surely, $r\ge6$, and $n\ge8$, this sharpens to
\begin{equation}\label{eq:ellipfixed}
 \rho_{\cR}(S_n,Z_\Sigma)\le 1\wedge Cg_\Sigma^2/\sqrt{n(r-1)} .
\end{equation}
\end{theorem}

The proof is carried out in Appendix~\ref{app:ellip}. For a fixed radius and $r\ge6$, the first block in Theorem~\ref{prop:blocks} admits an explicit spherical Stein kernel, pairs of observations in the second block provide a convolution score, and rotational invariance converts the norm of their product directly into the directional seminorm needed in \eqref{eq:scorewidth}.

With random radii and $r\ge6$, the argument proceeds in two stages. First, we condition on the radii $R_1,\ldots,R_n$ and set $T:=\sum_{i=1}^n R_i^2/r$, so that $\Cov(S_n\mid R_1,\ldots,R_n)=(T/n)\Sigma$. With the radii fixed (though possibly unequal), we bound the conditional rectangle distance between $S_n$ and $N(0,(T/n)\Sigma)$, controlling the convolution score through the smaller radius in each pair. Second, we average over the radii, controlling the rare configurations where a block's effective radius sum is too small and comparing $N(0,(T/n)\Sigma)$ with $N(0,\Sigma)$ via Proposition~\ref{prop:compare}. In \eqref{eq:ellipsplit}, the first term captures these radial-average fluctuations, leaving only the angular term in \eqref{eq:ellipfixed}. The low-rank regime $1\le r\le5$, where the pair-score estimate is unavailable, is handled separately in Appendix~\ref{app:ellip} via an auxiliary spherical-sum bound (Lemma~\ref{lem:spherical-sums}).

The moment condition translates directly into marginal fourth moments: factoring a standard Gaussian into radius and direction shows that $\E\langle X_i,u\rangle^4=3r\kappa_4/(r+2)$ for every unit vector $u$. When $\kappa_4$ is bounded, the bound $g_\Sigma^2\le2\log(2p)$ guarantees convergence whenever $\log^2(2p)=o(n)$, and whenever $g_\Sigma$ stays bounded, the rate is $O(n^{-1/2})$ even as the full rank grows. Rotational invariance is specific to this elliptical model, whereas both the variance--mean mixtures above and Proposition~\ref{prop:score} accommodate skewed distributions.

\subsection{The Gaussian multiplier for elliptical observations}\label{sec:ellipboot}
While the sampling CLT depends only on the marginally standardized coordinate width $g_\Sigma=\E\max_{j:\Sigma_{jj}>0}|G_j|/\sqrt{\Sigma_{jj}}$ for $G\sim N(0,\Sigma)$, estimating the covariance brings in the standardized contrast width $s_\Sigma$ obtained by dropping deterministic coordinates and applying \eqref{eq:widths} to the correlation matrix of the remaining coordinates (forming pairwise sums and differences after marginal standardization). Note that both $g_\Sigma$ and $s_\Sigma$ are invariant under rescaling $L\mapsto cL$ for any $c>0$. Under the same elliptical model, a finite fourth radial moment controls the mean relative covariance error of the raw Gaussian multiplier $G^*:=n^{-1/2}\sum_i g_iY_i$ from Section~\ref{sec:boot}.

\begin{corollary}[Elliptical multiplier bootstrap]\label{cor:ellipboot}
Under the assumptions of Theorem~\ref{thm:ellip}, with $g_\Sigma$ and $s_\Sigma$ defined via \eqref{eq:widths} on the correlation matrix of the positive-variance coordinates (forming pairwise sums and differences after marginal standardization), we have
\begin{equation}\label{eq:ellipboot}
 \E\sup_{B\in\cR}\big|\Prb^*(G^*\in B)-\Prb(S_n\in B)\big|
 \le 1\wedge C g_\Sigma^2(1+s_\Sigma)^2\sqrt{\kappa_4/n}.
\end{equation}
\end{corollary}
\begin{proof}
Remove zero-variance coordinates and standardize the remaining coordinates, keeping the same notation, which preserves rectangle distances. Set $\widehat\Sigma:=n^{-1}\sum_iY_iY_i^\top$ and define
\[
 \begin{aligned}
 D_n&:=\sup_{B\in\cR}\big|\Prb^*(G^*\in B)-\Prb(S_n\in B)\big|,&
 d_n&:=d(\widehat\Sigma,\Sigma)
 =\sup_{\substack{v\in\cV\\v^\top\Sigma v>0}}
   \frac{|v^\top(\widehat\Sigma-\Sigma)v|}{v^\top\Sigma v}.
 \end{aligned}
\]
Zero-variance contrasts vanish identically in the sample. The covariance estimate proved in Appendix~\ref{app:ellip} gives
\[
 \E d_n\le C(1+s_\Sigma)^2\sqrt{\kappa_4/n}.
\]
Conditionally on the observations, $G^*$ has law $N(0,\widehat\Sigma)$. Thus the triangle inequality \eqref{eq:transfer} and Proposition~\ref{prop:compare} give
\[
 \E D_n\le Cg_\Sigma^2\E d_n+\rho_{\cR}(S_n,Z_\Sigma).
\]
Substituting the covariance estimate and applying \eqref{eq:ellipall} from Theorem~\ref{thm:ellip} yields
\[
 \E D_n\le Cg_\Sigma^2(1+s_\Sigma)^2\sqrt{\kappa_4/n}.
\]
Since $D_n\le1$, this proves \eqref{eq:ellipboot}.
\end{proof}

When $g_\Sigma$, $s_\Sigma$, and $\kappa_4$ stay bounded, the conditional error is $O_{\Prb}(n^{-1/2})$. Using the worst-case logarithmic bounds on both widths gives the sufficient condition $\kappa_4\log^4(2p)=o(n)$ for the bootstrap, compared to $\kappa_4\log^2(2p)=o(n)$ for the sampling CLT in \eqref{eq:ellipall}. Coverage for data-dependent critical values then follows by the deterministic quantile bracketing in Section~\ref{sec:boot}.
\addtocontents{toc}{\protect\setcounter{tocdepth}{1}}

\section{Gaussian approximation and bootstrap for projected balls}\label{sec:balls}
Many simultaneous inference problems, such as joint confidence sets for multiple parameter blocks or simultaneous chi-square tests, replace axis-aligned rectangles by intersections of Euclidean balls in projected subspaces. When the block dimensions grow with the sample size, how do Gaussian approximation and the multiplier bootstrap behave? Polyhedral approximations lose the curvature of each sphere, whereas direct radial comparisons retain it. In this section we extend both the covariance comparison and the weak-score central limit theorem to intersections of projected balls with arbitrary centers, and we use an explicit skewed example to see where the ordinary multiplier bootstrap remains valid and where growing projection rank causes it to fail.

Formally, let $\mathcal P=(P_j)_{j=1}^m$ be a finite family of orthogonal projections of positive rank, let $H$ be the span of their ranges, and let $I$ denote the identity on $H$. Write $Z\sim N(0,I)$, $G_A\sim N(0,A)$ for $A\succeq0$, and $E:=A-I$. For a vector of radii $b$, put $K_b:=\{x:|P_jx|\le b_j\ \text{for all }j\}$ and define
\[
 \dist(A,I):=\sup_b|\Prb(G_A\in K_b)-\Prb(Z\in K_b)|.
\]
We also allow each projected ball to carry its own center $c_j\in\operatorname{ran}P_j$. Setting $K_{c,b}:=\{x:|P_jx-c_j|\le b_j\text{ for all }j\}$ (with negative radii producing empty sets), let $d_{\mathcal P}^{\rm tr}(A,I)$ denote the corresponding supremum over all $c$ and $b$. Such intersections need not be centrally symmetric. This discrepancy controls every threshold of the maximum of projected norms with arbitrary offsets, and it covers jointly Gaussian blocks with identity marginal covariances because writing each block as $B_jZ$ with $B_jB_j^\top=I_{r_j}$ gives $|B_jZ|=|B_j^\top B_j Z|$.

Two complementary geometric arguments are available here, and the overlapping-ball example in Subsection~\ref{sec:skew-balls} illustrates their contrast. Representing each ball through its supporting directions reduces the problem to polyhedra at the cost of a rank-dependent width, whereas comparing radii directly preserves boundary curvature and stays uniform in rank. To illustrate the latter, for $a\in\R^m$ define $F_a(x):=\max_{j\le m}\{|P_jx|-a_j\}$ and let $\kappa_{\mathcal P}:=\sup_a\mathcal C(F_a)$, which is bounded by \eqref{eq:norm-envelope}. Given any coupling $(Y,Z)$ of $N(0,A)$ and $N(0,I)$, put $M:=\max_j\bigl|\,|P_jY|-|P_jZ|\,\bigr|$. Shifting all radii inward and outward by $h>0$ yields
\begin{equation}\label{eq:coupleball}
 \dist(A,I)\le \kappa_{\mathcal P}h+\Prb(M>h).
\end{equation}
For known $A$, taking $Y=A^{1/2}Z$ gives an explicit coupling, though the sharpness of \eqref{eq:coupleball} still hinges on how tightly $M$ concentrates alongside $\kappa_{\mathcal P}$.

\subsection{A comparison on the tested directions}
Let $\mathcal U_{\mathcal P}$ be the union of the unit spheres inside the projected subspaces, and let $\mathcal S_{\mathcal P}$ be the set of all normalized nonzero differences of vectors in $\mathcal U_{\mathcal P}$. Define
\[
 w:=\E\max_j|P_jZ|,\qquad s_*:=\E\sup_{v\in\mathcal S_{\mathcal P}}|\langle v,Z\rangle|,
 \qquad \eta:=\sup_{v\in\mathcal S_{\mathcal P}}|v^\top E v|,
\]
and write $\|V\|_{\psi_2}:=\inf\{t>0:\E\exp(V^2/t^2)\le2\}$ for the sub-Gaussian norm of a random variable $V$. Because $\mathcal U_{\mathcal P}$ and $\mathcal S_{\mathcal P}$ are separable subsets of the unit sphere and the maps $v\mapsto|\langle v,Z\rangle|$ and $v\mapsto|v^\top E v|$ are continuous, both suprema $s_*$ and $\eta$ agree with suprema over countable dense subsets and are therefore measurable. Because every sphere is symmetric around the origin, $-v\in\mathcal U_{\mathcal P}$ whenever $v\in\mathcal U_{\mathcal P}$. Hence $v=(v-(-v))/|v-(-v)|\in\mathcal S_{\mathcal P}$, so $\mathcal U_{\mathcal P}\subseteq\mathcal S_{\mathcal P}$. By the same symmetry, $\mathcal S_{\mathcal P}$ also contains all normalized nonzero sums of two vectors in $\mathcal U_{\mathcal P}$, so $\eta$ controls all relative variance errors needed to compare finite families of supporting half-spaces.

\begin{theorem}[Directional comparison for projected balls]\label{thm:sec}
For every $A\succeq0$, we have $d_{\mathcal P}^{\rm tr}(A,I)\le 1\wedge Cw^2\eta$. If $A$ is the raw sample covariance of $n$ iid centered isotropic observations whose projections onto all unit directions of $H$ have sub-Gaussian norm at most $K$, then with probability at least $1-2e^{-x}$ for every $x\ge1$,
\[
 d_{\mathcal P}^{\rm tr}(A,I)\le C_K w^2
 \left\{\frac{s_*+\sqrt x}{\sqrt n}+\frac{(s_*+\sqrt x)^2}{n}\right\}.
\]
\end{theorem}
\begin{proof}
Since $c_j\in\operatorname{ran}P_j$, we have
\[
 |P_jx-c_j|
 =\sup_{\substack{v\in\operatorname{ran}P_j\\ |v|=1}}
   \{\langle v,x\rangle-\langle v,c_j\rangle\}.
\]
Thus the constraint $|P_jx-c_j|\le b_j$ is equivalent to $\langle v,x\rangle\le b_j+\langle v,c_j\rangle$ for every unit vector $v\in\operatorname{ran}P_j$. For each $j$, take a nested sequence of finite nets in the unit sphere of $\operatorname{ran}P_j$, including both orientations of every net point, with a dense union.

For each $k$, the inequalities associated with the union of the $k$th nets over all subspaces define a rectangle event for the Gaussian vector with coordinates $\langle v,Z\rangle$. This vector has unit marginal variances and expected maximum absolute coordinate at most $w$. Each nonzero vector $z$ of the form $v$, $u+v$, or $u-v$, where $u$ and $v$ belong to the union of the chosen finite nets, has $z/|z|\in\mathcal S_{\mathcal P}$, so
\[
 \frac{|z^\top(A-I)z|}{|z|^2}\le\eta.
\]
Proposition~\ref{prop:compare} therefore bounds the absolute difference between the probabilities of this finite intersection of half-spaces under $N(0,A)$ and $N(0,I)$ by $Cw^2\eta$, uniformly in $c$ and $b$. As $k\to\infty$, these finite intersections of half-spaces decrease to $K_{c,b}$. Continuity of probability from above under both laws, followed by taking the supremum over $c$ and $b$, proves the first claim.

For the sample covariance, write $A=n^{-1}\sum_{i=1}^n X_iX_i^\top$, so that $v^\top Av=n^{-1}\sum_i\langle X_i,v\rangle^2$. The matrix deviation inequality of Liaw et al.\ \cite[Corollary~1]{LMPV}, applied to the data matrix with rows $X_i^\top$, with the index set $\mathcal S_{\mathcal P}$, gives, with probability at least $1-2e^{-x}$,
\[
 \sup_{v\in\mathcal S_{\mathcal P}}
 \left|\sqrt{v^\top Av}-1\right|
 \le CK^2\frac{s_*+\sqrt x}{\sqrt n}
 =:\delta_n.
\]
On this event,
\[
 |v^\top Av-1|
 =\left|\sqrt{v^\top Av}-1\right|
  \left(\sqrt{v^\top Av}+1\right)
 \le\delta_n(2+\delta_n)
\]
for every $v\in\mathcal S_{\mathcal P}$. Hence $\eta\le2\delta_n+\delta_n^2$, and substituting this into the first bound proves the sample covariance claim.
\end{proof}

As an illustration, consider the orthogonal projections onto all coordinate subspaces spanned by $s$ of the $p$ standard basis vectors. Every vector in $\mathcal U_{\mathcal P}$ is $s$-sparse, and every vector in $\mathcal S_{\mathcal P}$ is $2s$-sparse. These sparsity properties allow us to cover $\mathcal U_{\mathcal P}$ and $\mathcal S_{\mathcal P}$ by the unions of finite $1/2$-nets of the unit spheres in coordinate subspaces corresponding to sets of $s$ coordinates and to unions of two such sets, respectively. Together with $\binom ps\le(ep/s)^s$, this gives $w^2,s_*^2\le Ch$ for $h=s\log(ep/s)$. Theorem~\ref{thm:sec} therefore bounds the sample covariance comparison by $O_{\Prb}(h^{3/2}/\sqrt n+h^2/n)$ under the sub-Gaussian assumption.

For a single high-rank ball, however, $w^2$ already grows linearly with the rank. An alternative comparison keeps the error in the expected squared radius on its natural fluctuation scale. Put $r_j:=\rank(P_j)$ and $L:=\log(em)$, and define
\[
 T:=\max_j\frac{|\tr(P_jE)|}{\sqrt{r_j}},\qquad D:=\|E\|_{\op,H}:=\sup_{\substack{v\in H\\ |v|=1}}|Ev|.
\]
Proposition~\ref{thm:joint} in Appendix~\ref{app:ball} bounds $d_{\mathcal P}(A,I)$ by $C(\sqrt L\,T+L D)$ for arbitrary projections and any $A\succeq0$. This bound accommodates a random trace error in every tested subspace without restricting the angles between subspaces.

\subsection{A weak-score CLT for simultaneous radii}\label{sec:radial-score}
To pair the covariance comparison with a sampling CLT, we keep the Stein correction projected onto the tested subspaces and allow each projected ball to have its own center. Working on the joint span $H$ entails no loss of generality, since observations in a larger ambient space can be projected onto $H$ first.

Set $p_{\mathcal P}(z):=\max_j|P_jz|$. For centers $c_j\in\operatorname{ran}P_j$ and offsets $b$, define
\[
 F_{c,b}(x):=\max_j\{|P_jx-c_j|-b_j\},\qquad
 \kappa_{\rm tr}(\mathcal P):=\sup_{c,b}\mathcal C(F_{c,b}),
\]
with $\mathcal C$ from \eqref{eq:C-definition}. Recall from \eqref{eq:C-definition} that $\mathcal C(F)=\E[(\ip{Z}{\nabla F(Z)}-q_F(Z))_+]$ retains the boundary curvature of $F$. Even when the original balls are centered at the origin ($c_j=0$), translated balls enter the proof automatically along the Ornstein--Uhlenbeck semigroup $Q_t h(x)=\E h(e^{-t}x+\sigma_t Z)$: dividing the constraint $|P_j(e^{-t}x+\sigma_t Z)|\le b_j$ by $\sigma_t$ yields $|P_j Z - (-e^{-t}P_j x/\sigma_t)|\le b_j/\sigma_t$, which shifts each center to $-e^{-t}P_j x/\sigma_t$. The next theorem therefore controls all translates simultaneously.

\begin{theorem}[Weak-score comparison for projected balls]\label{thm:radial-score}
Let $Y_1,\ldots,Y_n$ be iid, centered, and isotropic on $H$. Under the weak kernel and convolution score assumptions of Theorem~\ref{prop:blocks}, use its blocks, its centered kernel average $\overline H_\ell$, and its independent block score $Q$. Here $\ell:=\lfloor n/2\rfloor$ and $k:=n-\ell=\lceil n/2\rceil$ are the sizes of the first and second blocks, respectively. Write $\beta:=\sqrt{k/n}$. Then
\begin{equation}\label{eq:radial-score}
 \sup_{c,b}\big|\Prb(S_n\in K_{c,b})-\Prb(Z\in K_{c,b})\big|
 \le 1\wedge\frac{\pi}{2\beta}\,\kappa_{\rm tr}(\mathcal P)\,
       \E p_{\mathcal P}(\overline H_\ell Q).
\end{equation}
For $m$ projected-ball constraints, $\kappa_{\rm tr}(\mathcal P)\le C\sqrt{\log(em)}$, uniformly in their ranks. In particular, an estimate $\E p_{\mathcal P}(\overline H_\ell Q)\le B_{\mathcal P}/\sqrt n$ gives an $n^{-1/2}$ rate with coefficient $C\kappa_{\rm tr}(\mathcal P)B_{\mathcal P}$.
\end{theorem}
\begin{proof}
\emph{Step 1 (Curvature bound for translated balls).} Fix $j$ and consider the function $f_j(x):=|P_jx-c_j|-b_j$ appearing in the maximum defining $F_{c,b}$. Put $r=\rank(P_j)$, $g=P_jZ$, $u=-c_j$, and $R=|g+u|$. When $g\ne-u$, we have
\[
 J:=\langle Z,\nabla f_j(Z)\rangle-\Delta f_j(Z)
 =\frac{\langle g,g+u\rangle-(r-1)}{R}.
\]
Pick a unit vector $e\in\operatorname{ran}P_j$ aligned with $u$ (or any unit vector in $\operatorname{ran}P_j$ if $u=0$), decompose $g=g_1 e+g_\perp$, and write $q=|g_\perp|$. Since $u=|u|e$ and $R^2=(g_1+|u|)^2+q^2$, the positive part of the numerator of $J$ satisfies
\[
\begin{aligned}
 \relax [\langle g,g+u\rangle-(r-1)]_+
 &= [g_1(g_1+|u|)+q^2-(r-1)]_+\\
 &\le |g_1|\,|g_1+|u||
       +(q+\sqrt{r-1})(q-\sqrt{r-1})_+\\
 &\le R|g_1|+2q(q-\sqrt{r-1})_+.
\end{aligned}
\]
Dividing by $R>0$ and using $q\le R$, we obtain
\[
 J_+\le |g_1|+2(q-\sqrt{r-1})_+ ,
\]
where $g_1$ is standard normal and $q$ is a $1$-Lipschitz Gaussian functional with $\E q\le\sqrt{r-1}$.

To pass from $f_j$ to the maximum, put $E_j:=\{x\in H:F_{c,b}(x)=f_j(x)\}$.
Take a point $x$ of density $1$ in $E_j$ where $F_{c,b}$ has a second-order expansion and $f_j$ is smooth.
These conditions hold almost everywhere on $E_j$ by the Lebesgue density theorem \cite[Theorem~1.35]{EvansGariepy}, Alexandrov's theorem for convex functions, and the fact that $\{x:P_jx=c_j\}$ is a null set in $H$.

The expansions agree through second order (cf.\ the proof of \cite[Theorem~6.3]{EvansGariepy}).
Otherwise the first nonzero term of their difference, linear or quadratic, would be bounded away from zero on some open cap of the unit sphere.
In the corresponding cone, $F_{c,b}-f_j$ would be nonzero at all sufficiently small positive distances from $x$, contradicting the fact that $E_j$ occupies a fraction $1-o(1)$ of small balls about $x$.

Let $B$ be the Alexandrov Hessian of $F_{c,b}$ at $x$.
When we convolve the expansion with the mollifier $\rho_\eta$ of Appendix~\ref{app:weak} and take the Laplacian, only the quadratic term contributes to the limit.
Specifically,
\[
 \Delta(F_{c,b}*\rho_\eta)(x)
 =\tr B+o(\eta^2)\|\Delta\rho_\eta\|_{L^1(H)}
 =\tr B+o(1),
\]
since $\|\Delta\rho_\eta\|_{L^1(H)}=O(\eta^{-2})$.
Appendix~\ref{app:weak} identifies this limit with $q_{F_{c,b}}(x)$ almost everywhere.
Hence $\nabla F_{c,b}=\nabla f_j$ and $q_{F_{c,b}}=\Delta f_j$ almost everywhere on $E_j$.
Since $m$ is finite, these identities hold almost everywhere for all active indices simultaneously, even in the presence of ties.
As in Proposition~\ref{prop:norms}, we obtain $|\nabla F_{c,b}|=1$ almost everywhere and may compute $H_{F_{c,b}}$ using any active index.
Thus $[H_{F_{c,b}}(Z)]_+$ is almost surely at most the largest of the $m$ upper bounds on $J_+$.
Gaussian concentration gives $\mathcal C(F_{c,b})\le C\sqrt{\log(em)}$ uniformly in $c,b$, proving the bound on $\kappa_{\rm tr}(\mathcal P)$.

\emph{Step 2 (Ornstein--Uhlenbeck semigroup comparison).}
Put $h(x)=\ind\{x\in K_{c,b}\}$. For $t>0$, write
$\sigma_t:=\sqrt{1-e^{-2t}}$ and define
\[
 Q_t h(x):=\E h(e^{-t}x+\sigma_t Z),\qquad x\in H.
\]
Set
\[
 c'_j:=\frac{c_j-e^{-t}P_jx}{\sigma_t},
 \qquad
 b'_j:=\frac{b_j}{\sigma_t}.
\]
Dividing each projected-ball constraint by $\sigma_t$, we obtain
\[
 Q_t h(x)
 =\Prb\{e^{-t}x+\sigma_t Z\in K_{c,b}\}
 =\Prb\{F_{c',b'}(Z)\le0\}.
\]
By the reverse triangle inequality, replacing $x$ by
$x+\epsilon z$ changes each norm $|P_jZ-c'_j|$
by at most
\[
 \delta:=\frac{e^{-t}|\epsilon|}{\sigma_t}
                 p_{\mathcal P}(z).
\]
Hence
\[
 \Prb\{F_{c',b'}(Z)\le-\delta\}
 \le Q_t h(x+\epsilon z)
 \le \Prb\{F_{c',b'}(Z)\le\delta\}.
\]
Applying \eqref{eq:curvature-bound} separately to the intervals
$(-\delta,0]$ and $(0,\delta]$, and using
$\mathcal C(F_{c',b'})
 \le\kappa_{\rm tr}(\mathcal P)$, gives
\[
 |Q_t h(x+\epsilon z)-Q_t h(x)|
 \le \delta\,\kappa_{\rm tr}(\mathcal P).
\]
Since $Q_t h$ is smooth for $t>0$, division by $|\epsilon|$
and passage to the limit yield
\[
 |z\cdot\nabla Q_t h(x)|
 \le \frac{e^{-t}}{\sqrt{1-e^{-2t}}}
       \kappa_{\rm tr}(\mathcal P)p_{\mathcal P}(z).
\]

Combining the directional gradient bound above with the
semigroup argument in the proof of Proposition~\ref{prop:score}
and the two-block Stein correction and conditional Jensen
argument in the proof of Theorem~\ref{prop:blocks}, we obtain
\[
 |\E h(S_n)-\E h(Z)|
 \le \frac{\pi}{2\beta}\,
       \kappa_{\rm tr}(\mathcal P)
       \E p_{\mathcal P}(\overline H_\ell Q).
\]
The passage to the full time integral in the semigroup argument
is justified because $S_n$ and
$Z$ have densities on $H$ and $\partial_H K_{c,b}$, the boundary
of $K_{c,b}$ relative to $H$, has Lebesgue measure zero in $H$.
Taking the supremum over $c,b$ and using the trivial bound $1$
proves \eqref{eq:radial-score}.
\end{proof}

Conditional on the observations, letting $G^*\sim N(0,A)$, the triangle inequality gives
\[
 \sup_{c,b}\big|\Prb^*(G^*\in K_{c,b})-\Prb(S_n\in K_{c,b})\big|
 \le d_{\mathcal P}^{\rm tr}(A,I)
 +\frac{\pi}{2\beta}\kappa_{\rm tr}(\mathcal P)\,
       \E p_{\mathcal P}(\overline H_\ell Q).
\]
Theorem~\ref{thm:sec} bounds the first term uniformly over all centers, while for centered balls we may replace $d_{\mathcal P}^{\rm tr}(A,I)$ by $d_{\mathcal P}(A,I)$ and apply Proposition~\ref{thm:joint}.

\subsection{Overlapping balls under a skewed sampling law}\label{sec:skew-balls}
The following example lets us bound $\E p_{\mathcal P}(\overline H_\ell Q)$ explicitly, verify that the $n^{-1/2}$ sampling rate is sharp on a translated ball, and track the raw Gaussian multiplier bootstrap as the projection ranks grow. Fix a unit vector $u\in H$ and let
\[
 Y_i=\xi_i u+Z_i^\perp,\qquad
 \xi_i=W_i-1,\quad W_i\sim\operatorname{Exp}(1),
\]
where $Z_i^\perp$ is standard Gaussian on $H\ominus\operatorname{span}\{u\}$ independently of $W_i$, and the observations are iid. This law is centered and isotropic with skewness $\E\langle u,Y_i\rangle^3=2$, and the non-Gaussian direction $u$ may lie inside several overlapping subspaces.

\paragraph{Sampling approximation.}
Integration by parts for the exponential law gives the scalar kernel $1+\xi_i$, while Gaussian integration by parts on the independent complement gives the full Stein kernel $I+\xi_i uu^\top$. For $n\ge5$ (so $k=\lceil n/2\rceil>2$), the standardized coordinate along $u$ in the second block of size $k$ is $(T_k-k)/\sqrt k$ with $T_k\sim\operatorname{Gamma}(k,1)$ (shape $k$, rate $1$), whose score is $Q_u=\sqrt k\{(k-1)/T_k-1\}$. Computing the first two inverse moments of $T_k$ gives $\E Q_u^2=k/(k-2)$. With $\theta:=\max_j|P_ju|$, we obtain
\[
 \E p_{\mathcal P}(\overline H_\ell Q)
 =\theta\,\E|\ell^{-1}\textstyle\sum_{i\le\ell}\xi_i|\,\E|Q_u|
 \le \theta\sqrt{\frac{k}{\ell(k-2)}},
\]
so Theorem~\ref{thm:radial-score} gives error $C\kappa_{\rm tr}(\mathcal P)\theta/\sqrt n$ for $n\ge5$.

A direct score computation extends this bound to every $n\ge2$ (note that small $n$ cannot be absorbed by the trivial bound $1$ when $\theta$ is arbitrarily small, as when $u=e_2$ and the projections are onto the lines spanned by $e_1\pm\varepsilon e_2$). Let $T:=\sum_{i=1}^n W_i\sim\operatorname{Gamma}(n,1)$ and $X:=(T-n)/\sqrt n$. For every $n\ge2$, the $\operatorname{Gamma}(n,1)$ density vanishes at $0$, so integration by parts yields the integrable weak score
\[
 \rho_X(X)=\sqrt n\left\{\frac{n-1}{T}-1\right\},\qquad
 \rho_X(X)+X=\frac{X^2-1}{\sqrt n+X}.
\]
Since $\sqrt n+X=T/\sqrt n>0$, $\E T=n$, and $\E(1/T)=1/(n-1)$, we have
\[
 \E|\rho_X(X)+X|
 \le \E\left[\frac{X^2+1}{\sqrt n+X}\right]
 =\frac{2\sqrt n}{n-1}
 \le \frac{4}{\sqrt n}.
\]
The independent Gaussian complement contributes zero to the Stein correction, so $v(S_n):=-(\rho_X(X)+X)u$ satisfies \eqref{eq:correction} on $H$. Applying the directional gradient estimate in Step~2 of the proof of Theorem~\ref{thm:radial-score} directly to $v(S_n)$ (before the two-block substitution) and integrating in time yields, for every $n\ge2$,
\[
 \sup_{c,b}\big|\Prb(S_n\in K_{c,b})-\Prb(Z\in K_{c,b})\big|
 \le \frac{2\pi\,\kappa_{\rm tr}(\mathcal P)\theta}{\sqrt n}.
\]
A complementary bound of order $C/\sqrt n$ holds uniformly over any family of projected balls: conditioning on the exactly Gaussian complement reduces the intersection of translated balls along any line parallel to $u$ to an interval (possibly empty or unbounded), and applying the scalar Berry--Esseen bound (or the scalar case of the score estimate above) before integrating over the complement removes both rank and $m$ dependence. Either bound can be smaller depending on whether $\kappa_{\rm tr}(\mathcal P)\theta$ is small or large.

The $n^{-1/2}$ rate is attained within the class of translated balls. In dimension $1$, take the interval $[0,1]$ (the ball of radius $1/2$ centered at $1/2$). Applying Stirling's formula to the density of $(\sum_iW_i-n)/\sqrt n$ uniformly on $[0,1]$ yields
\[
 f_n(x)=\phi(x)\left[1+\frac{x^3-3x}{3\sqrt n}+O(n^{-1})\right],
\]
where $\phi$ is the standard normal density. Since $\{(1-x^2)\phi(x)\}'=(x^3-3x)\phi(x)$, integrating from $0$ to $1$ gives a signed probability difference of $-\phi(0)/(3\sqrt n)+O(n^{-1})$, confirming the $n^{-1/2}$ lower bound.

\paragraph{Conditional multiplier comparison.}
Partition $\R^{3s}$ into three blocks of $s$ coordinates, test the two balls supported on blocks $1,2$ and $2,3$ respectively (each of rank $r=2s$), and align $u$ with a coordinate in the shared block $2$. Let $A=n^{-1}\sum_iY_iY_i^\top$ be the raw sample covariance and $G^*\mid Y_1,\ldots,Y_n\sim N(0,A)$. For either ball, $|P_jY_i|^2$ is the sum of $r-1$ independent squared standard normals and $\xi_i^2$. Since $\E\xi_i^4=9$, its variance is $2r+6$, so $T=O_{\Prb}(n^{-1/2})$ in \eqref{eq:joint} uniformly in $s$.

To bound $D=\norm{A-I}_{\op,H}$, decompose $A-I$ along $u$ and $u^\perp$. The variance error along $u$ is $O_{\Prb}(n^{-1/2})$, the Gaussian sample covariance on $u^\perp$ has operator-norm error $O_{\Prb}(\sqrt{s/n}+s/n)$ by the matrix deviation inequality \cite[Corollary~1]{LMPV}, and conditional on $(\xi_i)$, the cross block is Gaussian with covariance $n^{-2}\sum_i\xi_i^2$ times the identity on $u^\perp$, giving norm $O_{\Prb}(\sqrt{s/n})$. Combining \eqref{eq:joint} with the sampling bound yields
\begin{equation}\label{eq:fullBalls}
 \sup_b\big|\Prb^*(G^*\in K_b)-\Prb(S_n\in K_b)\big|
 =O_{\Prb}\!\left(n^{-1/2}+\sqrt{s/n}+s/n\right),
\end{equation}
which establishes bootstrap consistency whenever $s=o(n)$, with the trace term $T$ fluctuating on the usual $n^{-1/2}$ scale.

Even in dimension $1$, both the raw and the centered multiplier can incur error of order $n^{-1/2}$ under this skewed law. At radius $1$, write $g(v):=2\Phi(1/\sqrt v)-1$ for the probability that a $N(0,v)$ variable falls in $[-1,1]$, with $g(0):=1$. The raw multiplier uses $\widehat v_{\rm raw}:=n^{-1}\sum_i\xi_i^2$, and the centered multiplier uses $\widehat v_{\rm cen}:=\widehat v_{\rm raw}-\bar\xi^2$, where $\bar\xi:=n^{-1}\sum_i\xi_i$. Since $g'(1)=-\phi(1)$, $\Var(\xi_i^2)=8$, and $\bar\xi^2=O_{\Prb}(n^{-1})$, the delta method gives the same nondegenerate $N(0,8\phi(1)^2)$ limit for $\sqrt n\{g(\widehat v)-g(1)\}$ under either choice of $\widehat v$. The scaled sampling discrepancy $\sqrt n\{\Prb(|S_n|\le1)-g(1)\}$ is a bounded deterministic sequence by the score bound. Subtracting it from a sequence with a nondegenerate normal limit cannot yield convergence to zero in probability.

Why does the ordinary multiplier fail once the projection rank $r=2s$ grows proportionally to $n$, even though the sampling CLT holds at rate $O(n^{-1/2})$ uniformly in $r$? To see why on a single ball $P_j$, we switch the order of conditioning. The multiplier law $\Prb^*(G^*\in\cdot)$ of $G^*=n^{-1/2}\sum_i g_iY_i$ is defined by conditioning on the sample $(Y_i)$ and integrating over the iid standard normal weights $(g_i)$. If we instead condition on the weights $(g_i)$ and integrate over the sample, the $r-1$ Gaussian coordinates inside the tested ball become independent $N(0,v_n)$ variables sharing the common random scale factor $v_n:=n^{-1}\sum_i g_i^2$, so their squared norm has conditional law $v_n\chi^2_{r-1}$ with $v_n$ and $\chi^2_{r-1}$ independent. The single skewed coordinate has unconditional second moment $1$, so its squared norm divided by $\sqrt{2r}$ vanishes in probability. Averaging back over the weights, when $r/n\to c>0$ the scalar CLTs for $v_n$ and $\chi^2_{r-1}$ yield the unconditional weak limit
\[
 (|P_jG^*|^2-r)/\sqrt{2r}\ \Longrightarrow\ N(0,1+c),
\]
whereas the sampling statistic $(|P_jS_n|^2-r)/\sqrt{2r}$ converges to $N(0,1)$ (corresponding to $v_n=1$). This single discrepancy rules out conditional bootstrap consistency over $K_b$: if $\sup_b|\Prb^*(|P_jG^*|\le b)-\Prb(|P_jS_n|\le b)|\to 0$ in probability, then evaluating at the deterministic sequence of radii $b_n:=\sqrt{r+\sqrt{2r}}$ and taking expectations (justified by dominated convergence because the probabilities lie in $[0,1]$) would force $\Prb(|P_jG^*|\le b_n)-\Prb(|P_jS_n|\le b_n)\to 0$, contradicting the distinct limits $\Phi(1/\sqrt{1+c})\ne\Phi(1)$. Thus, in this overlapping-ball example, the sampling rate stays $O(n^{-1/2})$ uniformly in $r$, the ordinary multiplier is consistent in the regime $r=o(n)$, and it breaks down whenever $r/n\to c>0$.

\subsection{An open comparison for general subspaces}
Even for two one-dimensional radii, changing the angle between subspaces can produce a first-order probability shift. Let $(Y_1,Y_2)$ be a centered bivariate Gaussian vector with unit marginal variances and correlation $\rho\in(-1,1)$, and denote its joint density by $p_\rho$. Then, for $b>0$, the derivative of $\Prb(|Y_1|\le b,|Y_2|\le b)$ with respect to $\rho$ is $2\{p_\rho(b,b)-p_\rho(b,-b)\}$, which is positive for $0<\rho<1$ and blows up like $(1-\rho)^{-1/2}$ as $\rho\uparrow1$. Exact marginal variances therefore do not prevent a first-order joint discrepancy.

Theorem~\ref{thm:sec} measures covariance error solely on normalized differences of tested directions, at the price of a factor $w^2$ that grows with projection rank. Conversely, \eqref{eq:joint} keeps the boundary control uniform in rank, but measures covariance error on the full joint span. Whether there exists a comparison that is linear in a \emph{local relative} covariance error while preserving the curvature gain (with a coefficient determined purely by the family of radii) remains open. Even a single ball of growing rank shows that the radial trace term must stay explicit, and neither the directional argument nor the rotation argument in Appendix~\ref{app:ball} yields both features at once.

\clearpage
\appendix
\numberwithin{equation}{section}
\numberwithin{theorem}{section}
\numberwithin{proposition}{section}
\numberwithin{lemma}{section}
\numberwithin{corollary}{section}

\section{Weak integration by parts and the curvature measure}\label{app:weak}
Throughout this appendix, let $G\sim N(0,I_p)$ and let $F$ satisfy the assumptions of Theorem~\ref{thm:curvature}. Here we justify the limiting steps in Section~\ref{sec:convex} and prove the exact density identity \eqref{eq:weak-density} from Subsection~\ref{sec:malliavin}. We first establish local convergence of the mollified curvature measures and then control their Gaussian tails to pass to a global identity.

Fix a nonnegative smooth probability density $\rho$ supported in the unit ball, and put $\rho_\eta(x):=\eta^{-p}\rho(x/\eta)$ and $F_\eta:=F*\rho_\eta$. Each $F_\eta$ is smooth and convex with $|\nabla F_\eta|\le1$ and bounded second derivatives for fixed $\eta>0$. Since $F_\eta\to F$ locally uniformly, their nonnegative Laplacians converge as distributions. Because every positive distribution is represented by a locally finite Radon measure \cite[Theorem~1.39]{EvansGariepy}, the limit is the measure $\Delta F$ in \eqref{eq:lap-decomp}, meaning that $\Delta F_\eta$ converges weakly against all continuous compactly supported test functions. By distributional convolution,
\[
 \Delta F_\eta=(\Delta F)*\rho_\eta
                 =q_F*\rho_\eta+\mu_F^s*\rho_\eta.
\]
Lebesgue differentiation \cite[Theorem~1.33]{EvansGariepy} gives $q_F*\rho_\eta\to q_F$ almost everywhere. Since $\mu_F^s$ has zero Lebesgue density almost everywhere \cite[Theorem~1.31(ii)]{EvansGariepy}, we also have
\[
 0\le(\mu_F^s*\rho_\eta)(x)
 \le\|\rho\|_\infty\eta^{-p}\mu_F^s(B(x,\eta))\longrightarrow0
\]
for almost every $x$. Together with uniform convergence $F_\eta\to F$ and almost-everywhere convergence $\nabla F_\eta\to\nabla F$, this justifies the Fatou step in the proof of Theorem~\ref{thm:curvature}.

To retain the full curvature measure in a global identity, we need uniform Gaussian tail control. Choose a smooth cutoff $\chi_R:\R^p\to[0,1]$ equal to $1$ on $B(0,R)$, vanishing outside $B(0,2R)$, and satisfying $|\nabla\chi_R|\le c/R$. Integrating by parts against $\varphi_p$ gives
\[
 \int\chi_R\varphi_p\,\Delta F_\eta\,\dd x
 =\E\{\chi_R(G)\ip{G}{\nabla F_\eta(G)}\}
    -\E\ip{\nabla\chi_R(G)}{\nabla F_\eta(G)}.
\]
For fixed $R$, letting $\eta\downarrow0$ gives
\[
 \int\chi_R\varphi_p\,\dd(\Delta F)
 \le \E|G|+\frac cR.
\]
Letting $R\to\infty$ and applying Fatou's lemma with respect to the nonnegative measure $\Delta F$ yields $\int\varphi_p\,\dd(\Delta F)<\infty$.
Subtracting the cutoff identity for $F_\eta$ from the full integration-by-parts identity gives the uniform tail bound
\begin{equation}\label{eq:curvature-tail}
 \int(1-\chi_R)\varphi_p\,\Delta F_\eta\,\dd x
 \le\E\{|G|\ind_{\{|G|>R\}}\}+\frac cR\Prb\{|G|>R\}.
\end{equation}
Moreover, since $\varphi_p\,\dd(\Delta F)$ is a finite measure, the dominated convergence theorem gives $\int(1-\chi_R)\varphi_p\,\dd(\Delta F)\to0$ as $R\to\infty$.

Now let $\psi:\R\to\R$ be bounded and continuously differentiable with bounded derivative. Local weak convergence of $\Delta F_\eta$, uniform convergence $F_\eta\to F$, and the tail estimate \eqref{eq:curvature-tail} combine to give
\[
 \int\psi(F_\eta(x))\varphi_p(x)\Delta F_\eta(x)\,\dd x
 \longrightarrow\int\psi(F(x))\varphi_p(x)\,\Delta F(\dd x).
\]
Passing to the limit in the smooth integration-by-parts identity, and using $|\nabla F|^2=1$ almost everywhere on the left, yields
\begin{equation}\label{eq:weak-ibp}
 \E\psi'(F(G))
 =\E\{\psi(F(G))\ip{G}{\nabla F(G)}\}
   -\int\psi(F(x))\varphi_p(x)\,\Delta F(\dd x).
\end{equation}
In particular, setting $\psi\equiv1$ gives
\[
 \int\varphi_p\,\dd(\Delta F)=\E\ip{G}{\nabla F(G)},\qquad
 \E H_F(G)=\int\varphi_p\,\dd\mu_F^s.
\]

Finally, given $g\in C_c^\infty(\R)$, take $\psi(s):=\int_{-\infty}^s g(t)\,\dd t$. Because $g\in C_c^\infty(\R)$, $H_F\in L^1(\gamma_p)$, and $\varphi_p\,\dd\mu_F^s$ is a finite measure, all integrands are jointly integrable, so splitting $\Delta F=q_F\,\dd x+\mu_F^s$ and applying Fubini's theorem in \eqref{eq:weak-ibp} yields
\[
 \E g(F(G))
 =\int_\R g(t)\left[
   \E\{\ind_{\{F(G)>t\}}H_F(G)\}
   -\int_{\{F>t\}}\varphi_p(x)\,\mu_F^s(\dd x)
   \right]\dd t.
\]
By Theorem~\ref{thm:curvature}, $F(G)$ admits a Lebesgue density, so uniqueness of densities establishes \eqref{eq:weak-density} almost everywhere. As the one-dimensional example $F(x)=|x|$ illustrates, this representation naturally accommodates jumps in $p_F$.

\section{Gaussian exponential moments for Lipschitz functions}\label{app:concentration}
Throughout this appendix, let $G\sim N(0,I_p)$. For completeness, we record the standard Gaussian moment-generating-function bound used in Proposition~\ref{prop:norms}. Because every projected norm is a $1$-Lipschitz function of the same Gaussian vector, no independence across norms is required.

\begin{lemma}[Gaussian exponential moments]\label{lem:gaussian-mgf}
If $f:\R^p\to\R$ is $1$-Lipschitz, then
\[
 \E e^{\lambda(f(G)-\E f(G))}\le e^{\lambda^2/2},\qquad\lambda\in\R.
\]
\end{lemma}
\begin{proof}
We first derive Gross's Gaussian logarithmic Sobolev inequality \cite{Gross}. For any smooth function $g$ bounded above and away from zero with bounded derivatives, put $\Ent(g):=\E(g\log g)-\E g\log\E g$ and consider the Ornstein--Uhlenbeck semigroup $Q_sg(x):=\E g(e^{-s}x+\sqrt{1-e^{-2s}}G)$, whose generator is $\Delta-x\cdot\nabla$. Differentiating $\E\{(Q_sg)\log(Q_sg)\}$ in $s$, integrating by parts, and integrating from $0$ to $\infty$ (justified by $Q_sg\to\E g$ and the boundedness of $g$) gives
\[
 \Ent(g)=\int_0^\infty\E\frac{|\nabla Q_sg|^2}{Q_sg}\,\dd s.
\]
By the commutation identity $\nabla Q_sg=e^{-s}Q_s(\nabla g)$ and Cauchy--Schwarz,
\[
 \frac{|\nabla Q_sg|^2}{Q_sg}
 \le e^{-2s}Q_s\!\left(\frac{|\nabla g|^2}{g}\right).
\]
Invariance of $\gamma_p$ under $Q_s$ and integration over $s\in(0,\infty)$ then yield
\begin{equation}\label{eq:log-sob}
 \Ent(g)\le\frac12\E\frac{|\nabla g|^2}{g}.
\end{equation}
For a bounded, smooth, $1$-Lipschitz function $f$, substituting $g=e^{\lambda f}$ into \eqref{eq:log-sob} and setting $\Lambda(\lambda):=\log\E e^{\lambda f(G)}$ gives $\lambda\Lambda'(\lambda)-\Lambda(\lambda)\le\lambda^2/2$. For $\lambda>0$, integrating the derivative of $\Lambda(s)/s$ from $0$ to $\lambda$ (where the limit at $0$ is $\E f(G)$) produces $\Lambda(\lambda)\le\lambda\E f(G)+\lambda^2/2$. Applying the same argument to $-f$ covers $\lambda<0$. A general $1$-Lipschitz function follows by smooth truncation and mollification (both preserving the Lipschitz constant) and dominated convergence, using $|f(x)|\le|f(0)|+|x|$ to guarantee Gaussian exponential integrability.
\end{proof}

\section{Gaussian interpolation on faces and their intersections}\label{app:rectangle}
To prove Proposition~\ref{prop:compare}, recall that $g_R=\E\max_j|G_j|$ for $G\sim N(0,R)$ and that $d(S,R)$ is the worst-case relative variance error on the signed contrasts $\cV$. We first bound the Gaussian mass along the faces and codimension-two ridges of an orthant. For a positive definite correlation matrix $R$, write $F_R(b):=\Prb(G\le b)$ with coordinatewise inequalities. We claim that
\begin{align}
 \sum_j\partial_jF_R(b)&\le Cg_R,\label{eq:faces}\\
 \sum_j(1+|b_j|)\partial_jF_R(b)
   +\sum_{j<k}(1-R_{jk}^2)\partial_{jk}F_R(b)&\le Cg_R^2 .
 \label{eq:ridges}
\end{align}
Following the exterior-neighborhood construction of Lopes and Masini \cite[Lemma~9.3]{LM}, take the relative interior of a face with active index set $I$ of size $|I|\in\{1,2\}$, so $x_i=b_i$ for $i\in I$ and $x_j<b_j$ for $j\notin I$. To each point $x$ on this face, attach the exterior ray $y=x+\sum_{i\in I}t_iRe_i$ with $0<t_i<h_I:=[4(1+\max_{i\in I}|b_i|)]^{-1}$. For every feasible point $z\in\{u\le b\}$, we have
\[
 (y-x)^\top R^{-1}(z-x)=\sum_{i\in I}t_i e_i^\top(z-x)=\sum_{i\in I}t_i(z_i-b_i)\le 0,
\]
because $t_i>0$ and $z_i\le b_i$ for every $i\in I$. Since $R^{-1}$ is positive definite, this variational inequality identifies $x$ as the unique nearest point to $y$ in $\{u\le b\}$ under the $R^{-1}$ inner product. Because $x$ uniquely determines its active face $I=\{i:x_i=b_i\}$, no point $y$ can lie in two different exterior regions, so the regions attached to distinct faces are pairwise disjoint. In the coordinates $(x_{I^c},t_I)$, the Jacobian is $\det R_{II}$ (which equals $1$ when $|I|=1$ and $1-R_{jk}^2$ when $|I|=2$), while the Gaussian density ratio between $y$ and $x$ is $\exp(-t_I^\top b_I-t_I^\top R_{II}t_I/2)$, bounded below by an absolute constant on $0<t_i<h_I$. On this region we also have $1+\norm y_\infty\ge (1+\max_{i\in I}|b_i|)/2$.

Integrating $1+\norm y_\infty$ over the disjoint regions with $|I|=1$ yields \eqref{eq:faces}, and integrating $(1+\norm y_\infty)^2$ over both $|I|=1$ and $|I|=2$ yields \eqref{eq:ridges}, because integrating the Gaussian density over the free coordinates $x_{I^c}$ on each face produces $\partial_I F_R(b)$ while each $t_i$-integral contributes a factor $h_I$. The right-hand sides follow from $\E(1+\norm G_\infty)^2\le Cg_R^2$, a consequence of the Gaussian Poincar\'e inequality and $g_R\ge\sqrt{2/\pi}$. Note that \eqref{eq:faces} also recovers the intrinsic rectangular anti-concentration bound in Corollary~\ref{cor:rect}.

\begin{proof}[Proof of Proposition~\ref{prop:compare}]
We may assume $d:=d(S,R)\le1/4$, since the bound is trivial otherwise. We proceed in three steps.

\emph{Step 1 (Equal-variance correlation comparison).} First suppose $Q$ is a correlation matrix such that both $1\pm Q_{jk}$ lie within relative error $O(d)$ of $1\pm R_{jk}$ (with zeros matching zeros, and ratios bounded above and away from zero). Along the linear path $R_t:=(1-t)R+tQ$, we have $\abs{Q_{jk}-R_{jk}}\le Cd(1-R_{t,jk}^2)$, and Sudakov--Fernique comparison applied to the signed coordinates gives $g_{R_t}\le Cg_R$ because all increment variances are comparable. Gaussian differentiation and \eqref{eq:ridges} then yield
\[
 \left|\frac{\dd}{\dd t}F_{R_t}(b)\right|
 =\left|\sum_{j<k}(Q_{jk}-R_{jk})\partial_{jk}F_{R_t}(b)\right|
 \le C d g_R^2 .
\]
Integrating over $t\in[0,1]$ gives the orthant comparison, and appending negated coordinates extends it to all rectangles. Extending this equal-variance bound to singular matrices is routine regularization: replace each matrix $M$ by $(1-\epsilon)M+\epsilon\Id$ (which preserves the relative contrast inequalities) and let $\epsilon\downarrow0$ using boundary continuity and convergence of the Gaussian widths.

\emph{Step 2 (Equal-variance proxy $Q$).}
For unequal marginal variances $v_j:=S_{jj}$, we introduce a correlation matrix $Q$ that preserves zero contrast variances and controls the relative errors of the positive ones.
Set
\[
 Q_{jk}:=\frac{2S_{jk}}{v_j+v_k},\qquad
 D:=\diag\{2/(1+v_j)\},\qquad H:=\Id-D .
\]
By construction, $Q_{jj}=1$ and $Q=DSD+HQH$.
Since $\|H\|_{\op}<1$, iterating the identity gives the positive semidefinite matrix $Q=\sum_{\ell\ge0}H^\ell DSDH^\ell$.
For $\widetilde G\sim N(0,S)$, we have
$1\pm Q_{jk}=\Var(\widetilde G_j\pm\widetilde G_k)/(v_j+v_k)$.
Thus $1\pm Q_{jk}=0$ whenever $1\pm R_{jk}=0$. For $1\pm R_{jk}>0$,
\[
 \frac{1\pm Q_{jk}}{1\pm R_{jk}}
 =\frac{2}{v_j+v_k}\,
   \frac{\Var(\widetilde G_j\pm\widetilde G_k)}{2(1\pm R_{jk})}
 \in\left[\frac{1-d}{1+d},\frac{1+d}{1-d}\right],
\]
because $v_j$, $v_k$, and the variance ratio on the right all lie in $[1-d,1+d]$.
The factor $2/(v_j+v_k)$ can change the ratio. For instance, $S=cR$ with $c>0$ gives $Q=R$, so the ratio changes from $c$ to $1$.
The displayed bounds allow us to apply Step~1 and give $g_Q\le Cg_R$ by Sudakov--Fernique comparison.

\emph{Step 3 (Removing the diagonal perturbation).} It remains to compare $N(0,S)$ with $N(0,Q)$. Put $Y:=D\widetilde G$. The identity $Q=DSD+HQH$ realizes $N(0,Q)$ as the law of $Y+HG_Q'$ for an independent $G_Q'\sim N(0,Q)$. The marginal standard deviations of $Y$ are comparable to $1$, and Jensen's inequality gives $\E\norm Y_\infty\le g_Q$, whence $g_{\Corr(Y)}\le Cg_Q$. Conditioning on $HG_Q'$ and integrating \eqref{eq:faces} along the shifted thresholds bounds the distance between $Y+HG_Q'$ and $Y$ by $Cg_Q\,\E\norm{HG_Q'}_\infty\le Cd g_Q^2$.

To remove $D$, fix the original thresholds $a_j$ and put $b_j:=a_j/\sqrt{v_j}$.
The vectors $\widetilde G$ and $Y$ have the same correlation matrix, but their standardized thresholds are $b_j$ and $D_{jj}^{-1}b_j$, respectively.
Along the path $b_j(t):=D_{jj}^{-t}b_j$, $0\le t\le1$, we have $b_j'(t)=-(\log D_{jj})b_j(t)$.
Integrating the derivative of $F_{\Corr(Y)}(b(t))$ and using the first sum in \eqref{eq:ridges} bounds the change by $C\max_j|\log D_{jj}|g_{\Corr(Y)}^2\le Cd g_Q^2$.
Applying both comparisons to the signed coordinates, with $\epsilon$-regularization for singular matrices, and using the triangle inequality completes the proof.
\end{proof}

\section{Covariance estimation on normalized contrasts}\label{app:est}
We first bound the relative covariance discrepancy restricted to a subset $S$ of coordinates. Using empirical-process notation $P_n f:=n^{-1}\sum_i f(X_i)$ and $Pf:=\E f(X)$, let $\cU_S$ consist of the standardized contrast functions $h(x):=v^\top x/\sigma_v$ for all nonzero contrasts $v\in\cV$ supported on $S$. Each $h\in\cU_S$ has mean zero and variance $1$. Let $A\ge1$ be an upper bound on $\sup_{h\in\cU_S}\norm h_{L^\infty}$, and write $s_S$ for the width \eqref{eq:widths} restricted to $S$.

\begin{lemma}\label{lem:chain}
For $m:=|S|\ge1$ and $u\ge1$, with probability at least $1-2e^{-u}$, the relative discrepancy on $S$ for either covariance estimator is at most $C e_S$, whenever $e_S\le1$, where
\begin{equation}
 e_S:=\frac{A(s_S+\sqrt u)}{\sqrt n}
       +\frac{A^2\{\log(2m)+u\}}{n}.
 \label{eq:chain}
\end{equation}
The numerator $A^2\log(2m)$ can be replaced, up to an absolute factor, by $\gamma_1(\cF_S,L^\infty(P))$, where $\cF_S:=\{0,h,h^2-1:h\in\cU_S\}$.
\end{lemma}

\begin{proof}
For $f$ in the centered class $\cF_S$, the empirical process $P_n f$ has mixed-tail (Bernstein) increments governed by the two metrics $n^{-1/2}\norm{f-f'}_{L^2(P)}$ and $n^{-1}\norm{f-f'}_{L^\infty(P)}$, up to absolute constants. Writing $D_q$ for the $L^q(P)$ diameter of $\cF_S$, Dirksen's mixed-tail chaining theorem \cite[Theorem~3.5]{Dirksen} gives
\begin{equation}
 \sup_{f\in\cF_S}|P_n f|\le C\left\{
 \frac{\gamma_2(\cF_S,L^2(P))+D_2\sqrt u}{\sqrt n}
 +\frac{\gamma_1(\cF_S,L^\infty(P))+D_\infty u}{n}\right\}
 \label{eq:intrinsic-process}
\end{equation}
with probability at least $1-e^{-u}$, where $\gamma_\alpha(T,d)$ is the infimum over admissible sequences of nets $T_k$ ($|T_0|=1$ and $|T_k|\le2^{2^k}$) of $\sup_t\sum_{k\ge0}2^{k/\alpha}d(t,T_k)$. Note that \eqref{eq:intrinsic-process} can also be retained directly when explicit fourth-moment bounds on the contrasts are available.

We now bound the geometric functionals on the linear and quadratic subclasses separately. On the quadratic class, every pair $h_1,h_2\in\cU_S$ satisfies $\norm{h_1^2-h_2^2}_{L^2(P)}\le2A\norm{h_1-h_2}_{L^2(P)}$ and $\norm{h_1^2-1}_{L^2(P)}\le A$, while the linear class carries the canonical metric $\norm{h_1-h_2}_{L^2(P)}$. Applying \eqref{eq:intrinsic-process} to each anchored subclass and invoking the Gaussian majorizing-measure theorem \cite[Theorem~8.5.5]{Vershynin} bounds both $\gamma_2$ terms by $CA s_S$, because the Gaussian process sharing the covariance of $\cU_S$ is precisely the family of standardized Gaussian contrasts. The diameters $D_2$ and $D_\infty$ are bounded by $CA$ and $CA^2$, and since $|\cF_S|\le C m^2$, we have $\gamma_1\le CA^2\log(2m)$ (restricting an admissible net to a subclass costs only an absolute factor). Finally, the raw and centered relative discrepancies are $P_n(h^2-1)$ and $P_n(h^2-1)-(P_nh)^2$, which establishes both claims.
\end{proof}

Why can we not apply Lemma~\ref{lem:chain} directly to the full coordinate set? Recall the logarithmic envelope \eqref{eq:slack} with $\ell(t)=\log(e+1/t)$: as a contrast variance $\sigma_v^2$ approaches zero, the standardized bound $K\ell(\sigma_v)^a$ diverges. For rectangles, however, we only need to estimate contrasts down to a resolution $\tau$ that visibly affects probabilities, collapsing closer coordinates at a tiny coupling cost. Realize $G_j=\ip{u_j}{Z}$ with unit vectors $u_j\in\R^r$ and $Z\sim N(0,I_r)$. For $0<\tau\le1$, pick a maximal subset $S$ satisfying
\[
 \min\{|u_j-u_k|,|u_j+u_k|\}\ge\tau
       \qquad(j,k\in S,\ j\ne k),
\]
and assign to every $j$ a representative $\pi(j)\in S$ and sign $\epsilon_j\in\{-1,1\}$ with $|u_j-\epsilon_j u_{\pi(j)}|\le\tau$. On $S$, every standardized contrast is bounded by $A:=\max\{1,B,K\ell(\tau)^a\}$. For the collapsed coordinates, \eqref{eq:slack} implies
\[
 \norm{X_j-\epsilon_jX_{\pi(j)}}_{L^\infty}
 \le\omega_\tau,\qquad
 \omega_\tau:=K\sup_{0<t\le\tau}t\ell(t)^a
 \le C_aK\tau\ell(\tau)^a,
\]
where the final inequality comes from substituting $t=\tau y$ and using $\ell(\tau y)\le\ell(\tau)+\log(1/y)$.

\begin{proof}[Proof of Theorem~\ref{thm:sample}]
We proceed in three steps.

\emph{Step 1 (Threshold sandwiching at resolution $\tau$).} Write each rectangle as a system of upper thresholds on both signs of the coordinates. Within every group of coordinates mapped to the same signed representative in $S$, keep the tightest threshold. Whenever the largest replacement error is at most $b$, tightening all retained thresholds by $b$ yields an inner event and relaxing them by $b$ yields an outer event, even if upper and lower constraints within a group cross.

\emph{Step 2 (Gaussian concentration and comparison on $S$).} We bound the replacement error separately for the population and multiplier Gaussians. For the population Gaussian, the replacement error has expectation at most $\tau s_\Sigma$ (by definition of $s_\Sigma$) and maximum marginal standard deviation at most $\tau$. For the multiplier Gaussian, coupling the full vector and its representatives with the same independent standard normal multipliers $g_i$ gives a largest error of at most $2\omega_\tau n^{-1/2}\sum_i |g_i|$ (the factor $2$ accommodates centering the observations by their sample means, while the raw multiplier has factor $1$), whose conditional expectation is at most $C\sqrt n\,\omega_\tau$ and whose largest conditional standard deviation is at most $\omega_\tau$ (also after centering, because subtracting a sample mean only reduces sums of squares).

We may assume $e_S\le1$ (otherwise \eqref{eq:main} is trivially at least $1$ for sufficiently large $C_{B,K,a}$), so Lemma~\ref{lem:chain} applies. Applying Gaussian concentration to each coupling separately gives simultaneous bounds outside an exceptional event of probability at most $2e^{-z}$ ($z\ge1$). Sandwiching both Gaussian probabilities between the tightened and relaxed events on $S$, applying Proposition~\ref{prop:compare} on $S$, and bounding the gap between the tightened and relaxed \emph{population} events by integrating \eqref{eq:faces} yields, on the event of Lemma~\ref{lem:chain},
\begin{equation}
 \distR(\widehat\Sigma,\Sigma)\le Cg_\Sigma^2e_S
 +Cg_\Sigma\{\tau(s_\Sigma+\sqrt z)
                   +\omega_\tau(\sqrt n+\sqrt z)\}+2e^{-z}.
 \label{eq:localized}
\end{equation}
If $e_S$ exceeds a small universal constant, the bound holds trivially by enlarging $C$ since $\distR\le1$. Notice that \eqref{eq:localized} holds for any deterministic resolution $\tau$ while preserving the exact size and width of $S$.

\emph{Step 3 (Covering-number bound for $|S|$).}
To bound $|S|$ in terms of $s_\Sigma$, consider the signed set $\cT:=\{\pm u_j\}$ and put $B:=\{t\in\cT:|t-x|\le b\}$ for $x\in\cT$ and $b>0$.
Since $\E\ip{x}{Z}=0$, the local Gaussian width satisfies
\[
 \E\sup_{t\in B}\ip{t}{Z}
 =\E\sup_{t\in B}\ip{t-x}{Z}
 \le\E\sup_{t\in B}|\ip{t-x}{Z}|
 \le b s_\Sigma .
\]
For $t\in B$, every nonzero difference $t-x$ has length at most $b$ and, after normalization, is a signed direction in \eqref{eq:widths}.
By Sudakov minoration \cite[Corollary~7.4.2]{Vershynin}, the $b/2$-packing number of $B$ is at most $\exp(Cs_\Sigma^2)$.
A maximal such packing covers $B$ by balls of radius $b/2$.
We start with a ball of radius $2$ covering $\cT$ and halve the radius until it is at most $\tau/3$.
By the separation of $S$, each final ball contains at most one $u_j$ with $j\in S$. Hence
\[
 \log(2|S|)\le C s_\Sigma^2\log(e/\tau).
\]
Choosing $\tau=n^{-2}$ and $z=2\log(en)$ in \eqref{eq:localized} gives $s_S\le s_\Sigma$, $A\le C_{B,K,a}L_n^a$, and $\log(e/\tau)=\log(en^2)\le 2L_n$. Substituting the packing bound $\log(2|S|)\le C s_\Sigma^2 L_n$ into the second term $A^2\{\log(2|S|)+u\}/n$ of \eqref{eq:chain} produces the extra factor $L_n$ multiplying $s_\Sigma^2$ in \eqref{eq:main}, while the replacement terms in \eqref{eq:localized} are absorbed into the leading term. This completes the proof.
\end{proof}

\section{Curvature estimates for the multiplier covariance}\label{app:ball}
Keep the notation of Section~\ref{sec:balls}: $m$ is the number of projections in the family, counting repetitions, $L:=\log(em)$, $r_j:=\rank(P_j)$, $T:=\max_j|\tr(P_j E)|/\sqrt{r_j}$, and $D:=\norm E_{\op,H}$. Here $T$ measures the error in each expected squared radius on the scale of its Gaussian fluctuations. The next bound is particularly effective when the joint span $H$ has moderate dimension, with the logarithmic factors in $L$ coming from maximal estimates along a path of rotating subspaces.

\begin{proposition}[Comparison on the joint span]\label{thm:joint}
There is an absolute constant $C$ such that, for every family of projections and every $A\succeq0$,
\begin{equation}\label{eq:joint}
 d_{\mathcal P}(A,I)\le 1\wedge C\{\sqrt L\,T+L D\}.
\end{equation}
\end{proposition}

The proof relies on the curvature bound \eqref{eq:norm-envelope} in the following form: any jointly Gaussian blocks $Y_j$ with marginal covariances $I_{r_j}$ satisfy
\begin{equation}\label{eq:rotateac}
 \sup_b\big[\Prb(|Y_j|\le b_j+h\text{ for all }j)-
             \Prb(|Y_j|\le b_j\text{ for all }j)\big]\le C\sqrt L\,h,
\end{equation}
because a joint Gaussian factorization realizes their norms as norms of orthogonal projections, including along any smooth rotation of the individual subspaces.

\begin{proof}
We may assume $0<D\le1/2$, as the remaining cases are immediate. Choose isometries $U_j:\R^{r_j}\to H$ with $P_j=U_jU_j^\top$, and set
\[
 B_j:=U_j^\top A U_j,\qquad V_j:=A^{1/2}U_j B_j^{-1/2}.
\]
Each $V_j$ is an isometry. Realized on the same standard Gaussian vector $Z$, the target radius is $|B_j^{1/2}V_j^\top Z|$ and the reference radius is $|U_j^\top Z|$. We split the comparison into two geometrically distinct steps via the intermediate spherical radii $|V_j^\top Z|$: Step~1 rotates each subspace from $\operatorname{ran}U_j$ to $\operatorname{ran}V_j$ while keeping each marginal block isotropic ($V_j(t)^\top Z\sim N(0,I_{r_j})$), and Step~2 holds each rotated subspace $\operatorname{ran}V_j$ fixed while changing the scale within it from the identity $I_{r_j}$ to the anisotropic covariance $B_j$.

\emph{Step 1 (Subspace rotation).} To align the subspaces, we smoothly rotate each subspace $\operatorname{ran}U_j$ into $\operatorname{ran}V_j$ using a singular value decomposition of $U_j^\top V_j$. Because rotating the orthonormal basis inside a subspace leaves its Euclidean norm unchanged, we may choose orthonormal bases $U_j=[u_1,\ldots,u_{r_j}]$ and $V_j=[\tilde v_1,\ldots,\tilde v_{r_j}]$ such that $U_j^\top V_j=\diag(\cos\theta_{j1},\ldots,\cos\theta_{j,r_j})$ with angles $\theta_{jl}\in[0,\pi/2]$. For each nonzero angle, writing $\tilde v_l=u_l\cos\theta_{jl}+v_l\sin\theta_{jl}$ defines mutually orthonormal vectors $v_l$ perpendicular to $\operatorname{ran}U_j$, and setting column $l$ of $V_j(t)$ to $u_l\cos(t\theta_{jl})+v_l\sin(t\theta_{jl})$ produces an orthonormal frame rotating from $U_j$ to $V_j$ at constant angular speeds $\theta_{jl}$. All frames act on the same $Z$. The largest angle $\theta:=\max_{j,l}\theta_{jl}$ obeys
\[
 \sin\theta=\max_j\norm{(I-P_j)V_j}_{\op}\le
 \norm{A^{1/2}-I}_{\op}\max_j\norm{B_j^{-1/2}}_{\op}\le C D .
\]
We now track how the block radii move along this path. Put $R_j(t):=|V_j(t)^\top Z|$. Direct differentiation gives $V_j(t)^\top\dot V_j(t)=0$, so the jointly Gaussian vectors $V_j(t)^\top Z$ and $\dot V_j(t)^\top Z$ have zero cross-covariance and are therefore independent. Since $\dot R_j(t)=\langle V_j(t)^\top Z/R_j(t),\dot V_j(t)^\top Z\rangle$ is a unit-vector projection of $\dot V_j(t)^\top Z$ and the columns of $\dot V_j(t)$ are orthogonal with norms $\theta_{jl}\le\theta$, holding block $V_j(t)^\top Z$ fixed makes $\dot R_j(t)$ centered Gaussian with standard deviation at most $\theta$ (though it may still depend on other blocks).

Smooth the intersection indicator by adding independent compactly supported threshold jitters of scale $h>0$, giving $\Psi_h(R;b)=\prod_j\psi((b_j-R_j)/h)$, and set $W_j:=\partial_{b_j}\Psi_h\ge0$. Differentiating a common threshold shift and applying \eqref{eq:rotateac} gives $\sum_j\E W_j\le C\sqrt L$ uniformly in $t,h,b$. In addition, $W_j\le h^{-1}\psi'((b_j-R_j)/h)$, whose expectation is bounded by the uniform chi-density constant. Splitting $|\dot R_j|$ at $\lambda=C_0\theta\sqrt L$ and conditioning on block $j$ in the tail majorant yields
\[
 \sum_j\E[W_j|\dot R_j|]\le
 C_1\lambda\sqrt L+C_2 m\theta\exp[-\lambda^2/(c_0\theta^2)]
 \le C_3\theta L ,
\]
for absolute constants $C_1,C_2,C_3,c_0>0$ (with zero cost when $\theta=0$). Integrating over $t\in[0,1]$ and letting $h\downarrow0$, using continuity of the marginal radial CDFs, yields the rotation bound $CDL$.

\emph{Step 2 (Anisotropy via polar-coordinate excess bounds).} If some $b_j<0$, both intersections are empty, so we may assume $b_j\ge0$ for all $j$.
Returning to the original frames $(U_j,V_j)$ (which leaves the spherical norms $|V_j^\top Z|$ invariant, or equivalently conjugating $B_j$ by the orthogonal basis change used in Step~1), write $V_j^\top Z=R_j\Theta_j$ in polar coordinates, so $R_j\sim\chi_{r_j}$ is independent of the uniform direction $\Theta_j$. The anisotropic event $|B_j^{1/2}V_j^\top Z|\le b_j$ is equivalent to $R_j\le b_j+d_j$, where
\[
 d_j=b_j\{(\Theta_j^\top B_j\Theta_j)^{-1/2}-1\}.
\]
To bound the effect of these random shifts $d_j$, we treat moderate radii (where spherical concentration of $\Theta_j^\top(B_j-I_{r_j})\Theta_j$ applies) separately from large radii (where the Gaussian tail of the chi density dominates). Specifically, we claim that for $h=C_1(T+D\sqrt L)$, both excess probabilities
\[
 \Prb(b_j+h<R_j\le b_j+d_j),\qquad
 \Prb(b_j+d_j<R_j\le b_j-h)
\]
are at most $CD e^{-2L}$ uniformly in $b_j\ge0$. Fix $j$ and abbreviate $b=b_j$, $r=r_j$, and $M=B_j-I_r$.

Consider first the moderate-radius regime $b\le C_2(\sqrt r+\sqrt L)$. When $r\le L$, we simply have $|d_j|\le CbD\le C D\sqrt L$, so the excess vanishes for large $C_1$. When $b\le C_2(\sqrt r+\sqrt L)$ and $r>L$, we have $b\le C\sqrt r$. The spherical quadratic form $\Theta_j^\top M\Theta_j$ has mean $\tr M/r$ and is $2D$-Lipschitz on the unit sphere, so spherical concentration bounds its centered tail at $zD/\sqrt r$ by $C\exp(-cz^2)$. Since $|d_j|\le C b |\Theta_j^\top M\Theta_j|$, choosing $C_1$ large enough gives $\E(|d_j|-h)_+\le CD e^{-2L}$, and conditioning on $\Theta_j$ with the uniform chi-density bound proves the claim in this regime.

The remaining case of large radii, $b>C_2(\sqrt r+\sqrt L)$, is simpler. Any excess interval lies between $b$ and $b+d_j$, has length at most $CbD$, and stays above $b/\sqrt{3/2}$. Differentiating $\log f_r$ twice and using the uniform mode bound shows that the chi density satisfies $f_r(v)\le C\exp[-(v-\sqrt{r-1})^2/2]$ above its mode, so $b\sup_{v\ge b/\sqrt{3/2}}f_r(v)\le C e^{-2L}$ for $C_2$ sufficiently large, proving the claim for large radii as well.

\emph{Step 3 (Combining the bounds).} Outside the union of these $2m$ excess events (which has probability at most $CmDe^{-2L}$), the anisotropic intersection is bracketed between the spherical intersections at radii $b-h$ and $b+h$. Applying \eqref{eq:rotateac} to each one-sided shift costs at most $C\sqrt L\,h$, and adding the rotation and excess bounds establishes \eqref{eq:joint}.
\end{proof}

A complementary bound uses only the local covariance errors between pairs of subspaces. Set $\Delta:=\max_{j,k}\norm{P_jEP_k}_{\op}$ and $\kappa:=1\vee\kappa_{\mathcal P}$. Which of Proposition~\ref{thm:joint} and Proposition~\ref{thm:many} is sharper depends on how heavily the subspaces overlap.

\begin{proposition}[Local covariance and curvature]\label{thm:many}
For every $A\succeq0$,
\begin{equation}\label{eq:many}
 \dist(A,I)\le \min\{1,C[\kappa T+(\kappa^2 L\Delta)^{1/3}]\}.
\end{equation}
\end{proposition}

\begin{proof}
When $\Delta=0$, we have $P_jEP_k=0$ for all $j,k$, so $(Y_j^*)_j$ and $(Y_j)_j$ have identical joint covariance and $\dist(A,I)=0$. Assume therefore $0<\Delta\le1/2$, and work in orthonormal coordinates on the direct sum $\bigoplus_{j=1}^m\R^{r_j}$ of the block coordinate spaces, writing $Y_j$ for the block of $Z$ (with covariance $I_{r_j}$) and $Y_j^*$ for that of $G_A$. Why not interpolate directly between $G_A$ and $Z$? Without matching the trace of each diagonal block first, the radial Hessian $\nabla^2 q_j$ below would contribute $\tr(M_{jj})/q_j$, which can grow with the full projection rank $r_j$. We therefore rescale each $Y_j^*$ by $s_j:=(\E|Y_j^*|^2/r_j)^{1/2}$ so that every diagonal block matches the trace of $I_{r_j}$. The covariance difference $M=(M_{jl})$ between $(Y_j^*/s_j)_j$ and $(Y_j)_j$ satisfies $\tr M_{jj}=0$ and $\max_{j,l}\norm{M_{jl}}_{\op}\le C\Delta$, since $|s_j-1|\le C\Delta$ and all reference cross-covariance operators have norm at most $1$.

\emph{Step 1 (Trace-matched Gaussian interpolation).} For $\epsilon>0$, define $q_j(y):=(|y_j|^2+\epsilon^2)^{1/2}$ and $\beta:=L/\epsilon$, together with the smooth maximum $H(y):=\beta^{-1}\log\sum_j\exp\{\beta(q_j(y)-b_j)\}$, which approximates $\max_j(|y_j|-b_j)$ from above within $2\epsilon$. Compose $H$ with a smooth scalar cutoff $\psi$ whose first and second derivatives are bounded by $C/\epsilon$ and $C/\epsilon^2$. In Gaussian interpolation \cite{CCK}, $M$ contracts with the Hessian of $\psi(H)$. Every block gradient $v_j:=y_j/q_j(y)$ has norm at most $1$, so the log-sum-exp Hessian (the difference between a weighted second moment of block gradients and the outer product of their weighted mean) together with $\psi''(H)$ contributes at most $C\Delta(\epsilon^{-2}+\beta/\epsilon)$. It remains to contract the Hessian $\nabla^2 q_j=(I_{r_j}-v_jv_j^\top)/q_j$ with $M_{jj}$.
The identity term contributes zero because $\tr M_{jj}=0$. Hence
\[
 \tr\{M_{jj}\nabla^2 q_j\}
 =\frac{\tr M_{jj}-v_j^\top M_{jj}v_j}{q_j}
 =-\frac{v_j^\top M_{jj}v_j}{q_j}.
\]
As $q_j\ge\epsilon$ and $|v_j|\le1$, the absolute value of this contraction is at most $C\Delta/\epsilon$.
Averaging over the softmax weights and multiplying by $\psi'$ bounds its contribution by $C\Delta/\epsilon^2$. (Singular covariances follow by smooth approximation or independent Gaussian interpolation.) Sandwiching the indicators with cutoffs shifted by $O(\epsilon)$ and applying \eqref{eq:curvature-bound} to the reference law gives $C\{\kappa\epsilon+\Delta L/\epsilon^2\}$, which optimizes to $C(\kappa^2 L\Delta)^{1/3}$.

\emph{Step 2 (Restoring marginal scales).} To restore the marginal scales $s_j$, evaluate the preceding comparison at radii $b_j/s_j$ and couple $(s_jY_j)_j$ with $(Y_j)_j$ on the same $Y$. The largest radial displacement is at most $CT+C\Delta V_0$, where $V_0:=\max_j(|Y_j|-\sqrt{r_j})_+$. Gaussian concentration and $\E|Y_j|\le\sqrt{r_j}$ yield $\E V_0\le C\sqrt L$. By threshold sandwiching, \eqref{eq:curvature-bound}, and Markov's inequality, this rescaling costs at most $C\kappa T+C\kappa h+C\Delta\sqrt L/h$ for any $h>0$. Optimizing $h$ gives $(\kappa\Delta\sqrt L)^{1/2}\le(\kappa^2 L\Delta)^{1/3}$, where raising both sides to the sixth power reduces the inequality to $\Delta\le\kappa\sqrt L$ (which holds since $\Delta\le1/2$, $\kappa\ge1$, and $L\ge1$). This proves \eqref{eq:many}.
\end{proof}

\section{Spherical scores and radial moments}\label{app:ellip}
Here we prove Theorem~\ref{thm:ellip} and the covariance estimate behind Corollary~\ref{cor:ellipboot}, verifying the hypotheses of Theorem~\ref{prop:blocks} and Proposition~\ref{prop:score} for elliptical laws. Throughout, we drop zero-variance coordinates and standardize the remaining coordinates to unit variance, so $\U$ consists of both signs of the normalized nonzero rows of $L$ and $w(\U)=g_\Sigma$, while $s_\Sigma$ is computed from the standardized contrasts of the resulting correlation matrix (invariant under $L\mapsto cL$ for $c>0$).

\subsection*{A kernel for one observation and a score for two}
Stein kernels for spherical laws can be obtained from the random-rotation argument in \cite[Section~4.1]{ChatterjeeMeckes} and, under suitable density assumptions, from the formulas in \cite[Corollary~4.17]{MRRS}. We give a direct fixed-radius proof for completeness.

Fix a radius $R\ge0$, write $X=R\Theta$ and $s=R^2/r$, and take $r\ge2$. To integrate along a great circle, draw $\Theta$ uniformly on $S^{r-1}$ and, given $\Theta$, draw $V$ uniformly on the unit sphere in $\Theta^\perp$. The pair $(\Theta,V)$ is invariant under simultaneous orthogonal rotations. Hence $\Theta\cos t+V\sin t$ is uniform on $S^{r-1}$ for every $t$, and $\E f(R(\Theta\cos t+V\sin t))$ is constant in $t$ for any smooth compactly supported test function $f$. Differentiating twice at $t=0$ gives
\[
  \E[X\cdot\nabla f(X)]
  =R^2\E[V^\top \nabla^2 f(X)V].
\]
Conditional on $\Theta$, the second moment of $V$ is $(I_r-\Theta\Theta^\top)/(r-1)$. Substituting into the right-hand side gives the conditional weak Stein kernel and its deviation from $sI_r$,
\begin{equation}\label{eq:ellipkernel}
 \tau(X)=\frac{R^2I_r-XX^\top}{r-1},\qquad
 D:=\tau(X)-sI_r=\frac{s}{r-1}(I_r-r\Theta\Theta^\top).
\end{equation}
The identity holds trivially at $R=0$. For a random radius $R$ independent of $\Theta$, the same argument applies conditionally on $R$. In particular, $\E[D\mid R]=0$, and reading off the eigenvalues of $I_r-r\Theta\Theta^\top$ gives $\E[\|D\|_{\HS}^2\mid R]=rs^2/(r-1)$.

While a single spherical observation is singular with respect to Lebesgue measure, the sum of two independent positive-radius observations has a density whose score is governed by the smaller radius.

\begin{lemma}[Score of a spherical pair]\label{lem:pair}
For $r\ge6$, positive radii $a,b>0$, and independent uniform directions $\Theta,\Theta'$, the law of $Z=a\Theta+b\Theta'$ has a centered, rotationally equivariant weak score $Q_Z$ (meaning $Q_{OZ}=OQ_Z$ for every orthogonal matrix $O$, so $Q_Z$ points radially along $Z$) satisfying
\[
  \E Q_ZQ_Z^\top\preceq (C/\mu)I_r,\qquad \mu:=\min(a^2,b^2)/r .
\]
\end{lemma}
\begin{proof}
The inner product $t=\Theta^\top\Theta'$ has density proportional to $(1-t^2)^{(r-3)/2}$ on $(-1,1)$. Since $q:=|Z|$ satisfies $q^2=a^2+b^2+2abt$ and the direction of $Z$ is uniform given $q$, the Lebesgue density of $Z$ on the annulus $|a-b|<q<a+b$ is proportional to $q^{2-r}(1-t^2)^{(r-3)/2}$. Differentiating its logarithm gives the score $\ell'(q)Z/q$, where
\[
 \ell'(q)=-\frac{r-2}{q}-\frac{(r-3)tq}{ab(1-t^2)} .
\]
Beta-integral evaluations yield $\E(1+t)^{-1}=(r-2)/(r-3)$ and $\E[t^2/(1-t^2)^2]=(r-2)/\{(r-3)(r-5)\}$. Combining these with $q^2\ge2ab(1+t)$, $q\le a+b$, and $(u+v)^2\le2(u^2+v^2)$ gives
\[
 \frac{\E|\ell'(q)|^2}{r}\le
 \frac{(r-2)^3}{r(r-3)ab}
 +\frac{2(r-3)(r-2)}{r(r-5)}
     \left(\frac1a+\frac1b\right)^2 \le C/\mu .
\]
At any positive endpoint of the annulus, the density vanishes like the $(r-3)/2>1$ power of the distance to the boundary. When $a=b$, the density is $O(q^{-1})$ near the origin, and because a sphere of radius $q$ in $\R^r$ has surface area $O(q^{r-1})$, the boundary integral over the inner sphere $|z|=q$ has size $O(q^{r-2})\to0$ as $q\downarrow0$. Integrating by parts on truncated annuli $\{q_0<|z|<a+b-q_0\}$ and letting $q_0\downarrow0$ therefore verifies the weak-score identity. By rotational equivariance, $Q_Z$ has mean zero and covariance proportional to $I_r$.
\end{proof}

Now fix the radii in a block $I$, writing $s_i=R_i^2/r$, $T_I=\sum_{i\in I}s_i$, and $F_I=\sum_{i\in I}s_i^2$. Because Lemma~\ref{lem:pair} bounds a pair score by the smaller radius in each pair, we sort the $s_i$ in decreasing order, pair consecutive entries, and let $M_I$ be the sum of the smaller entries across all pairs so that no single large observation dominates the remaining pairs. Comparing every unpaired odd-position entry after the first with the preceding even-position entry gives $M_I\ge(T_I-\max_{i\in I}s_i)/2$. Whenever $M_I>0$, the normalized block $B_I=T_I^{-1/2}\sum_{i\in I}X_i$ has a density and a weak score $Q_I$ satisfying
\begin{equation}\label{eq:ellippairblock}
 \E_R Q_IQ_I^\top\preceq (CT_I/M_I)I_r ,
\end{equation}
where $\E_R$ denotes expectation conditional on the radii. To construct $Q_I$, take each pair with smaller weight $\mu>0$, weight the score of its unnormalized sum by $\mu/M_I$, and sum over pairs. See also \cite[Lemma~3.2]{JohnsonSuhov} and \cite[Eq.~(28)]{MadimanBarron} for related representations of the score of a sum of independent random variables. Because each pair score differentiates a test function of the full sum conditionally on the remaining observations and the weights sum to $1$, independence, centering, and Lemma~\ref{lem:pair} bound the covariance of this weighted score by $CI_r/M_I$. Conditioning on $B_I$ and rescaling by $\sqrt{T_I}$ yields \eqref{eq:ellippairblock}, with a rotationally equivariant version obtained either from the radial block density or by averaging over rotations.

\subsection*{The rectangle comparison}
For each $i$, let $D_i:=\tau(X_i)-s_iI_r$ as in \eqref{eq:ellipkernel}.
We prove the fixed-radius bound \eqref{eq:ellipfixed} first. When $s_i=1$, the first block of size $\ell=\lfloor n/2\rfloor$ has centered kernel average $H=\ell^{-1}\sum_{i\le\ell}D_i$ satisfying $\E\|H\|_{\HS}^2=r/\{(r-1)\ell\}$. The second block of size $k=n-\ell$ has $M_I=\lfloor k/2\rfloor$, so its independent score $Q$ satisfies $\E QQ^\top\preceq CI_r$. Under any common orthogonal rotation, $H$ transforms by conjugation and $Q$ as a vector, so $HQ$ is spherically symmetric. For any integrable spherically symmetric vector $V$ and $G\sim N(0,I_r)$, conditioning on $|V|$ gives
\begin{equation}\label{eq:angularwidth}
  \E p_\U(V)=\frac{g_\Sigma}{\E|G|}\E|V|,
  \qquad \E|G|\ge\sqrt{2r/\pi},
\end{equation}
where the lower bound follows from $|G|\ge r^{-1/2}\sum_j|G_j|$. Applying \eqref{eq:angularwidth} to $HQ$, using $\E|HQ|^2\le C\E\|H\|_{\HS}^2$, and invoking Theorem~\ref{prop:blocks} gives \eqref{eq:ellipfixed}.

For random radii, keep the same two blocks and write $T_j,F_j,M_j$ for their respective sums. On configurations where both $M_1,M_2>0$, put $T=T_1+T_2$, $\lambda_j=\sqrt{T_j/T}$, $B_j=B_{I_j}$, and $W=T^{-1/2}\sum_iX_i=\lambda_1B_1+\lambda_2B_2$. Unlike the fixed-radius case, unequal fixed radii break exchangeability across observations, so we can no longer reduce both blocks to a single kernel average. Instead, the two blocks remain independent given the radii, and each block supplies a kernel for the other's score. Writing $H_j=T_j^{-1}\sum_{i\in I_j}D_i$ and $Q_j$ for their centered kernel averages and scores, applying \eqref{eq:ellipkernel} to both blocks yields 
\[
 \E_R[W\cdot\nabla f(W)]=
 \E_R[\ip{I_r+\lambda_1^2H_1+\lambda_2^2H_2}{\nabla^2 f(W)}] .
\]
Integrating by parts in $B_2$ for the $H_1$ term and in $B_1$ for the $H_2$ term produces the vector
\[
 V=\frac{\lambda_1^2}{\lambda_2}H_1Q_2+
   \frac{\lambda_2^2}{\lambda_1}H_2Q_1
\]
whose conditional expectation $v(W):=\E_R[V\mid W]$ is a Stein correction satisfying \eqref{eq:correction} under the conditional law given the radii. Each product is rotationally symmetric given the radii, and independence together with \eqref{eq:ellipkernel} and \eqref{eq:ellippairblock} gives
\[
 \E_R|H_1Q_2|^2\le \frac{CT_2}{M_2}\frac{rF_1}{(r-1)T_1^2}.
\]
Feeding this bound and its symmetric counterpart into \eqref{eq:angularwidth} and Proposition~\ref{prop:score} bounds the conditional rectangle distance between $LW$ and $Z_\Sigma$ by
\begin{equation}\label{eq:ellipcond}
 \frac{Cg_\Sigma^2}{\sqrt{r-1}}\left(
  \sqrt{\frac{F_1}{T M_2}}+\sqrt{\frac{F_2}{T M_1}}\right).
\end{equation}
Multiplying both $LW$ and $Z_\Sigma$ by $\sqrt{T/n}$ preserves rectangle distance.

We now remove the conditioning on the radii. In a block of size $N$, we have $\E T_I=N$, $\Var T_I=N(\kappa_4-1)$, and $\E F_I=N\kappa_4$. Chebyshev's inequality gives $\Prb(T_I<N/2)\le4(\kappa_4-1)/N$, while a union bound gives $\Prb(\max_{i\in I}s_i>N/4)\le16\kappa_4/N$. Outside these two bad events, $M_I\ge N/8$. For $n\ge8$, both block sizes are proportional to $n$. On the good event for both blocks, Jensen's inequality bounds the expectation of \eqref{eq:ellipcond} by $Cg_\Sigma^2\sqrt{\kappa_4/\{n(r-1)\}}$, while the complement contributes at most $C\kappa_4/n$. Finally, Proposition~\ref{prop:compare} compares $(T/n)\Sigma$ with $\Sigma$ at expected cost $Cg_\Sigma^2\E|T/n-1|\le Cg_\Sigma^2\sqrt{(\kappa_4-1)/n}$. This proves \eqref{eq:ellipsplit} (absorbing $n<8$ into $C$), and capping at $1$ with $g_\Sigma^2\ge2/\pi$ gives \eqref{eq:ellipall} for $r\ge6$.

It remains to treat $1\le r\le5$, where the score estimate in Lemma~\ref{lem:pair} is unavailable. Because the preimage of a rectangle under $L$ is convex, the convex-set Berry--Esseen bound of Rai\v c \cite[Theorem~1.1]{Raic} already suffices for this range, and for a related bound over convex sets with a dimension-independent coefficient and without spherical symmetry, see Zhilova \cite[Theorem~1.2, $q=3$]{ZhilovaConvex}. To keep the paper self-contained, we record an elementary auxiliary bound for spherical sums below (proved at the end of this appendix), which gives a bound over intervals in rank $1$ and over all Borel sets in ranks $r\ge2$.

\begin{lemma}[Auxiliary bound for spherical sums]\label{lem:spherical-sums}
Let $X_i=R_i\Theta_i$, where the pairs $(R_i,\Theta_i)$ are iid and $R_i\ge0$ is independent of the uniform direction $\Theta_i$ on the unit sphere in $\R^r$. Suppose $\E R_i^2=r$ and $\rho:=\E R_i^3<\infty$. For $Z\sim N(0,I_r)$ and every convex Borel set $B\subset\R^r$,
\[
 \left|\Prb\left(n^{-1/2}\sum_{i=1}^n X_i\in B\right)-\Prb(Z\in B)\right|
 \le \frac{56\rho}{\sqrt n}.
\]
For $r\ge2$ the bound holds for every Borel set $B$.
\end{lemma}

To complete the proof of Theorem~\ref{thm:ellip}, apply Lemma~\ref{lem:spherical-sums} to the preimage of each rectangle. Since $\rho\le(\E R_i^2\,\E R_i^4)^{1/2}=r^{3/2}\sqrt{\kappa_4}$ and $g_\Sigma^2\ge2/\pi$, we obtain \eqref{eq:ellipall} with a common constant for $1\le r\le5$.

\subsection*{Relative covariance error for the raw multiplier}
Standardize the observed coordinates and keep $L,\Sigma$ for the standardized loading and covariance matrices. Zero-variance contrasts vanish identically in the sample, while the remaining standardized contrasts correspond to linear forms over
\[
 \mathcal D:=\big\{\pm L^\top v/\sigma_v:\ v\in\cV,\ \sigma_v>0\big\}
 \subset S^{r-1},\qquad w(\mathcal D)=s_\Sigma .
\]
Set $a_i:=R_i^2/r$, $\bar a:=n^{-1}\sum_i a_i$, $U_i:=\sqrt r\,\Theta_i$, and $\widehat\Sigma=n^{-1}\sum_iY_iY_i^\top$. By definition of the relative discrepancy,
\begin{equation}\label{eq:ellipcov}
 d(\widehat\Sigma,\Sigma)\le|\bar a-1|+
 \frac1n\sup_{t\in\mathcal D}
       \left|\sum_i a_i(\langle U_i,t\rangle^2-1)\right|.
\end{equation}
Hold the independent radial weights $a_i$ fixed. We reduce the supremum in \eqref{eq:ellipcov} to a decoupled Gaussian bilinear form in three elementary steps.

\emph{Step 1 (Gaussianization).} Introduce independent chi-distributed lengths $H_i$ with $r$ degrees of freedom, independent of $(\Theta_i)$. By the polar decomposition of a standard Gaussian vector, $G_i:=H_i\Theta_i\sim N(0,I_r)$. Since $\E H_i^2=r$, Jensen's inequality bounds the expected supremum in \eqref{eq:ellipcov} by the Gaussian supremum $\E_R\sup_{t\in\mathcal D}|\sum_i a_i(\langle G_i,t\rangle^2-1)|$.

\emph{Step 2 (Symmetrization).} Let $(G_i')$ be an independent copy of $(G_i)$, so replacing $1=\E\langle G_i',t\rangle^2$ and pulling the expectation outside the supremum by Jensen's inequality gives $\E_R\sup_{t\in\mathcal D}|\sum_i a_i(\langle G_i,t\rangle^2-\langle G_i',t\rangle^2)|$. 

\emph{Step 3 (Decoupling by orthogonal rotation).} Setting $J_i:=(G_i+G_i')/\sqrt2$ and $K_i:=(G_i-G_i')/\sqrt2$ produces independent standard Gaussian rows satisfying $\langle G_i,t\rangle^2-\langle G_i',t\rangle^2=2\langle J_i,t\rangle\langle K_i,t\rangle$. Passing from the diagonal $s=t$ to all pairs $(s,t)\in\mathcal D\times\mathcal D$ yields the decoupled bilinear bound
\[
 \E_R\sup_{t\in\mathcal D}\left|\sum_i a_i(\langle U_i,t\rangle^2-1)\right|
 \le 2\,\E_R\sup_{s,t\in\mathcal D}
   \left|\sum_i a_i\langle J_i,s\rangle\langle K_i,t\rangle\right|,
\]
where $J$ and $K$ are independent $n\times r$ standard Gaussian matrices with rows $J_i$ and $K_i$.

We evaluate this bilinear supremum directly via Gaussian width, since only the second moment of $a_i$ is assumed finite. For a bounded symmetric set $B\subset\R^n$, write $w(B)=\E\sup_{b\in B}\langle g,b\rangle$ and $R_B=\sup_{b\in B}|b|$, where $g\sim N(0,I_n)$. Since $\mathcal D\subset S^{r-1}$, we have
\[
 \|bt^\top-b't'^\top\|_{\HS}^2
 =|b-b'|^2+\langle b,b'\rangle|t-t'|^2
 \le |b-b'|^2+R_B^2|t-t'|^2
\]
for $t,t'\in\mathcal D$ and $b,b'\in B$. Thus, the Sudakov--Fernique inequality \cite[Theorem~7.2.8]{Vershynin} yields
\begin{equation}\label{eq:ellipchevet}
 \E\sup_{t\in\mathcal D,b\in B}\langle Kt,b\rangle
 \le R_B s_\Sigma+w(B).
\end{equation}
See also \cite[Remark~8.6.3]{Vershynin}.
Holding $J$ (as well as $a$) fixed, apply this comparison with $B=\diag(a)J\mathcal D$.

We now average the two resulting terms over $J$.
To evaluate $\E_J w(B)$, introduce a standard Gaussian vector $\gamma\in\R^n$ independent of $J$.
Conditional on $\gamma$, we have $J^\top\diag(a)\gamma\sim N(0,|\diag(a)\gamma|^2I_r)$.
Hence, by $w(\mathcal D)=s_\Sigma$ and Jensen's inequality,
\[
 \E_J w(B)
 =\E\sup_{t\in\mathcal D}\langle J^\top\diag(a)\gamma,t\rangle
 =s_\Sigma\E|\diag(a)\gamma|
 \le s_\Sigma|a|.
\]
Applying the same Sudakov--Fernique bound as in \eqref{eq:ellipchevet} to $J$ with $B_0:=\diag(a)B_2^n$ in place of $B$ (where $B_2^n$ is the Euclidean unit ball in $\R^n$, so $R_{B_0}=\|a\|_\infty$ and $w(B_0)\le|a|$) yields $\E_J R_B\le s_\Sigma\|a\|_\infty+|a|$. Combining these two estimates with the factor $2$ from Step~3 bounds the conditional expected supremum in \eqref{eq:ellipcov} by $2s_\Sigma^2\|a\|_\infty+4s_\Sigma|a|$. Taking expectations with $\E\|a\|_\infty\le\E|a|\le\sqrt{n\kappa_4}$ and $\E|\bar a-1|\le\sqrt{(\kappa_4-1)/n}$ establishes the covariance estimate used in Corollary~\ref{cor:ellipboot}.

\begin{proof}[Proof of Lemma~\ref{lem:spherical-sums}]
In dimension $1$, the classical scalar Berry--Esseen inequality bounds the error on a half-line by $\rho/\sqrt n$. Taking differences of distribution functions or their left limits gives the bound for every interval. Restricting to intervals is necessary in rank $1$: when $R_i=1$, the sum has finite support and cannot approximate $G_1$ uniformly over all Borel sets.

Suppose $r\ge2$. Write $P_j$ for the law of $\sum_{i=1}^j X_i$, $G_j:=N(0,jI_r)$ and $D_j:=\sup_B|P_j(B)-G_j(B)|$, where the supremum ranges over Borel sets. A preliminary bound of order $j^{-1/4}$ will suffice because the errors of two independent blocks multiply. For $n=\ell+k$, expanding the convolution gives
\[
 P_n-G_n=(P_\ell-G_\ell)*(P_k-G_k)+(P_\ell-G_\ell)*G_k+G_\ell*(P_k-G_k).
\]
The first term is bounded on every event by $2D_\ell D_k$, since $|(P_k-G_k)(B-x)|\le D_k$ and the total mass of $|P_\ell-G_\ell|$ is $2D_\ell$. In each remaining term a Gaussian block lets us replace the observations one at a time.

\emph{A conditional bound.} Fix the radii and consider $W:=\sum_i a_i\Theta_i$ with deterministic $a_i\ge0$. Both $W$ and $Z$ are rotationally invariant, so averaging any event over rotations reduces the comparison to tests of squared length. For a smooth compactly supported $g$ on $[0,\infty)$ with $|g|\le1$ and $\E g(|Z|^2)=0$, define $F(x):=xv(|x|^2)$, where
\[
 v(s):=\int_0^1 t^{r-1}e^{s(1-t^2)/2}g(st^2)\,\dd t,
 \qquad (r-s)v(s)+2sv'(s)=g(s).
\]
The equation follows by integrating the derivative of $t^r e^{s(1-t^2)/2}g(st^2)$ in $t$. Thus $\diver F(x)-x^\top F(x)=g(|x|^2)$. Substituting $t\sqrt s$ in the integral and using centering shows that $v$ vanishes for large $s$.

At an interior extremum of $(r-s)v$ we have $(r-s)v'=v$, so the product of the two terms on the left is $2sv^2\ge0$. It follows that $|(r-s)v|\le1$ and $|2sv'|\le2$. We also need
\[
 |\diver F|\le L_r:=\min\{2+5(r-2)/2,\,2+4\sqrt r\}.
\]
To verify this, note that at an interior extremum of $sv$ we have $sv=(r-2)v-g$, and $\diver F=g+sv$. It therefore suffices to bound $|v|$ by both $5/2$ and $4/\sqrt{r-1}$. For $s\le r+1/2$, use $\log t\le(t^2-1)/2$ in the integral to obtain $|v|\le e^{3/4}<5/2$. For $s\le r+\tfrac14\sqrt{r-1}$, define $u:=\sqrt{r-1}\,(1-t)$. The inequality $\log t\le t-1$ gives
\[
 (r-1)\log t+s(1-t^2)/2\le-u^2/2+u/4+1/2\le4/3-u,
\]
so integration gives $|v|\le e^{4/3}/\sqrt{r-1}$. Above each threshold the corresponding bound follows from $|(r-s)v|\le1$.

The field $F$ is the gradient of the compactly supported function $-\tfrac12\int_{|x|^2}^\infty v(u)\,\dd u$. Applying \eqref{eq:ellipkernel} to each summand, conditional on the others, gives
\[
 \E[W^\top F(W)]=\E\ip{bI_r+H}{DF(W)},\qquad
 b:=\frac{\sum_i a_i^2}{r},\qquad
 H:=\sum_i\frac{a_i^2(I_r-r\Theta_i\Theta_i^\top)}{r(r-1)}.
\]
Since $H$ is traceless, only $2v'(|x|^2)xx^\top$ in $DF(x)$ contributes to $\ip{H}{DF(x)}$, whose absolute value is at most $2\|H\|_{\HS}$. Independence gives $\E\|H\|_{\HS}^2=\sum_i a_i^4/\{r(r-1)\}$. Hence
\[
 \sup_B|\Prb(W\in B)-G_1(B)|
 \le L_r|1-b|+2\left(\frac{\sum_i a_i^4}{r(r-1)}\right)^{1/2}.
\]
To pass from smooth tests to events, approximate the rotation average in $L^1$ under the sum of the two squared-length laws by smooth compactly supported functions in $[0,1]$. Center each by subtracting a multiple of a smooth cutoff in $[0,1]$ equal to $1$ on its support. The cutoffs can be chosen to tend to $1$, and the centering coefficients lie in $[0,1]$.

\emph{Averaging over the radii.} Take $a_i=R_i/\sqrt j$ for $i\le j$ and recall $s_i=R_i^2/r$. With $M:=\E s_i^{3/2}=\rho/r^{3/2}$ and $u_j:=M/\sqrt j$, the conditional estimate gives
\[
 D_j\le L_r\,\E\left|j^{-1}\sum_{i=1}^j s_i-1\right|
       +\frac3j\,\E\left(\sum_{i=1}^j s_i^2\right)^{1/2}.
\]
To avoid a fourth moment, write $T_i:=\min(s_i,j)$ and $V_i:=s_i-T_i$. Then $\E V_i\le u_j$ and $\E T_i^2\le j u_j$. Independence and Cauchy--Schwarz bound both $\E|\sum_i(T_i-\E T_i)|$ and $\E(\sum_i T_i^2)^{1/2}$ by $j\sqrt{u_j}$. The tails contribute at most $2ju_j$ and $ju_j$, respectively, so
\begin{equation}\label{eq:spherical-rough}
 D_j\le (L_r+3)\sqrt{u_j}+(2L_r+3)u_j .
\end{equation}

\emph{Replacing one observation.} For a unit vector $v$ and $t\ge0$, average the laws of $Z+tv$ and $Z-tv$. Writing $y=v^\top z$, the density of this average relative to $G_1$ satisfies
\[
 e^{-t^2/2}\cosh(ty)\ge e^{-t^2/2}(1+t^2y^2/2)
 \ge1+\tfrac12t^2(y^2-1)-\tfrac12t^3y^2 .
\]
The last step uses $e^{-t^2/2}\ge1-t^2/2$ and $e^{-t^2/2}\ge1-t$. Integrating over $B$ and its complement shows that replacing the density by $1+t^2(y^2-1)/2$ costs at most $t^3/2$ on any event. Now average over a uniform direction $v$ and take $t=R_i/\sqrt k$ or $t=R_*/\sqrt k$, where $R_*$ is an independent copy of $|Z|$. Symmetry permits the averaging over signs, and the quadratic terms cancel because $\E R_*^2=\E R_i^2$. Since $\E R_*^3\le\sqrt{r\E R_*^4}\le2r^{3/2}\le2\rho$, the error in replacing $P_1*G_k$ by $G_1*G_k$ after rescaling by $1/\sqrt k$ is at most $2\rho/k^{3/2}$. Convolution contracts total variation. Replacing the observations successively in each block therefore gives
\[
 D_n\le 2D_\ell D_k+2\rho\left(\ell/k^{3/2}+k/\ell^{3/2}\right).
\]

\emph{Combining the bounds.} Take $\ell=\lfloor n/2\rfloor$ and $k=n-\ell$. We may assume $56\rho/\sqrt n<1$. Since $\rho\ge r^{3/2}$, both block sizes are at least $49n/100$, so the second term is at most $6\rho/\sqrt n$. For $j=\ell,k$ we have $u_j\le10M/(7\sqrt n)<10/(392r^{3/2})$. To check the constant in \eqref{eq:spherical-rough}, take $\alpha=1/10$ for $r=2,3$, $3/50$ for $r=4,5$, and $1/23$ for $r\ge6$. In each case $\sqrt{u_j}\le\alpha$. Substituting the two bounds defining $L_r$ gives
\[
 L_r+3+(2L_r+3)\alpha\le
 \begin{cases}
  3r-3/10 & (r=2,3),\\
  14r/5-9/50 & (r=4,5),\\
  (653/100)\sqrt r & (r\ge6).
 \end{cases}
\]
Each upper bound has square at most $(35/2)r^{3/2}$. Hence $2D_\ell D_k\le50\rho/\sqrt n$, which proves the lemma.
\end{proof}


\begin{thebibliography}{10}\small\setlength{\itemsep}{2pt plus .3pt}\setlength{\parsep}{0pt}\setlength{\parskip}{0pt}
\bibitem{BFS} A. Belloni, E. X. Fang, and S. Shen (2024). Anti-concentration inequalities for the difference of maxima of Gaussian random vectors. \href{https://arxiv.org/abs/2408.13348}{arXiv:2408.13348}.
\bibitem{Bertsekas} D. P. Bertsekas (2009). \emph{Convex Optimization Theory}. Athena Scientific.
\bibitem{CMU} M. D. Cattaneo, R. P. Masini, and W. G. Underwood (2026). Sharp anti-concentration inequalities for extremum statistics via copulas. \emph{Bernoulli} 32(3), 2022--2045. \href{https://doi.org/10.3150/25-BEJ1943}{doi:10.3150/25-BEJ1943}.
\bibitem{ChatterjeeMeckes} S. Chatterjee and E. Meckes (2008). Multivariate normal approximation using exchangeable pairs. \emph{ALEA} 4, 257--283.
\bibitem{CCK} V. Chernozhukov, D. Chetverikov, and K. Kato (2015). Comparison and anti-concentration bounds for maxima of Gaussian random vectors. \emph{Probability Theory and Related Fields} 162, 47--70. \href{https://doi.org/10.1007/s00440-014-0565-9}{doi:10.1007/s00440-014-0565-9}.
\bibitem{CCKAOP} V. Chernozhukov, D. Chetverikov, and K. Kato (2017). Central limit theorems and bootstrap in high dimensions. \emph{Annals of Probability} 45, 2309--2352. \href{https://doi.org/10.1214/16-AOP1113}{doi:10.1214/16-AOP1113}.
\bibitem{CCKKRect} V. Chernozhukov, D. Chetverikov, K. Kato, and Y. Koike (2026). Sharp high-dimensional Gaussian approximations over rectangles without covariance restrictions. \href{https://arxiv.org/abs/2611.21474v1}{arXiv:2611.21474}.
\bibitem{CK2026} A. Choudhary and A. K. Kuchibhotla (2026). On the L\'evy concentration function of Gaussian quadratic forms with applications to second order $U$-statistics. \href{https://arxiv.org/abs/2606.25441}{arXiv:2606.25441}.
\bibitem{Dirksen} S. Dirksen (2015). Tail bounds via generic chaining. \emph{Electronic Journal of Probability} 20, paper 53. \href{https://doi.org/10.1214/EJP.v20-3760}{doi:10.1214/EJP.v20-3760}.
\bibitem{EvansGariepy} L. C. Evans and R. F. Gariepy (2015). \emph{Measure Theory and Fine Properties of Functions}. Revised edition. CRC Press. \href{https://doi.org/10.1201/b18333}{doi:10.1201/b18333}.
\bibitem{Giessing} A. Giessing (2023). Anti-concentration of suprema of Gaussian processes and Gaussian order statistics. \href{https://arxiv.org/abs/2310.12119}{arXiv:2310.12119}.
\bibitem{GNSU} F. G\"otze, A. Naumov, V. Spokoiny, and V. Ulyanov (2019). Large ball probabilities, Gaussian comparison and anti-concentration. \emph{Bernoulli} 25, 2538--2563. \href{https://doi.org/10.3150/18-BEJ1062}{doi:10.3150/18-BEJ1062}.
\bibitem{Gross} L. Gross (1975). Logarithmic Sobolev inequalities. \emph{American Journal of Mathematics} 97, 1061--1083. \href{https://doi.org/10.2307/2373688}{doi:10.2307/2373688}.
\bibitem{JohnsonSuhov} O. Johnson and Y. Suhov (2001). Entropy and random vectors. \emph{Journal of Statistical Physics} 104, 145--165. \href{https://doi.org/10.1023/A:1010353526846}{doi:10.1023/A:1010353526846}.
\bibitem{KockP} A. B. Kock and D. Preinerstorfer (2024). A remark on moment-dependent phase transitions in high-dimensional Gaussian approximations. \emph{Statistics \& Probability Letters} 211, 110149. \href{https://doi.org/10.1016/j.spl.2024.110149}{doi:10.1016/j.spl.2024.110149}.
\bibitem{LNP} M. Ledoux, I. Nourdin, and G. Peccati (2015). Stein's method, logarithmic Sobolev and transport inequalities. \emph{Geometric and Functional Analysis} 25, 256--306. \href{https://doi.org/10.1007/s00039-015-0312-0}{doi:10.1007/s00039-015-0312-0}.
\bibitem{LMPV} C. Liaw, A. Mehrabian, Y. Plan, and R. Vershynin (2017). A simple tool for bounding the deviation of random matrices on geometric sets. In B. Klartag and E. Milman (eds.), \emph{Geometric Aspects of Functional Analysis}, Lecture Notes in Mathematics 2169, 277--299. Springer, Cham. \href{https://doi.org/10.1007/978-3-319-45282-1_18}{doi:10.1007/978-3-319-45282-1\_18}.
\bibitem{Lopes2022} M. E. Lopes (2022). Central limit theorem and bootstrap approximation in high dimensions: near $1/\sqrt n$ rates via implicit smoothing. \emph{Annals of Statistics} 50, 2492--2513. \href{https://doi.org/10.1214/22-AOS2184}{doi:10.1214/22-AOS2184}.
\bibitem{LM} M. E. Lopes and R. Masini (2026). High-dimensional Gaussian and bootstrap approximation: near $1/\sqrt n$ rates with general covariance. \href{https://arxiv.org/abs/2611.17923}{arXiv:2611.17923}.
\bibitem{MadimanBarron} M. Madiman and A. Barron (2007). Generalized entropy power inequalities and monotonicity properties of information. \emph{IEEE Transactions on Information Theory} 53, 2317--2329. \href{https://doi.org/10.1109/TIT.2007.899484}{doi:10.1109/TIT.2007.899484}.
\bibitem{MRRS} G. Mijoule, M. Rai\v c, G. Reinert, and Y. Swan (2023). Stein's density method for multivariate continuous distributions. \emph{Electronic Journal of Probability} 28, paper 59, 1--40. \href{https://doi.org/10.1214/22-EJP883}{doi:10.1214/22-EJP883}.
\bibitem{Nazarov} F. Nazarov (2003). On the maximal perimeter of a convex set in $\mathbb R^n$ with respect to a Gaussian measure. In \emph{Geometric Aspects of Functional Analysis}, Lecture Notes in Mathematics 1807, 169--187. \href{https://doi.org/10.1007/978-3-540-36428-3_15}{doi:10.1007/978-3-540-36428-3\_15}.
\bibitem{NPS} I. Nourdin, G. Peccati, and Y. Swan (2014). Integration by parts and representation of information functionals. In \emph{2014 IEEE International Symposium on Information Theory}, 2217--2221. IEEE. \href{https://doi.org/10.1109/ISIT.2014.6875227}{doi:10.1109/ISIT.2014.6875227}.
\bibitem{Nualart} D. Nualart and E. Nualart (2018). \emph{Introduction to Malliavin Calculus}. Cambridge University Press. \href{https://doi.org/10.1017/9781139856485}{doi:10.1017/9781139856485}.
\bibitem{Raic} M. Rai\v c (2019). A multivariate Berry--Esseen theorem with explicit constants. \emph{Bernoulli} 25, 2824--2853. \href{https://doi.org/10.3150/18-BEJ1072}{doi:10.3150/18-BEJ1072}.
\bibitem{Schneider} R. Schneider (2014). \emph{Convex Bodies: The Brunn--Minkowski Theory}. 2nd expanded ed. Encyclopedia of Mathematics and its Applications 151. Cambridge University Press.
\bibitem{Vershynin} R. Vershynin (2026). \emph{High-Dimensional Probability: An Introduction with Applications in Data Science}. 2nd ed. Cambridge University Press. \href{https://doi.org/10.1017/9781009490672}{doi:10.1017/9781009490672}.
\bibitem{Zhilova} M. Zhilova (2015). Simultaneous likelihood-based bootstrap confidence sets for a large number of models. \href{https://arxiv.org/abs/1506.05779}{arXiv:1506.05779}.
\bibitem{Zhilova2020} M. Zhilova (2020). Nonclassical Berry--Esseen inequalities and accuracy of the bootstrap. \emph{Annals of Statistics} 48, 1922--1939. \href{https://doi.org/10.1214/18-AOS1802}{doi:10.1214/18-AOS1802}.
\bibitem{Zhilova2026} M. Zhilova (2026). Sharp Berry--Esseen inequalities over ellipsoids. \href{https://arxiv.org/abs/2612.00195v1}{arXiv:2612.00195v1}.
\bibitem{ZhilovaConvex} M. Zhilova (2026). Sharp and explicit Berry--Esseen inequalities over convex sets. \href{https://arxiv.org/abs/2611.13106}{arXiv:2611.13106}.
\end{thebibliography}
\end{document}